\pdfoutput=1

\documentclass{amsart}

\usepackage{graphicx}
\usepackage{booktabs}
\graphicspath{{figures/}}
\usepackage{mathtools}
\usepackage{bm}
\usepackage{float}
\usepackage{placeins}
\usepackage{tikz}
\usetikzlibrary{arrows.meta}
\usepackage[hidelinks]{hyperref}
\usepackage{zref-clever}

\newtheorem{theorem}{Theorem}[section]
\newtheorem{lemma}[theorem]{Lemma}
\newtheorem{scheme}[theorem]{Scheme}

\theoremstyle{definition}
\newtheorem{definition}[theorem]{Definition}
\newtheorem{assumption}[theorem]{Assumption}

\theoremstyle{remark}
\newtheorem{remark}[theorem]{Remark}

\numberwithin{equation}{section}

\zcsetup{
  cap,
  noabbrev,
  nameinlink=true,
  lastsep={, and\nobreakspace},
  rangesep={\textendash},
  countertype={subsection=subsection},
}
\zcRefTypeSetup{subsection}{
  Name-sg=Subsection,
  name-sg=subsection,
  Name-pl=Subsections,
  name-pl=subsections,
}
\zcRefTypeSetup{scheme}{
  Name-sg=Scheme,
  name-sg=scheme,
  Name-pl=Schemes,
  name-pl=schemes,
}
\zcRefTypeSetup{assumption}{
  Name-sg=Assumption,
  name-sg=assumption,
  Name-pl=Assumptions,
  name-pl=assumptions,
}
\AddToHook{env/lemma/begin}{\zcsetup{countertype={theorem=lemma}}}
\AddToHook{env/scheme/begin}{\zcsetup{countertype={theorem=scheme}}}
\AddToHook{env/definition/begin}{\zcsetup{countertype={theorem=definition}}}
\AddToHook{env/assumption/begin}{\zcsetup{countertype={theorem=assumption}}}
\AddToHook{env/remark/begin}{\zcsetup{countertype={theorem=remark}}}
\NewDocumentCommand{\Cref}{s O{} m}{%
  \IfBooleanTF{#1}{\zcref*[S,#2]{#3}}{\zcref[S,#2]{#3}}%
}
\NewDocumentCommand{\cref}{s O{} m}{%
  \IfBooleanTF{#1}{\zcref*[#2]{#3}}{\zcref[#2]{#3}}%
}

\newcommand{\R}{\mathbb{R}}
\newcommand{\eps}{\varepsilon}
\newcommand{\Div}{\operatorname{div}}
\newcommand{\Err}{\operatorname{Err}}
\DeclarePairedDelimiter{\norm}{\lVert}{\rVert}
\DeclarePairedDelimiterX{\dual}[2]{\langle}{\rangle}{#1,#2}
\newcommand{\X}{\mathcal{X}}
\newcommand{\Ah}{A_h}
\newcommand{\Bh}{B_h}
\newcommand{\Gh}{G_h}
\newcommand{\Nh}{\mathcal{N}_h}
\newcommand{\Sh}{\mathcal{S}_h}
\newcommand{\Dt}{D_2}
\newcommand{\Et}{E}
\newcommand{\dt}{\delta_\tau}
\newcommand{\G}{\mathcal{G}}
\newcommand{\EE}{\mathcal{E}}
\newcommand{\udoth}{\dot{\bm{u}}_h}
\newcommand{\pdoth}{\dot{p}_h}

\begin{document}

\title[A second-order decoupled FEM for Navier--Stokes]{A second-order decoupled finite element method for Navier--Stokes with optimal fully discrete error estimates for both velocity and pressure}

\author{Shipeng Mao}
\address{State Key Laboratory of Mathematical Sciences,
Academy of Mathematics and Systems Science, Chinese Academy of Sciences, Beijing, China}
\address{School of Mathematical Sciences,
University of Chinese Academy of Sciences, Beijing, China}
\email{maosp@lsec.cc.ac.cn}

\author{Ruijie Xi}
\address{State Key Laboratory of Mathematical Sciences,
Academy of Mathematics and Systems Science, Chinese Academy of Sciences, Beijing, China}
\address{School of Mathematical Sciences,
University of Chinese Academy of Sciences, Beijing, China}
\email{xiruijie@amss.ac.cn}
\thanks{The second author is the corresponding author.}

\author{Mingyang Zhang}
\address{State Key Laboratory of Mathematical Sciences,
Academy of Mathematics and Systems Science, Chinese Academy of Sciences, Beijing, China}
\address{School of Mathematical Sciences,
University of Chinese Academy of Sciences, Beijing, China}
\email{zhangmingyang@lsec.cc.ac.cn}


\date{}

\dedicatory{}


\begin{abstract}
Since the 1960s, velocity--pressure decoupled methods have been extensively studied for the incompressible Navier--Stokes equations. However, it is still unclear whether a second-order, linear, decoupled scheme using standard $C^0$ finite elements can be unconditionally stable while admitting optimal fully discrete error estimates for both velocity and pressure. In this paper, we give an affirmative answer by proposing a BDF2 artificial compressibility (AC) scheme with inf--sup stable finite elements. To this end, we first show through a formal two-scale asymptotic analysis how a mismatch in the initial pressure derivative can trigger a fast acoustic layer and cause pressure order reduction in AC methods. By prescribing prepared initial data for the continuous AC system, we eliminate this mismatch and prove that its solution approximates the Navier--Stokes solution to order $O(\varepsilon)$ uniformly in time for both velocity and pressure, improving the classical $O(\sqrt{\varepsilon})$ pressure estimate, where $\varepsilon>0$ is the AC parameter. Guided by this insight, we develop a new initialization procedure to construct discrete prepared initial data for the BDF2 scheme. The resulting scheme is unconditionally energy stable and, after startup, requires only one linear velocity solve and one pressure update per time step. We further prove that the fully discrete scheme achieves optimal convergence rates in time and space for both velocity and pressure, uniformly over all time levels and without any CFL-type time-step restriction. A key ingredient in the proof is a special comparison velocity that suppresses the continuity residual and absorbs the BDF2 truncation error in the velocity derivative. This allows us to obtain a second-order bound for the discrete time derivative of the velocity error and use the discrete inf--sup condition to recover the optimal pressure estimate. Numerical experiments confirm the optimal convergence rates and demonstrate the effectiveness and stability of the proposed method.
\end{abstract}

\maketitle

\section{Introduction}
\label{sec:introduction}

Let $\Omega\subset\R^d$, $d=2,3$, be a bounded connected Lipschitz domain, and $T>0$ be the final time. 
The objective of this paper is to develop efficient and reliable numerical methods for the incompressible Navier--Stokes equations 
\begin{subequations}
\label{eq:ns}
\begin{align}
 \partial_t \bm{u}-\nu\Delta \bm{u}+(\bm{u}\cdot\nabla)\bm{u}+\nabla p&=\bm{f} \qquad \text{in }\Omega\times(0,T],\\
 \Div \bm{u}&=0 \qquad \text{in }\Omega\times(0,T],
\end{align}
\end{subequations}
where $\bm{u}$ is the velocity field, $p$ is the pressure, $\bm{f}$ is the external force, and $\nu>0$ is the kinematic viscosity. 
The system is supplemented with the initial and no-slip boundary conditions
\[
\bm{u}(0)=\bm{u}_0, \qquad \bm{u}|_{\partial\Omega}=\bm{0}. 
\]
Numerical methods for the incompressible Navier--Stokes equations have been extensively studied \cite{HarlowWelch1965,FerzigerPeric2002,GiraultRaviart1986,KarniadakisSherwin2005}, supporting a wide range of applications including turbulence research \cite{Pope2000,MoinMahesh1998}, fluid--structure interaction \cite{Peskin2002,BazilevsTakizawaTezduyar2013}, low-speed aerodynamics \cite{HuchoSovran1993,ShyyEtAl2013}, atmospheric and oceanic flows \cite{Moeng1984,MarshallEtAl1997}, and wind engineering \cite{TominagaEtAl2008,Blocken2014}.

Among these methods, velocity--pressure decoupled methods are particularly favorable in practice \cite{KimMoin1985,VanKan1986,KarniadakisIsraeliOrszag1991,GuermondMinevShen2006}. 
These methods typically require only one velocity solve and one pressure update per time step, saving the cost of solving a coupled saddle-point system. 
Following the pioneering work of Chorin and Temam \cite{Chorin1967,Chorin1968,Temam1969}, a variety of methods have been developed to decouple velocity and pressure, including projection-type schemes \cite{VanKan1986,Shen1996Projection,GuermondMinevShen2006}, penalty methods \cite{Temam1968Penalty,HughesLiuBrooks1979,Shen1995}, and artificial compressibility methods \cite{Chorin1967,Temam1969AC,GuermondMinev2015}. 
Such methods are implemented in finite-element and spectral-element flow solvers such as Nektar++ \cite{CantwellEtAl2015}, FEniCS/Oasis \cite{MortensenValenSendstad2015}, and Nek5000/NekRS \cite{FischerEtAl2022}, with applications ranging from engineering aerodynamics to haemodynamics and nuclear-reactor thermal hydraulics \cite{Arzani2018,MahadevanEtAl2014}. 

Despite extensive study since the 1960s, decoupling velocity and pressure without sacrificing stability or optimal accuracy, especially for the pressure, remains a major challenge. 
To our knowledge, it is still unclear whether a second-order, linear, velocity--pressure decoupled scheme using standard $C^0$ finite elements can be unconditionally stable while admitting optimal fully discrete error estimates for both velocity and pressure. 
Standard projection methods, such as \emph{pressure-correction schemes}, introduce splitting errors and artificial pressure boundary conditions, which can produce spurious numerical boundary layers and lead to a loss of optimal temporal accuracy for pressure \cite{GuermondMinevShen2006}. 
For example, the pressure-correction method can generally achieve only order $3/2$ pressure accuracy in $\ell^2(L^2(\Omega))$ with BDF2 time discretization in rotational form \cite{GuermondShen2004,GuermondMinevShen2006}. 
As a remedy for this issue, \emph{consistent splitting methods} have numerically demonstrated second-order temporal accuracy for pressure with BDF2 time discretization \cite{GuermondShen2003Consistent,GuermondMinevShen2006}, but their stability and rigorous error analysis have remained open for many years. 
In recent years, there has been progress in the semi-discrete analysis of consistent splitting methods achieving optimal high-order pressure accuracy \cite{HuangShen2023,HuangShen2026,DingMaoXi2026}. 
However, these analyses rely on a Stokes-pressure estimate for $C^3$ domains and $H^2$ regularity of the discrete velocity \cite{LiuLiuPego2007}, which makes it difficult to extend these analyses to fully discrete schemes using standard $C^0$ finite elements. 
One way to address this is to combine $C^0$ finite elements with an interior-penalty discontinuous Galerkin formulation  \cite{LiShen2026C0}, but it introduces additional implementation complexity and its stability and error analyses remain restricted to the Stokes equations.

\emph{Artificial compressibility methods} provide another decoupling approach by relaxing the incompressibility constraint via a pressure evolution equation with a small parameter $\eps>0$ \cite{Chorin1967,Temam1969AC}, leading to the modified system
\begin{subequations}
\label{eq:ac}
\begin{align}
 \partial_t \bm{u}^{\eps}-\nu\Delta \bm{u}^{\eps}+
 \mathcal{N}(\bm{u}^{\eps}, \bm{u}^{\eps}) +\nabla p^{\eps}&=\bm{f} \qquad \text{in }\Omega\times(0,T],\label{eq:ac-u}\\
 \eps\partial_t p^{\eps} + \Div \bm{u}^{\eps}&=0 \qquad \text{in }\Omega\times(0,T],\label{eq:ac-p}
\end{align}
\end{subequations}
where the no-slip boundary condition $\bm{u}^{\eps}|_{\partial\Omega}=\bm{0}$ is imposed and $\mathcal{N}$ denotes the skew-symmetric convection operator
\begin{equation}\label{eq:convection}
 \mathcal{N}(\bm{a},\bm{b})=(\bm{a}\cdot\nabla)\bm{b}+\tfrac12(\Div\bm{a})\bm{b}.
\end{equation}
After time discretization, this allows the current pressure to be eliminated from the momentum equation and subsequently recovered from the computed velocity, thereby avoiding a coupled saddle-point solve \cite{GuermondMinev2015}. 
Although these methods have good stability properties with a natural energy involving $\norm{\bm{u}^\eps}_{L^2(\Omega)}^2+\eps\norm{p^\eps}_{L^2(\Omega)}^2$, this energy controls only the weighted pressure $\sqrt{\eps}\,p^\eps$, which can lead to suboptimal temporal error estimates for pressure \cite{DeCariaLaytonMcLaughlin2017,LiWuLi2025,ChenJuLanXie2026}.
This suboptimal approximation comes from the continuous level, where Shen \cite[Theorem~4.1]{Shen1996} proved an $O(\sqrt{\eps})$ estimate for the pressure error between the artificial compressibility and Navier--Stokes solutions under suitable assumptions.
Thus, the typical choice of $\eps = \kappa \tau^2$ in second-order time discretization leads to only an $O(\tau)$ bound for the pressure error, where $\tau$ is the time step and $\kappa$ is a positive constant. 
High-order artificial compressibility schemes have also been developed through bootstrapping techniques \cite{GuermondMinev2015,GuermondMinev2017,GuermondMinev2019}, with the semi-discrete analysis focusing mainly on the Stokes problem under strong temporal regularity and initial compatibility assumptions.

In this paper, we address the above challenge by developing a new second-order, linear, velocity--pressure decoupled finite element method for the Navier--Stokes equations that is unconditionally energy stable and achieves optimal spatial and temporal error estimates for both velocity and pressure in full discretization. 
The main original contributions of this paper are threefold:
\begin{itemize}\setlength{\itemsep}{2pt plus 4pt}
\item 
Through a formal two-scale asymptotic analysis, we show how a mismatch in the initial pressure derivative can trigger a fast acoustic layer and cause pressure order reduction in artificial compressibility methods. 
To eliminate this mismatch, we propose \emph{prepared initial data} for the continuous artificial compressibility system \eqref{eq:ac} and prove that its solution approximates the incompressible Navier--Stokes solution to order $O(\eps)$ uniformly in time for both velocity and pressure, 
improving the classical $O(\sqrt{\eps})$ pressure estimate of Shen \cite{Shen1996} and
thereby removing this obstacle to second-order pressure accuracy at the continuous level.

\item Guided by the above insight, we construct a BDF2 artificial compressibility finite element scheme equipped with computable discrete prepared initial data. 
The initialization involves only three linear saddle-point solves and requires no prior knowledge of the initial pressure or the initial time derivatives of velocity and pressure. 
The resulting scheme is linear, unconditionally energy stable, and velocity--pressure decoupled, requiring only one velocity solve and one pressure update per time step after startup.
It is compatible with standard inf--sup stable finite elements, such as the widely used Taylor--Hood elements. 
Numerical experiments show the advantages of the proposed scheme over representative consistent splitting and artificial compressibility methods in terms of accuracy and stability.

\item We prove that the proposed fully discrete scheme achieves optimal second-order accuracy in time and optimal convergence rates in space for both velocity and pressure, uniformly over all time levels and without any CFL-type time-step restriction. 
A key new technique in our analysis is the construction of a special comparison velocity by introducing two corrections to the Stokes projection, one reducing the continuity residual from $O(\eps)$ to $O(\eps\tau^2)$ and the other absorbing the BDF2 truncation error in the velocity derivative.
This allows us to obtain a second-order bound for the discrete time derivative of the velocity error and recover the optimal pressure estimate through the discrete inf--sup condition.
\end{itemize}

The rest of this paper is organized as follows.
In \Cref{sec:main-results}, we walk through the main ideas and theoretical results, including the continuous prepared initial data and its $O(\eps)$ approximation theorem, as well as the BDF2 decoupled finite element method, its discrete prepared initialization, and the fully discrete error estimates.
The error analysis of the continuous artificial compressibility system is carried out in \Cref{sec:continuous}.
In \Cref{sec:discrete}, we prove the unconditional energy stability and optimal fully discrete error estimates for the proposed scheme.
Numerical experiments are presented in \Cref{sec:numerics} to verify the theoretical convergence rates and demonstrate the stability and robustness of the method, followed by concluding remarks in \Cref{sec:conclusion}.

\section{Main results}\label{sec:main-results} 

In this section, we walk through the main ideas and results of the paper. 
We first show that the pressure error bound for the continuous artificial compressibility system can be improved from $O(\sqrt{\eps})$ to $O(\eps)$ by suitably prepared initial data.
Guided by this result, we then construct a second-order decoupled finite element method with prepared initial projections and establish optimal error estimates for the fully discrete scheme. 

Throughout the paper, boldface letters denote vector- and tensor-valued function spaces such as $\bm{L}^p(\Omega)$ and $\bm{H}^s(\Omega)$, and $(\cdot,\cdot)$ and $\norm{\cdot}$ denote the standard $L^2$ inner product and norm. 
We equip $V=\bm{H}^1_0(\Omega)$ with the norm $\norm{\bm{v}}_V=\norm{\nabla\bm{v}}$.
By Poincar\'e's inequality, $\norm{\bm{v}}\le C\norm{\bm{v}}_V$ for all $\bm{v}\in V$ (with $C$ depending only on $\Omega$), so $\norm{\cdot}_V$ is equivalent to $\norm{\cdot}_{H^1}$ on $V$.
We denote by $\dual{\cdot}{\cdot}$ the duality pairing between $V'$ and $V$, with dual norm $\norm{\cdot}_{V'}$ satisfying $\norm{\bm{g}}_{V'}\le C\norm{\bm{g}}$ for all $\bm{g}\in\bm{L}^2(\Omega)$, and set $Q=L^2_0(\Omega)=\{q\in L^2(\Omega):\int_\Omega q\,d\bm{x}=0\}$ with norm $\norm{q}_Q=\norm{q}$.

\subsection{Achieving \texorpdfstring{$O(\eps)$}{O(ε)} pressure approximation via prepared initial data} \label{sec:main-results-continuous}
In artificial compressibility methods, a key difficulty in obtaining optimal pressure accuracy is that the natural energy includes the weighted pressure $\sqrt{\eps}\,p^\eps$, which only leads to a suboptimal $O(\tau)$ pressure error estimate.
This issue is inherited from the continuous level, where Shen \cite[Theorem~4.1]{Shen1996} proved that, under suitable regularity assumptions, the solution $(\bm{u}^\eps,p^\eps)$ of the artificial compressibility system \eqref{eq:ac} with initial data $\bm{u}^\eps(t_0)=\bm{u}(t_0)$, $p^\eps(t_0)=p(t_0)$ satisfies
\begin{equation} \label{eq:shen}
\norm{\bm{u}^\eps-\bm{u}}_{L^2(t_0,T;\bm{H}^1(\Omega))}^2
+\eps\norm{p^\eps-p}_{L^\infty(t_0,T;L^2(\Omega))}^2
\le C\eps^2,
\end{equation}
where $(\bm{u}, p)$ is the solution of the incompressible Navier--Stokes equations \eqref{eq:ns}.
For a second-order time discretization with time step $\tau$, the choice $\eps=\kappa\tau^2$ with fixed $\kappa>0$ turns this $O(\sqrt{\eps})$ pressure bound into an $O(\tau)$ bound.

The first main result of this paper is therefore to remove the weight $\eps$ from the pressure term and obtain the $O(\eps)$ bound needed for second-order accuracy in time. 
We show that the suboptimal error in \eqref{eq:shen} is caused by a mismatch in the initial data $\bm{u}^\eps(t_0)=\bm{u}(t_0)$, $p^\eps(t_0)=p(t_0)$, which triggers a fast acoustic layer on the time scale $O(\sqrt{\eps})$. 
By suitably preparing the initial data, we can remove this mismatch and restore the $O(\eps)$ pressure approximation. 
In the following, we first give a formal explanation of this issue, and then state the rigorous approximation result in \Cref{thm:continuous}.

For $t_0=0$ and the initial data $\bm{u}^\eps(0)=\bm{u}_0$ and $p^\eps(0)=p(0)$, $\Div\bm{u}_0=0$ and \eqref{eq:ac-p} give
\begin{equation}\label{eq:slope}
  \partial_t p^\eps(0)=-\eps^{-1}\Div\bm{u}_0=0. 
\end{equation}
However, the Navier--Stokes system generally does not satisfy $\partial_t p(0)=0$. 
Therefore, although the two pressures start at the same value, they have a slope mismatch of $O(1)$ independent of $\eps$. 
This mismatch can be propagated to the solution by a fast acoustic wave introduced by the artificial compressibility system~\cite{OhwadaAsinari2010,GuermondMinev2019}.
To identify this fast time scale, we take the divergence of \eqref{eq:ac-u} and replace $\Div\bm{u}^\eps$ by $-\eps\partial_t p^\eps$ using \eqref{eq:ac-p}.
The pressure then satisfies the wave equation
\[
  \eps \partial_{tt}p^\eps-\Delta p^\eps
  =\nu\eps\Delta\partial_t p^\eps
   +\Div\bigl(\mathcal{N}(\bm{u}^\eps,\bm{u}^\eps)-\bm{f}\bigr), 
\]
which implies a wave speed of order $\eps^{-1/2}$ and a fast time scale $O(\sqrt{\eps})$ for pressure oscillations~\cite{DeCariaLaytonMcLaughlin2017}.
Therefore, we introduce a fast time scale $s=\eps^{-1/2}t$ as in \cite[Section~4.2]{DonatelliMarcati2006} and retain $t$ as the slow time scale. 
To examine how the solution of \eqref{eq:ac} behaves, we consider the following formal two-scale asymptotic expansion \cite{BenderOrszag1999,OhwadaAsinari2010} near $t=0$:
\begin{equation}\label{eq:formal-expansion}
 \begin{aligned}
  \bm{u}^\eps(\bm{x},t)&=\bm{u}(\bm{x},t)+\eps\bm{w}(\bm{x},t,s)+\cdots,\\
  p^\eps(\bm{x},t)&=p(\bm{x},t)+\sqrt{\eps}\,r(\bm{x},t,s)+\eps\rho(\bm{x},t,s)+\cdots, 
 \end{aligned}
\end{equation}
where the leading exponents are guided by the error bounds in \eqref{eq:shen}. 
By comparing the leading terms in \eqref{eq:ac} and using $d/dt=\partial_t+\eps^{-1/2}\partial_s$, we obtain the balance:
\begin{subequations}\label{eq:formal-leading-balance}
 \begin{align}
  O(\sqrt{\eps}):&\quad \partial_s\bm{w}+\nabla r=\bm{0},
       \label{eq:formal-leading-momentum}\\
  O(\eps):&\quad \partial_s r+\Div\bm{w}=-\partial_t p.
       \label{eq:formal-leading-continuity}
 \end{align}
\end{subequations}
To achieve an $O(\eps)$ approximation for pressure, we need to eliminate the term $r$. 
Therefore, we define $\mathcal{Y}(t,s)=(\bm{w}(\cdot,t,s),r(\cdot,t,s))^\top$ and investigate its evolution. 
By \eqref{eq:formal-leading-balance}, we have 
\[
\partial_s\mathcal{Y}+\mathcal{C}\mathcal{Y}=(\bm{0},-\partial_t p(t))^\top, \quad \mathcal{C}(\bm{w},r)^\top=(\nabla r,\Div\bm{w})^\top,
\]
with an $s$-independent stationary solution $\mathcal{Y}_*(t)=(\bm{w}_*(t),0)^\top$ where $\Div\bm{w}_*(t)=-\partial_t p(t)$. 
Solving in $s$, we find 
\[
\mathcal{Y}(t,s)=\underbrace{\mathcal{Y}_*(t)\vphantom{\bigl(}}_{\text{slow}} + \underbrace{e^{-s\mathcal{C}}\bigl(\mathcal{Y}(t,0)-\mathcal{Y}_*(t)\bigr)}_{\text{fast}},
\]
which clearly shows the slow and fast components. 
If $\bm{u}^\eps(0)=\bm{u}_0$ and $p^\eps(0)=p(0)$, then $\mathcal{Y}(0,0)=0$ and the fast component equals $-\mathcal{Y}_*(0)$ at $t=0$.
This generally excites a fast acoustic wave, leading to the suboptimal $O(\sqrt{\eps})$ pressure error.
In contrast, if we choose $\mathcal{Y}(0,0)=\mathcal{Y}_*(0)$, namely $\bm{w}(\cdot,0,0)=\bm{w}_*(0)$ and $r(\cdot,0,0)=0$, the fast component is eliminated at $t=0$, and the pressure error can be improved to $O(\eps)$.

Based on the above argument, we prescribe the following \emph{prepared initial data} for the artificial compressibility system \eqref{eq:ac}.

\begin{definition}
     The prepared initial data for \eqref{eq:ac} is defined as 
     \begin{equation}\label{eq:formal-prepared-data}
     \bm{u}^\eps(0)=\bm{u}_0+\eps\bm{w}_*(0),\qquad
     p^\eps(0)=p(0)+\eps\rho_*(0), 
     \end{equation}
     where, for each $t\in[0,T]$, $(\bm{w}_*(t),\rho_*(t))\in V\times Q$ is the solution of the Stokes lifting problem 
     \begin{equation}\label{eq:comparison-stokes-lifting}
     \begin{aligned}
     \nu(\nabla\bm{w}_*,\nabla\bm{v})-(\rho_*,\Div\bm{v})&=0,\\
     (\Div\bm{w}_*,q)&=-(\partial_t p,q),
     \end{aligned}
     \qquad \forall (\bm{v},q)\in V\times Q.
     \end{equation}
\end{definition}
\begin{remark}
     The velocity correction $\bm{w}_*(0)$ is uniquely determined by choosing the minimizer of the $H^1$ seminorm among all fields in $V$ with divergence $-\partial_t p(0)$, obtained by solving the Stokes lifting problem \eqref{eq:comparison-stokes-lifting}. 
     The term $\rho_*(0)$ is chosen to satisfy 
     \[
     -\nu\Delta\bigl(\bm{u}^\eps(0)-\bm{u}_0\bigr)
     +\nabla\bigl(p^\eps(0)-p(0)\bigr)=\bm{0} \quad\text{in } V',
     \]
     which will simplify the error analysis.
\end{remark}

Note that the slope mismatch in \eqref{eq:slope} is now removed, since $\Div\bm{u}^\eps(0)=-\eps\partial_t p(0)$ and $\partial_t p^\eps(0)=\partial_t p(0)$. 
The above formal argument can be rigorously established by the following theorem, which shows that the artificial compressibility solution converges to the incompressible solution with $O(\eps)$ error for both velocity and pressure under the prepared initial data \eqref{eq:formal-prepared-data}.

\begin{theorem}\label{thm:continuous}
Suppose that \eqref{eq:ns} has a solution satisfying
\begin{equation}\label{eq:continuous-regularity}
 \bm{u}\in H^1(0,T;\X),\qquad p\in H^3(0,T;Q),
\end{equation}
where $\X=\{\bm{a}\in V:\bm{a}\in \bm{L}^\infty(\Omega),\ \nabla\bm{a}\in \bm{L}^3(\Omega)\}$ with norm $\norm{\bm{a}}_\X=\norm{\bm{a}}_V+\norm{\bm{a}}_{L^\infty}+\norm{\nabla\bm{a}}_{L^3}$.
Assume also that \eqref{eq:ac} with the prepared initial data \eqref{eq:formal-prepared-data} has a solution satisfying 
\begin{equation}\label{eq:continuous-ac-regularity}
\bm{u}^\eps\in H^1(0,T;V),\qquad p^\eps\in H^2(0,T;Q).
\end{equation}
For all sufficiently small $\eps>0$, the error satisfies
\begin{equation}\label{eq:continuous-error}
 \norm{\bm{u}^\eps-\bm{u}}_{L^\infty(0,T;V)}
 +\norm{p^\eps-p}_{L^\infty(0,T;Q)}\le C\eps,
\end{equation}
where $C$ is independent of $\eps$.
\end{theorem}

The proof of \Cref{thm:continuous} is given in \Cref{sec:continuous}. 
The main idea of this proof is also inspired by the above asymptotic expansion argument, where we can do the expansion near any time $t$ and select the comparison functions by 
\begin{equation}\label{eq:continuous-comparison-functions}
 \widetilde{\bm{u}}^\eps(t)=\bm{u}(t)+\eps\bm{w}_*(t),\qquad \widetilde{p}^\eps(t)=p(t), 
\end{equation}
where $\bm{w}_*(t)$ is the solution of the Stokes lifting \eqref{eq:comparison-stokes-lifting}. 
The velocity correction $\eps\bm{w}_*$ eliminates the residual $\eps\partial_t p$ in the continuity equation of \eqref{eq:ac}, which is key to establishing the $O(\eps)$ error estimate for both velocity and pressure.

\subsection{A second-order, unconditionally stable, decoupled finite element method with fully discrete optimal error estimates}\label{sec:main-results-discrete}

The above continuous result provides a solid foundation for the design of a second-order decoupled finite element discretization, which achieves unconditional stability and optimal error estimates for both velocity and pressure. 
Let $\{\mathcal{T}_h\}$ be a shape-regular, quasi-uniform family of meshes of $\Omega$, with maximum element diameter $h$.
On each mesh, let $V_h\subset \bm{H}^1_0(\Omega)$ and $Q_h\subset L^2_0(\Omega)$ be a velocity--pressure finite element pair satisfying the discrete inf--sup condition
\begin{equation}\label{eq:discrete-infsup}
 \inf_{0\ne q_h\in Q_h}\sup_{\bm{0}\ne\bm{v}_h\in V_h}
 \frac{(q_h,\Div\bm{v}_h)}{\norm{q_h}\norm{\nabla\bm{v}_h}}
 \ge\beta_0>0,
\end{equation}
where $\beta_0$ is independent of $h$.
The time interval $[0,T]$ is partitioned into $N$ uniform subintervals of length $\tau=T/N$, with $t_n=n\tau$ for $n=0,1,\dots,N$.
The parameter in the artificial compressibility system is chosen as $\eps=\kappa\tau^2$, where $\kappa>0$ is fixed.

Let $\Pi_h^V$ and $\Pi_h^{Q}$ be the $L^2$ projections onto $V_h$ and $Q_h$, respectively, and set $\bm{f}_h=\Pi_h^V\bm{f}$.
We define the discrete operators $\Ah,\Gh:V_h\to V_h$, $\Bh:V_h\to Q_h$, its $L^2$-adjoint $\Bh^*:Q_h\to V_h$, and $\Nh:V\times V\to V_h$ by
\begin{equation}\label{eq:discrete-operators}
 \begin{alignedat}{2}
  &(\Ah\bm{u}_h,\bm{v}_h)=(\nabla\bm{u}_h,\nabla\bm{v}_h),\qquad
  &&(\Gh\bm{u}_h,\bm{v}_h)=(\Div\bm{u}_h,\Div\bm{v}_h),\\
  &(\Bh\bm{u}_h,q_h)=-(\Div\bm{u}_h,q_h),\qquad
  &&(\Bh^*q_h,\bm{v}_h)=-(q_h,\Div\bm{v}_h),\\
  &(\Nh(\bm{w},\bm{u}),\bm{v}_h)=\dual{\mathcal{N}(\bm{w},\bm{u})}{\bm{v}_h},
 \end{alignedat}
\end{equation}
for all $\bm{u}_h,\bm{v}_h\in V_h$, $q_h\in Q_h$, and $\bm{w},\bm{u}\in V$. 
We define the BDF2 operator $\Dt$, extrapolation operator $\Et$, and backward difference operator $\dt$ by
\begin{equation}\label{eq:differences}
 \Dt \zeta^n=\frac{3\zeta^n-4\zeta^{n-1}+\zeta^{n-2}}{2\tau},\quad
 \Et \zeta^n=2\zeta^{n-1}-\zeta^{n-2},\quad
 \dt \zeta^n=\frac{\zeta^n-\zeta^{n-1}}{\tau}.
\end{equation}

The artificial compressibility scheme is then defined as follows. 

\begin{scheme}\label{scheme:ac}
Let $(\bm{u}_h^j,p_h^j)\in V_h\times Q_h$ be given for $j=-1,0$.
At each $t_n$, $1\le n\le N$, find $(\bm{u}_h^n,p_h^n)\in V_h\times Q_h$ such that
\begin{subequations}\label{eq:scheme}
 \begin{align}
  \Dt\bm{u}_h^n+\nu\Ah\bm{u}_h^n
      +\Nh(\Et\bm{u}_h^n,\bm{u}_h^n)+\Bh^*p_h^n&=\bm{f}_h(t_n),\\
  \eps\Dt p_h^n-\Bh\bm{u}_h^n&=0.
 \end{align}
\end{subequations}
\end{scheme} 

Eliminating $p_h^n$ from the momentum equation gives a linear system for $\bm{u}_h^n$,
\begin{subequations}
\begin{equation}\label{eq:decoupled-velocity}
\medmuskip=2mu minus 1mu
\bigl(\tfrac{3}{2\tau}I+\nu\Ah+\Nh(\Et\bm{u}_h^n,\cdot)
     +\tfrac{2\tau}{3\eps}\Bh^*\Bh\bigr)\bm{u}_h^n
=\frac{4\bm{u}_h^{n-1}-\bm{u}_h^{n-2}}{2\tau}
+\bm{f}_h(t_n)-\Bh^*\overline{p}_h^n, 
\end{equation}
where $\overline{p}_h^n=(4p_h^{n-1}-p_h^{n-2})/3$.
Once $\bm{u}_h^n$ is known, the pressure is updated by
\begin{equation}\label{eq:decoupled-pressure}
 p_h^n=\overline{p}_h^n+\frac{2\tau}{3\eps}\Bh\bm{u}_h^n .
\end{equation}
\end{subequations}
Because $\Nh(\Et\bm{u}_h^n,\cdot)$ is skew-symmetric on $V_h$, the operator on the left-hand side of \eqref{eq:decoupled-velocity} is positive definite, so \Cref{scheme:ac} uniquely determines $(\bm{u}_h^n,p_h^n)\in V_h\times Q_h$ at each step via \eqref{eq:decoupled-velocity}--\eqref{eq:decoupled-pressure}. 
As shown in \Cref{thm:discrete-stability}, \Cref{scheme:ac} is unconditionally energy stable for arbitrary $h,\tau,\eps>0$ and arbitrary starting values. 

\begin{remark}\label{rem:lumped-mass}
Let $\mathbf{B}$ denote the matrix of $-(\Div\bm{v}_h,q_h)$ and $M_p$ the pressure mass matrix.
The bilinear form $(\Bh^*\Bh\bm{u}_h,\bm{v}_h)=(\Bh\bm{u}_h,\Bh\bm{v}_h)$ contributes $\mathbf{B}^\top M_p^{-1}\mathbf{B}$ to the velocity matrix, which can be costly to assemble for continuous pressure spaces.
A sparse alternative is obtained by equipping $Q_h$ with a lumped inner product $(\cdot,\cdot)_l$, so that $(\Bh\bm{u}_h,q_h)_l=-(\Div\bm{u}_h,q_h)$ while its adjoint $\Bh^*$ still satisfies $(\Bh^*q_h,\bm{v}_h)=(q_h,\Bh\bm{v}_h)_l=-(q_h,\Div\bm{v}_h)$.
For instance, using a Bernstein pressure basis $\{\varphi_a\}$ with lumped diagonal matrix $(M_{p,l})_{aa}=\int_\Omega\varphi_a\,d\bm{x}$ gives a sparse matrix $\mathbf{B}^\top M_{p,l}^{-1}\mathbf{B}$, so each time step requires only one sparse linear velocity solve and one diagonal pressure scaling.
For simplicity, we use the standard $L^2$ inner product in the analysis.
The same proof applies to the lumped version whenever $(\cdot,\cdot)_l$ is uniformly equivalent to the $L^2$ inner product on $Q_h$,
\[
 c\norm{q_h}^2
 \le (q_h,q_h)_l
 \le C\norm{q_h}^2
 \qquad\text{for all }q_h\in Q_h,
\]
with $c,C>0$ independent of $h$, as satisfied by the Bernstein basis.
\end{remark}

As discussed in \Cref{sec:main-results-continuous}, the key to achieving optimal pressure accuracy is to prepare the starting levels $(\bm{u}_h^0,p_h^0)$ and $(\bm{u}_h^{-1},p_h^{-1})$ in \Cref{scheme:ac} so as to suppress the initial acoustic layer. 
Combining the momentum equation in \eqref{eq:ns} at $t=0$ with the Stokes lifting \eqref{eq:comparison-stokes-lifting} shows that the continuous prepared state \eqref{eq:formal-prepared-data} equivalently solves the stationary Stokes system
\begin{equation}\label{eq:continuous-prepared-stokes}
 -\nu\Delta\bm{u}^\eps(0)+\nabla p^\eps(0)
  =\bm{f}(0)-\partial_t\bm{u}(0)-\mathcal{N}(\bm{u}_0,\bm{u}_0),\qquad
 \Div\bm{u}^\eps(0)=-\eps\partial_t p(0).
\end{equation}
Since $\partial_t\bm{u}(0)$ and $\partial_t p(0)$ are not given explicitly, we first extract their discrete approximations from $\bm{u}_0$ and $\bm{f}$, and then solve a discrete counterpart of \eqref{eq:continuous-prepared-stokes} to obtain $(\bm{u}_h^0,p_h^0)$. 
The detailed initialization procedure is summarized in \Cref{scheme:discrete-initialization}. 

\begin{scheme}\label{scheme:discrete-initialization}
We prepare the starting levels $(\bm{u}_h^0,p_h^0)$ and $(\bm{u}_h^{-1},p_h^{-1})$ in \Cref{scheme:ac} as follows, where the overdot denotes discrete approximations to first-order time derivatives.
\begin{enumerate}
\item \emph{Initial velocity derivative at $t_0=0$:} Compute $(\udoth^0,\pi_h^0)\in V_h\times Q_h$ approximating $(\partial_t\bm{u}(0),p(0))$ from
\begin{equation}\label{eq:initial-extractor}
 \udoth^0+\gamma\Gh\udoth^0+\Bh^*\pi_h^0=\Pi_h^V\bm{F}_0,
 \qquad \Bh\udoth^0=0,
\end{equation}
where $\bm{F}_0=\bm{f}(0)+\nu\Delta\bm{u}_0-\mathcal{N}(\bm{u}_0,\bm{u}_0)$ and $\gamma>0$ is a fixed parameter providing $L^2$ control of $\Div\udoth^0$.

\item \emph{Predicted derivatives at $t_1=\tau$:} Advance the time-differentiated Navier--Stokes system from $t_0=0$ to $t_1=\tau$ by one backward Euler step to compute $(\udoth^1,\pdoth^1)\in V_h\times Q_h$ approximating $(\partial_t\bm{u}(\tau),\partial_t p(\tau))$:
\begin{equation}\label{eq:initial-increment}
 \begin{aligned}
  &\frac{\udoth^1-\udoth^0}{\tau}+\nu\Ah\udoth^1+\Bh^*\pdoth^1\\
  &\qquad=\frac{\bm{f}_h(\tau)-\bm{f}_h(0)}{\tau}
    -\frac{\Nh(\bm{u}_0+\tau\udoth^0,\bm{u}_0+\tau\udoth^0)-\Nh(\bm{u}_0,\bm{u}_0)}{\tau},\\
  &\Bh\udoth^1=0.
 \end{aligned}
\end{equation}

\item \emph{Prepared initial state at $t_0=0$:} Compute $(\bm{u}_h^0,p_h^0)\in V_h\times Q_h$ from the discrete counterpart of \eqref{eq:continuous-prepared-stokes}:
\begin{equation}\label{eq:initial-state}
 \nu\Ah\bm{u}_h^0+\Bh^*p_h^0
  =\bm{f}_h(0)-\udoth^0-\Nh(\bm{u}_0,\bm{u}_0),\qquad
 \Bh\bm{u}_h^0=\eps\pdoth^1.
\end{equation}
\end{enumerate}
Finally, we define the starting history $(\bm{u}_h^{-1},p_h^{-1})\in V_h\times Q_h$ at $t_{-1}=-\tau$ by backward extrapolation:
\begin{equation}\label{eq:initial-history}
 \bm{u}_h^{-1}=\bm{u}_h^0-\tau\bigl(\tfrac32\udoth^0-\tfrac12\udoth^1\bigr),
 \qquad p_h^{-1}=p_h^0-\tau\pdoth^1.
\end{equation}
A first-order backward extrapolation for $p_h^{-1}$ suffices to preserve overall second-order accuracy because the error in $\delta_\tau p_h^0$ is weighted by $\sqrt{\eps}=\sqrt{\kappa}\tau$ in the discrete time-derivative energy estimate.
\end{scheme}

\begin{remark}\label{rem:initialization-design}
Together with \eqref{eq:initial-state}, the pressure history in \eqref{eq:initial-history} enforces the discrete initial compatibility $\eps\dt p_h^0-\Bh\bm{u}_h^0=0$, matching the artificial compressibility relation $\eps\partial_t p^\eps+\Div\bm{u}^\eps=0$ at $t_0=0$.
Moreover, the initialization solves only three linear saddle-point systems \eqref{eq:initial-extractor}--\eqref{eq:initial-state} before the time marching, whereas all $N$ steps of \Cref{scheme:ac} are decoupled. 
Hence, the startup cost is negligible for the overall simulation. 
\end{remark}

Since $I+\gamma\Gh$, $\tau^{-1}I+\nu\Ah$, and $\nu\Ah$ are symmetric positive definite on $V_h$ and \eqref{eq:discrete-infsup} implies $\ker\Bh^*=\{0\}$, the linear saddle-point systems \eqref{eq:initial-extractor}--\eqref{eq:initial-state} are uniquely solvable~\cite[Corollary 3.2.2]{BBF2013}. 
Therefore, \Cref{scheme:discrete-initialization} uniquely determines $(\bm{u}_h^j,p_h^j)\in V_h\times Q_h$ ($j=-1,0$).
With this prepared initial data, \Cref{scheme:ac} achieves optimal convergence rates for both velocity and pressure.
To state the fully discrete error estimates, we introduce the following assumptions.

\begin{assumption}\label{ass:discrete-error}
\leavevmode
\begin{enumerate}
\renewcommand{\theenumi}{\roman{enumi}}
\renewcommand{\labelenumi}{\textup{(\theenumi)}}
\item\label{itm:discrete-approximation}
For some integer $k\ge2$, the pair $V_h\times Q_h$ satisfies the approximation estimates
\begin{equation}\label{eq:initial-interpolation}
 \begin{aligned}
  \inf_{\bm{v}_h\in V_h}\norm{\bm{v}-\bm{v}_h}_V
     &\le Ch^{s-1}\norm{\bm{v}}_{H^s},&&2\le s\le k+1,\\
  \norm{q-\Pi_h^{Q}q}&\le Ch^s\norm{q}_{H^s},&&1\le s\le k,
 \end{aligned}
\end{equation}
for $\bm{v}\in \bm{H}^s(\Omega)\cap V$ and $q\in H^s(\Omega)\cap Q$, with $C$ independent of $h$.
\item\label{ass:discrete-stokes-regularity}
For every $\bm{F}\in \bm{L}^2(\Omega)$, the weak Stokes solution $(\bm{v},q)$ with load $\bm{F}$ and zero divergence belongs to $(\bm{H}^2(\Omega)\cap V)\times(H^1(\Omega)\cap Q)$ and satisfies
\begin{equation}\label{eq:discrete-dual-regularity}
 \norm{\bm{v}}_{H^2}+\norm{q}_{H^1}\le C\norm{\bm{F}}.
\end{equation}
\end{enumerate}
\end{assumption}

For instance, \textup{(i)} is satisfied by classical inf--sup stable elements such as the $P_k/P_{k-1}$ Taylor--Hood pair ($k\ge2$)~\cite{TaylorHood1973,BBF2013} and the $P_k/P_{k-1}^{\mathrm{disc}}$ Scott--Vogelius pair~\cite{ScottVogelius1985} (e.g., for $k\ge d$ on barycentric-refined simplicial meshes~\cite{Zhang2005,GuzmanNeilan2018}).
Meanwhile, the Stokes regularity \textup{(ii)} holds on planar convex polygons~\cite{KelloggOsborn1976} and bounded $C^{1,1}$ domains~\cite{BeiraoDaVeiga1997}.
Under \Cref{ass:discrete-error}, we have the following fully discrete optimal error estimate.

\begin{theorem}\label{thm:discrete}
Suppose that \Cref{ass:discrete-error} holds and that \eqref{eq:ns} has a solution satisfying
\begin{equation}\label{eq:discrete-regularity}
 \bm{u}\in W^{3,\infty}(0,T;\bm{H}^{k+1}(\Omega)\cap V),\qquad
 p\in W^{3,\infty}(0,T;H^k(\Omega)\cap Q).
\end{equation}
For all sufficiently small $h,\tau>0$, the solution of the BDF2 finite element method \eqref{eq:scheme} with initial data \eqref{eq:initial-extractor}--\eqref{eq:initial-history} satisfies
\begin{align}
 \max_{0\le n\le N}\norm{\bm{u}_h^n-\bm{u}(t_n)}
 &\le C(h^{k+1}+\tau^2),\label{eq:main-L2}\\
 \max_{0\le n\le N}\bigl(\norm{\bm{u}_h^n-\bm{u}(t_n)}_V+\norm{p_h^n-p(t_n)}\bigr)
 &\le C(h^k+\tau^2),\label{eq:main-endpoint}
\end{align}
where $C$ is independent of $h$ and $\tau$.
\end{theorem}

\begin{remark}\label{rem:other-elements}
The proposed method and its analysis can also be extended to other classical inf--sup stable finite element pairs, such as the MINI element~\cite{ArnoldBrezziFortin1984}, as well as the Bernardi--Raugel~\cite{BernardiRaugel1985} and nonconforming Crouzeix--Raviart~\cite{CrouzeixRaviart1973} pairs with piecewise constant pressures.
Such extensions require some modifications to the formulation and analysis, which are omitted here for brevity.
\end{remark}

In \Cref{sec:continuous,sec:discrete}, we prove \Cref{thm:continuous,thm:discrete}. 

\section{Error analysis of the continuous artificial compressibility system}\label{sec:continuous}

In this section, we prove \Cref{thm:continuous}.
The key ingredient of the proof is to measure the error against the comparison pair $(\widetilde{\bm{u}}^\eps,\widetilde{p}^\eps)$ in \eqref{eq:continuous-comparison-functions}, which matches the slow component of the asymptotic expansion in \Cref{sec:main-results-continuous} and eliminates the continuity residual in the error equations.
We first present preliminary estimates in \Cref{sec:continuous-notation}, then derive the error equations along with initial and residual bounds in \Cref{sec:continuous-initialization}, and finally complete the proof in \Cref{sec:continuous-error}.

\subsection{Preliminaries}\label{sec:continuous-notation}

We begin by introducing some notation for the error analysis. 
Throughout this section, $C$ denotes a generic positive constant independent of $\eps$.
For brevity, we write $L^p_tY=L^p(0,T;Y)$, $W^{m,p}_tY=W^{m,p}(0,T;Y)$, and $H^m_tY=H^m(0,T;Y)$ for any Banach space $Y$, $1\le p\le\infty$, and integer $m\ge1$ in the proofs below.

For every $(\bm{v},q)\in V\times Q$ and almost every $t\in(0,T)$, the weak formulation of \eqref{eq:ns} reads
\begin{equation}\label{eq:NS-weak}
 \begin{aligned}
  \dual{\partial_t\bm{u}}{\bm{v}}+\nu(\nabla\bm{u},\nabla\bm{v})
   +\dual{\mathcal{N}(\bm{u},\bm{u})}{\bm{v}}-(p,\Div\bm{v})
   &=\dual{\bm{f}}{\bm{v}},\\
  (\Div\bm{u},q)&=0,
 \end{aligned}
\end{equation}
where $\mathcal{N}(\bm{u},\bm{u})=(\bm{u}\cdot\nabla)\bm{u}$ since $\Div\bm{u}=0$.
Similarly, the weak formulation of \eqref{eq:ac} is
\begin{equation}\label{eq:AC-weak}
 \begin{aligned}
  \dual{\partial_t\bm{u}^\eps}{\bm{v}}+\nu(\nabla\bm{u}^\eps,\nabla\bm{v})
   +\dual{\mathcal{N}(\bm{u}^\eps,\bm{u}^\eps)}{\bm{v}}-(p^\eps,\Div\bm{v})
   &=\dual{\bm{f}}{\bm{v}},\\
  \eps(\partial_t p^\eps,q)+(\Div\bm{u}^\eps,q)&=0.
 \end{aligned}
\end{equation}

We first summarize the skew-symmetry and continuity properties of the convection operator \eqref{eq:convection}.

\begin{lemma}\label{lem:continuous-convection}
There exists a constant $C_{\mathcal{N}}>0$ depending only on $\Omega$ such that
\begin{align}
 \dual{\mathcal{N}(\bm{u},\bm{w})}{\bm{w}}&=0,
 &&\forall \bm{u},\bm{w}\in V,\label{eq:continuous-convection-cancellation}\\
 \norm{\mathcal{N}(\bm{u},\bm{w})}_{V'}&\le C_{\mathcal{N}}\norm{\bm{u}}_V\norm{\bm{w}}_V,
 &&\forall \bm{u},\bm{w}\in V,\label{eq:continuous-convection-weak}\\
 \norm{\mathcal{N}(\bm{u},\bm{w})}_{V'}+\norm{\mathcal{N}(\bm{w},\bm{u})}_{V'}
 &\le C_{\mathcal{N}}\norm{\bm{u}}_\X\norm{\bm{w}},
 &&\forall \bm{u}\in\X,\ \bm{w}\in V.\label{eq:continuous-convection-mixed}
\end{align}
\end{lemma}

\begin{proof}
For $\bm{u},\bm{w},\bm{v}\in V$, integration by parts gives
\begin{equation}\label{eq:continuous-convection-skew-form}
 \dual{\mathcal{N}(\bm{u},\bm{w})}{\bm{v}}
 =\frac12\int_\Omega\bigl[(\bm{u}\cdot\nabla)\bm{w}\cdot\bm{v}
   -(\bm{u}\cdot\nabla)\bm{v}\cdot\bm{w}\bigr]\,d\bm{x},
\end{equation}
and setting $\bm{v}=\bm{w}$ gives \eqref{eq:continuous-convection-cancellation}.
Applying H\"older's inequality and the Sobolev embedding $V\hookrightarrow\bm{L}^4(\Omega)$, we have
\[
 |\dual{\mathcal{N}(\bm{u},\bm{w})}{\bm{v}}|
 \le \norm{\bm{u}}_{L^4}\norm{\nabla\bm{w}}\norm{\bm{v}}_{L^4}
     +\tfrac12\norm{\Div\bm{u}}\norm{\bm{w}}_{L^4}\norm{\bm{v}}_{L^4}
 \le C\norm{\bm{u}}_V\norm{\bm{w}}_V\norm{\bm{v}}_V,
\]
which implies \eqref{eq:continuous-convection-weak}.
For $\bm{u}\in\X$ and $\bm{w},\bm{v}\in V$, integrating by parts gives
\[
 \dual{\mathcal{N}(\bm{u},\bm{w})}{\bm{v}}
 =-\int_\Omega(\bm{u}\cdot\nabla)\bm{v}\cdot\bm{w}\,d\bm{x}
  -\frac12\int_\Omega(\Div\bm{u})(\bm{w}\cdot\bm{v})\,d\bm{x}.
\]
By H\"older's inequality and the Sobolev embedding $V\hookrightarrow\bm{L}^6(\Omega)$, 
\[
 |\dual{\mathcal{N}(\bm{u},\bm{w})}{\bm{v}}|
 \le \norm{\bm{u}}_{L^\infty}\norm{\nabla\bm{v}}\norm{\bm{w}}
     +\tfrac12\norm{\Div\bm{u}}_{L^3}\norm{\bm{w}}\norm{\bm{v}}_{L^6}
 \le C\norm{\bm{u}}_\X\norm{\bm{w}}\norm{\bm{v}}_V.
\]
Exchanging $\bm{u}$ and $\bm{w}$ in \eqref{eq:continuous-convection-skew-form} similarly gives
\[
 |\dual{\mathcal{N}(\bm{w},\bm{u})}{\bm{v}}|
 \le \tfrac12\norm{\bm{w}}\norm{\nabla\bm{u}}_{L^3}\norm{\bm{v}}_{L^6}
     +\tfrac12\norm{\bm{w}}\norm{\nabla\bm{v}}\norm{\bm{u}}_{L^\infty}
 \le C\norm{\bm{u}}_\X\norm{\bm{w}}\norm{\bm{v}}_V.
\]
Combining the last two estimates proves \eqref{eq:continuous-convection-mixed}.
\end{proof}

By the continuous inf--sup condition~\cite[p.~81]{GiraultRaviart1986}, there exists a constant $\beta>0$ depending only on $\Omega$ such that
\begin{equation}\label{eq:continuous-infsup}
 \beta\norm{q}\le \sup_{\bm{0}\ne\bm{v}\in V}\frac{(q,\Div\bm{v})}{\norm{\bm{v}}_V},
 \qquad \forall q\in Q.
\end{equation}
Consequently, for every $(\bm{F},g)\in V'\times Q$, there exists a unique pair $(\bm{v},q)\in V\times Q$ satisfying the weak Stokes problem
\begin{equation}\label{eq:continuous-weak-stokes-problem}
 \begin{aligned}
  \nu(\nabla\bm{v},\nabla\bm{\varphi})-(q,\Div\bm{\varphi})
   &=\dual{\bm{F}}{\bm{\varphi}},\\
  (\Div\bm{v},\psi)&=(g,\psi),
 \end{aligned}
 \qquad \forall (\bm{\varphi},\psi)\in V\times Q,
\end{equation}
together with the stability estimate
\begin{equation}\label{eq:continuous-weak-stokes-estimate}
 \norm{\bm{v}}_V+\norm{q}\le C\bigl(\norm{\bm{F}}_{V'}+\norm{g}\bigr),
\end{equation}
where $C$ depends only on $\Omega$ and $\nu$.

Finally, we record the integral form of Gronwall's inequality \cite{Gronwall1919}. 

\begin{lemma}[Gronwall's inequality]\label{lem:gronwall}
Let $T_*>0$, and let $y\in C([0,T_*])$ and $b,\lambda\in L^1(0,T_*)$ be nonnegative functions.
Suppose that for some constant $K\ge0$,
\[
 y(t)+\int_0^t b(s)\,ds
 \le K+\int_0^t \lambda(s)y(s)\,ds
 \qquad \forall t\in[0,T_*].
\]
Then, for every $t\in[0,T_*]$,
\begin{equation}\label{eq:gronwall}
 y(t)+\int_0^t b(s)\,ds
 \le K\exp\left(\int_0^t \lambda(s)\,ds\right).
\end{equation}
\end{lemma}

\subsection{Error equations and preliminary estimates}\label{sec:continuous-initialization}

Throughout the rest of this section, we work under the assumptions of \Cref{thm:continuous}.
To prove \Cref{thm:continuous}, we split the error using the comparison pair $(\widetilde{\bm{u}}^\eps,\widetilde{p}^\eps)=(\bm{u}+\eps\bm{w}_*,p)$ introduced in \eqref{eq:continuous-comparison-functions}, where $(\bm{w}_*,\rho_*)\in V\times Q$ solves the Stokes lifting problem \eqref{eq:comparison-stokes-lifting}.
Since $-\partial_t p\in H^2_tQ$ and the Stokes lifting \eqref{eq:continuous-weak-stokes-problem}--\eqref{eq:continuous-weak-stokes-estimate} is linear, bounded, and independent of $t$, we have $\bm{w}_*\in H^2_tV\hookrightarrow C^1([0,T];V)$ with
\begin{equation}\label{eq:continuous-lifting-regularity}
 \norm{\bm{w}_*}_{L^\infty_tV}+\norm{\partial_t\bm{w}_*}_{L^\infty_tV}
 \le C\norm{\bm{w}_*}_{H^2_tV}
 \le C\norm{p}_{H^3_tQ}.
\end{equation}
We define the errors relative to the comparison pair by
\[
 \bm{e}=\widetilde{\bm{u}}^\eps-\bm{u}^\eps,\qquad
 \eta=\widetilde{p}^\eps-p^\eps=p-p^\eps.
\]
Since $\widetilde{\bm{u}}^\eps-\bm{u}=\eps\bm{w}_*$, the triangle inequality and \eqref{eq:continuous-lifting-regularity} give the error splitting
\begin{equation}\label{eq:continuous-error-splitting}
 \begin{aligned}
  \norm{\bm{u}^\eps-\bm{u}}_{L^\infty_tV}
  +\norm{p^\eps-p}_{L^\infty_tQ}
  &\le \norm{\widetilde{\bm{u}}^\eps-\bm{u}}_{L^\infty_tV}
      +\norm{\bm{e}}_{L^\infty_tV}+\norm{\eta}_{L^\infty_tQ}\\
  &\le C\eps+\norm{\bm{e}}_{L^\infty_tV}+\norm{\eta}_{L^\infty_tQ},
 \end{aligned}
\end{equation}
so the proof of \Cref{thm:continuous} reduces to establishing $O(\eps)$ bounds for $\bm{e}$ in $L^\infty_tV$ and $\eta$ in $L^\infty_tQ$.

To derive the equations governing $(\bm{e},\eta)$, note first that $\Div\bm{u}=0$ and $\Div\bm{w}_*=-\partial_t p$ imply $\eps\partial_t\widetilde{p}^\eps+\Div\widetilde{\bm{u}}^\eps=0$.
Substituting $\bm{u}=\widetilde{\bm{u}}^\eps-\eps\bm{w}_*$ and $p=\widetilde{p}^\eps$ into \eqref{eq:NS-weak}, we find that $(\widetilde{\bm{u}}^\eps,\widetilde{p}^\eps)$ satisfies
\begin{equation}\label{eq:continuous-comparison-system}
 \begin{aligned}
  \dual{\partial_t\widetilde{\bm{u}}^\eps}{\bm{v}}
   +\nu(\nabla\widetilde{\bm{u}}^\eps,\nabla\bm{v})
   +\dual{\mathcal{N}(\widetilde{\bm{u}}^\eps,\widetilde{\bm{u}}^\eps)}{\bm{v}}
   -(\widetilde{p}^\eps,\Div\bm{v})
   &=\dual{\bm{f}+\bm{R}^\eps}{\bm{v}},\\
  \eps(\partial_t\widetilde{p}^\eps,q)+(\Div\widetilde{\bm{u}}^\eps,q)&=0,
 \end{aligned}
\end{equation}
for all $(\bm{v},q)\in V\times Q$ and almost every $t\in(0,T)$, where the momentum residual $\bm{R}^\eps(t)\in V'$ is given by
\begin{equation}\label{eq:continuous-residual}
 \dual{\bm{R}^\eps}{\bm{v}}
 =\eps(\partial_t\bm{w}_*,\bm{v})
  +\nu\eps(\nabla\bm{w}_*,\nabla\bm{v})
  +\dual{\mathcal{N}(\widetilde{\bm{u}}^\eps,\widetilde{\bm{u}}^\eps)
        -\mathcal{N}(\bm{u},\bm{u})}{\bm{v}}.
\end{equation}
Using $\bm{u}^\eps=\widetilde{\bm{u}}^\eps-\bm{e}$ and the bilinearity of $\mathcal{N}$, we write the convection difference as
\[
 \bm{G}(\bm{e})
 =\mathcal{N}(\widetilde{\bm{u}}^\eps,\widetilde{\bm{u}}^\eps)
  -\mathcal{N}(\bm{u}^\eps,\bm{u}^\eps)
 =\mathcal{N}(\widetilde{\bm{u}}^\eps,\bm{e})
  +\mathcal{N}(\bm{e},\widetilde{\bm{u}}^\eps)
  -\mathcal{N}(\bm{e},\bm{e}).
\]
Subtracting \eqref{eq:AC-weak} from \eqref{eq:continuous-comparison-system} then gives the weak error equations: for all $(\bm{v},q)\in V\times Q$ and almost every $t\in(0,T)$,
\begin{subequations}\label{eq:continuous-error-equations}
 \begin{align}
  \dual{\partial_t\bm{e}}{\bm{v}}+\nu(\nabla\bm{e},\nabla\bm{v})
   +\dual{\bm{G}(\bm{e})}{\bm{v}}
   -(\eta,\Div\bm{v})
   &=\dual{\bm{R}^\eps}{\bm{v}},\label{eq:continuous-error-momentum}\\
  \eps(\partial_t\eta,q)+(\Div\bm{e},q)&=0.\label{eq:continuous-error-continuity}
 \end{align}
\end{subequations}

Note that this choice of the comparison pair eliminates the continuity residual $\eps\partial_t p$ from \eqref{eq:continuous-error-continuity}.
Without this correction, the time-differentiated energy analysis in \Cref{sec:continuous-error} would involve $\eps(\partial_{tt}p,\partial_t\eta)$.
Since $\partial_t\eta$ enters with weight $\sqrt{\eps}$, a direct estimate of this term would give only an $O(\sqrt{\eps})$ bound in the energy norm.
Instead, the $O(\eps)$ velocity correction shifts the discrepancy to the momentum equation, where the contribution of $\partial_t\bm{R}^\eps$ is controlled via the $\eps$-independent viscous dissipation.
We next estimate the momentum residual $\bm{R}^\eps$ and its time derivative.

\begin{lemma}\label{lem:continuous-residual}
Under the assumptions of \Cref{thm:continuous}, for $0<\eps\le1$, we have $\bm{R}^\eps\in H^1_tV'$ and
\begin{equation}\label{eq:continuous-residual-bound}
 \norm{\bm{R}^\eps}_{H^1_tV'}+\norm{\bm{R}^\eps}_{L^\infty_tV'}\le C\eps.
\end{equation}
\end{lemma}

\begin{proof}
Since $\widetilde{\bm{u}}^\eps=\bm{u}+\eps\bm{w}_*$, the bilinearity of $\mathcal{N}$ gives
\[
 \mathcal{N}(\widetilde{\bm{u}}^\eps,\widetilde{\bm{u}}^\eps)-\mathcal{N}(\bm{u},\bm{u})
 =\eps\bigl[\mathcal{N}(\bm{u},\bm{w}_*)+\mathcal{N}(\bm{w}_*,\bm{u})\bigr]
  +\eps^2\mathcal{N}(\bm{w}_*,\bm{w}_*).
\]
For any $\bm{v}\in V$, the Cauchy--Schwarz inequality implies $|(\partial_t\bm{w}_*,\bm{v})|\le\norm{\partial_t\bm{w}_*}\norm{\bm{v}}\le C\norm{\partial_t\bm{w}_*}_V\norm{\bm{v}}_V$ and $|(\nabla\bm{w}_*,\nabla\bm{v})|\le\norm{\bm{w}_*}_V\norm{\bm{v}}_V$.
Combining these bounds with \eqref{eq:continuous-convection-weak}, we obtain, for $0<\eps\le1$,
\[
 \norm{\bm{R}^\eps}_{V'}
 \le C\eps\bigl(\norm{\partial_t\bm{w}_*}_V+\norm{\bm{w}_*}_V
     +\norm{\bm{u}}_V\norm{\bm{w}_*}_V+\eps\norm{\bm{w}_*}_V^2\bigr).
\]
Since $\bm{u}\in H^1_t\X\hookrightarrow L^\infty_tV$ and $\norm{\bm{w}_*}_{L^\infty_tV}+\norm{\partial_t\bm{w}_*}_{L^\infty_tV}\le C$ by \eqref{eq:continuous-lifting-regularity}, integrating in time gives $\norm{\bm{R}^\eps}_{L^2_tV'}\le C\eps$.

Differentiating \eqref{eq:continuous-residual} in time by the product rule for the bounded bilinear operator $\mathcal{N}:V\times V\to V'$, we find, for all $\bm{v}\in V$,
\[
 \begin{aligned}
  \dual{\partial_t\bm{R}^\eps}{\bm{v}}
  &=\eps(\partial_{tt}\bm{w}_*,\bm{v})
    +\nu\eps(\nabla\partial_t\bm{w}_*,\nabla\bm{v})
    +\eps^2\dual{\mathcal{N}(\partial_t\bm{w}_*,\bm{w}_*)
                +\mathcal{N}(\bm{w}_*,\partial_t\bm{w}_*)}{\bm{v}}\\
  &\quad+\eps\dual{\mathcal{N}(\partial_t\bm{u},\bm{w}_*)
                  +\mathcal{N}(\bm{u},\partial_t\bm{w}_*)
                  +\mathcal{N}(\partial_t\bm{w}_*,\bm{u})
                  +\mathcal{N}(\bm{w}_*,\partial_t\bm{u})}{\bm{v}}.
 \end{aligned}
\]
Applying the Cauchy--Schwarz inequality and \eqref{eq:continuous-convection-weak} as above, we obtain
\[
 \begin{aligned}
  \norm{\partial_t\bm{R}^\eps}_{V'}
  &\le C\eps\bigl(\norm{\partial_{tt}\bm{w}_*}_V+\norm{\partial_t\bm{w}_*}_V
       +\norm{\partial_t\bm{u}}_V\norm{\bm{w}_*}_V\bigr)\\
  &\quad+C\eps\bigl(\norm{\bm{u}}_V+\eps\norm{\bm{w}_*}_V\bigr)
        \norm{\partial_t\bm{w}_*}_V.
 \end{aligned}
\]
Since $\partial_{tt}\bm{w}_*,\partial_t\bm{u}\in L^2_tV$ and $\bm{u},\bm{w}_*,\partial_t\bm{w}_*\in L^\infty_tV$, taking the $L^2(0,T)$ norm gives $\norm{\partial_t\bm{R}^\eps}_{L^2_tV'}\le C\eps$, and hence $\norm{\bm{R}^\eps}_{H^1_tV'}\le C\eps$.
Finally, the one-dimensional Sobolev embedding $H^1_tV'\hookrightarrow C([0,T];V')$ implies $\norm{\bm{R}^\eps}_{L^\infty_tV'}\le C\norm{\bm{R}^\eps}_{H^1_tV'}$, which completes the proof of \eqref{eq:continuous-residual-bound}.
\end{proof}

To justify evaluating the error equations \eqref{eq:continuous-error-equations} pointwise on $[0,T]$ and differentiating them in time, we now discuss the time regularity of $(\bm{e},\eta)$.
By \eqref{eq:continuous-regularity}, \eqref{eq:continuous-ac-regularity}, and \eqref{eq:continuous-lifting-regularity}, we have $\widetilde{\bm{u}}^\eps,\bm{e}\in H^1_tV\hookrightarrow C([0,T];V)$ and $\eta\in H^2_tQ\hookrightarrow C^1([0,T];Q)$.
Moreover, $\bm{G}(\bm{e})\in H^1_tV'$ by \eqref{eq:continuous-convection-weak} and $\bm{R}^\eps\in H^1_tV'$ by \Cref{lem:continuous-residual}, so every term in \eqref{eq:continuous-error-momentum} except $\partial_t\bm{e}$ belongs to $H^1_tV'\hookrightarrow C([0,T];V')$.
Hence $\partial_t\bm{e}\in H^1_tV'$, and combining this with $\bm{e}\in H^1_tV$ gives $\partial_t\bm{e}\in L^2_tV\cap H^1_tV'$.
By the Lions--Magenes theorem \cite[Chapter~1]{LionsMagenes1972}, we then obtain
\begin{equation}\label{eq:continuous-error-regularity}
 \partial_t\bm{e}\in C([0,T];\bm{L}^2(\Omega)).
\end{equation}
In particular, all terms in \eqref{eq:continuous-error-momentum} belong to $C([0,T];V')$, and the initial traces $\bm{e}(0)\in V$, $\partial_t\bm{e}(0)\in\bm{L}^2(\Omega)$, and $\eta(0),\partial_t\eta(0)\in Q$ are well defined.
We now estimate these initial errors under the prepared initial data.

\begin{lemma}\label{lem:continuous-initial-energies}
Under the assumptions of \Cref{thm:continuous}, for $0<\eps\le1$, the initial errors under the prepared initial data \eqref{eq:formal-prepared-data} satisfy
\begin{equation}\label{eq:continuous-initial-energy-bounds}
 \bm{e}(0)=\bm{0},\qquad \partial_t\eta(0)=0,\qquad \norm{\partial_t\bm{e}(0)}\le C\eps.
\end{equation}
\end{lemma}

\begin{proof}
Comparing \eqref{eq:formal-prepared-data} with \eqref{eq:continuous-comparison-functions} at $t=0$ gives $\bm{e}(0)=\bm{0}$ and $\eta(0)=-\eps\rho_*(0)$, where $(\bm{w}_*(0),\rho_*(0))\in V\times Q$ solves \eqref{eq:comparison-stokes-lifting} at $t=0$.
Evaluating \eqref{eq:continuous-error-continuity} at $t=0$ with $\bm{e}(0)=\bm{0}$ implies $\partial_t\eta(0)=0$.

Since all terms in \eqref{eq:continuous-error-momentum} belong to $C([0,T];V')$, evaluating \eqref{eq:continuous-error-momentum} at $t=0$ and using $\bm{e}(0)=\bm{0}$ and $\eta(0)=-\eps\rho_*(0)$ gives
\[
 (\partial_t\bm{e}(0),\bm{v})+\eps(\rho_*(0),\Div\bm{v})
 =\dual{\bm{R}^\eps(0)}{\bm{v}},
 \qquad \forall \bm{v}\in V.
\]
By the Stokes lifting equation \eqref{eq:comparison-stokes-lifting} at $t=0$, the pressure term $\eps(\rho_*(0),\Div\bm{v})$ equals $\nu\eps(\nabla\bm{w}_*(0),\nabla\bm{v})$, which cancels the viscous term in $\dual{\bm{R}^\eps(0)}{\bm{v}}$ and leaves
\begin{equation}\label{eq:continuous-initial-derivative}
 \partial_t\bm{e}(0)=\eps\bm{a}_0+\eps^2\bm{b}_0
 \quad\text{in }V',
\end{equation}
where
\[
 \bm{a}_0=\partial_t\bm{w}_*(0)+\mathcal{N}(\bm{u}_0,\bm{w}_*(0))
          +\mathcal{N}(\bm{w}_*(0),\bm{u}_0),\qquad
 \bm{b}_0=\mathcal{N}(\bm{w}_*(0),\bm{w}_*(0)).
\]
Since $\bm{u}_0\in\X$ and $\bm{w}_*(0),\partial_t\bm{w}_*(0)\in V$, H\"older's inequality and the embedding $V\hookrightarrow\bm{L}^6(\Omega)$ imply $\bm{a}_0\in\bm{L}^2(\Omega)$.
Moreover, $\partial_t\bm{e}(0)\in\bm{L}^2(\Omega)$ by \eqref{eq:continuous-error-regularity}, so rearranging \eqref{eq:continuous-initial-derivative} shows that $\bm{b}_0=\eps^{-2}\bigl(\partial_t\bm{e}(0)-\eps\bm{a}_0\bigr)\in\bm{L}^2(\Omega)$.
Because $\bm{b}_0=\mathcal{N}(\bm{w}_*(0),\bm{w}_*(0))$ depends only on $\bm{w}_*(0)$ and not on $\eps$, \eqref{eq:continuous-initial-derivative} gives $\norm{\partial_t\bm{e}(0)}\le\eps(\norm{\bm{a}_0}+\norm{\bm{b}_0})\le C\eps$ for all $0<\eps\le1$, which completes the proof.
\end{proof}

\subsection{Error estimates}\label{sec:continuous-error}

With the error equations and preliminary estimates established in \Cref{sec:continuous-initialization}, we now complete the proof of \Cref{thm:continuous}.

\begin{proof}[Proof of \Cref{thm:continuous}]
Since $\eta\in H^2_tQ$ and $\partial_t\bm{e}\in L^2_tV\cap H^1_tV'$, we may differentiate the error equations \eqref{eq:continuous-error-equations} with respect to $t$ to obtain, for all $(\bm{v},q)\in V\times Q$ and almost every $t\in(0,T)$,
\[
 \begin{aligned}
  \dual{\partial_{tt}\bm{e}}{\bm{v}}
   +\nu(\nabla\partial_t\bm{e},\nabla\bm{v})
   +\dual{\partial_t\bm{G}(\bm{e})}{\bm{v}}
   -(\partial_t\eta,\Div\bm{v})
   &=\dual{\partial_t\bm{R}^\eps}{\bm{v}},\\
  \eps(\partial_{tt}\eta,q)+(\Div\partial_t\bm{e},q)&=0.
 \end{aligned}
\]
By the product rule for the bilinear operator $\mathcal{N}$,
\[
 \begin{aligned}
  \partial_t\bm{G}(\bm{e})
  &=\mathcal{N}(\partial_t\widetilde{\bm{u}}^\eps,\bm{e})
    +\mathcal{N}(\widetilde{\bm{u}}^\eps,\partial_t\bm{e})
    +\mathcal{N}(\partial_t\bm{e},\widetilde{\bm{u}}^\eps)
    +\mathcal{N}(\bm{e},\partial_t\widetilde{\bm{u}}^\eps)\\
  &\quad-\mathcal{N}(\partial_t\bm{e},\bm{e})
    -\mathcal{N}(\bm{e},\partial_t\bm{e}).
 \end{aligned}
\]
Testing the differentiated system with $(\bm{v},q)=(\partial_t\bm{e},\partial_t\eta)$ and adding the two equations, we see that the pressure--divergence coupling $(\partial_t\eta,\Div\partial_t\bm{e})$ cancels, while $\dual{\mathcal{N}(\widetilde{\bm{u}}^\eps,\partial_t\bm{e})}{\partial_t\bm{e}}=0$ and $\dual{\mathcal{N}(\bm{e},\partial_t\bm{e})}{\partial_t\bm{e}}=0$ by the skew-symmetry property in \Cref{lem:continuous-convection}.
Defining the time-derivative error energy
\begin{equation}\label{eq:continuous-error-variables}
 \EE_1=\norm{\partial_t\bm{e}}^2+\eps\norm{\partial_t\eta}^2,
\end{equation}
we obtain
\begin{equation}\label{eq:continuous-differentiated-energy}
 \begin{aligned}
  \frac12\frac{d}{dt}\EE_1+\nu\norm{\partial_t\bm{e}}_V^2
  &=\dual{\partial_t\bm{R}^\eps}{\partial_t\bm{e}}
    -\dual{\mathcal{N}(\partial_t\bm{e},\widetilde{\bm{u}}^\eps)}{\partial_t\bm{e}}\\
  &\quad-\dual{\mathcal{N}(\partial_t\widetilde{\bm{u}}^\eps,\bm{e})
               +\mathcal{N}(\bm{e},\partial_t\widetilde{\bm{u}}^\eps)}{\partial_t\bm{e}}
    +\dual{\mathcal{N}(\partial_t\bm{e},\bm{e})}{\partial_t\bm{e}}.
 \end{aligned}
\end{equation}

To absorb the quadratic error term $\dual{\mathcal{N}(\partial_t\bm{e},\bm{e})}{\partial_t\bm{e}}$, set $\delta=\min\{1,\nu/(8C_{\mathcal{N}})\}$, with $C_{\mathcal{N}}$ from \Cref{lem:continuous-convection}, and define
\begin{equation}\label{eq:continuous-bootstrap}
 T_0=\sup\left\{t\in[0,T]:\sup_{0\le s\le t}\norm{\bm{e}(s)}_V\le\delta\right\}.
\end{equation}
Since $\bm{e}\in C([0,T];V)$ and $\bm{e}(0)=\bm{0}$ by \Cref{lem:continuous-initial-energies}, we have $T_0>0$. 
Using $\widetilde{\bm{u}}^\eps=\bm{u}+\eps\bm{w}_*$ and $\partial_t\widetilde{\bm{u}}^\eps=\partial_t\bm{u}+\eps\partial_t\bm{w}_*$, we bound the right-hand side terms in \eqref{eq:continuous-differentiated-energy} on $(0,T_0)$ via \eqref{eq:continuous-convection-weak}--\eqref{eq:continuous-convection-mixed} in \Cref{lem:continuous-convection}:
\[
 \begin{aligned}
  |\dual{\partial_t\bm{R}^\eps}{\partial_t\bm{e}}|
  &\le \norm{\partial_t\bm{R}^\eps}_{V'}\norm{\partial_t\bm{e}}_V,\\
  |\dual{\mathcal{N}(\partial_t\bm{e},\widetilde{\bm{u}}^\eps)}{\partial_t\bm{e}}|
  &\le C_{\mathcal{N}}\norm{\bm{u}}_\X\norm{\partial_t\bm{e}}\norm{\partial_t\bm{e}}_V
       +C_{\mathcal{N}}\eps\norm{\bm{w}_*}_V\norm{\partial_t\bm{e}}_V^2,\\
  |\dual{\mathcal{N}(\partial_t\widetilde{\bm{u}}^\eps,\bm{e})
        +\mathcal{N}(\bm{e},\partial_t\widetilde{\bm{u}}^\eps)}{\partial_t\bm{e}}|
  &\le C_{\mathcal{N}}\bigl(\norm{\partial_t\bm{u}}_\X\norm{\bm{e}}
       +2\eps\norm{\partial_t\bm{w}_*}_V\norm{\bm{e}}_V\bigr)
       \norm{\partial_t\bm{e}}_V,\\
  |\dual{\mathcal{N}(\partial_t\bm{e},\bm{e})}{\partial_t\bm{e}}|
  &\le C_{\mathcal{N}}\norm{\bm{e}}_V\norm{\partial_t\bm{e}}_V^2
   \le \frac{\nu}{8}\norm{\partial_t\bm{e}}_V^2.
 \end{aligned}
\]
Take $\eps\in(0,1]$ sufficiently small so that $C_{\mathcal{N}}\eps\norm{\bm{w}_*}_{L^\infty_tV}\le\nu/8$.
Applying Young's inequality to absorb the remaining $\norm{\partial_t\bm{e}}_V$ factors into the viscous term on the left-hand side of \eqref{eq:continuous-differentiated-energy}, we obtain, for almost every $s\in(0,T_0)$,
\begin{equation}\label{eq:continuous-differentiated-energy-inequality}
 \begin{aligned}
  \frac{d}{ds}\EE_1(s)+\nu\norm{\partial_t\bm{e}(s)}_V^2
  &\le C\norm{\bm{u}(s)}_\X^2\EE_1(s)
       +C\norm{\partial_t\bm{u}(s)}_\X^2\norm{\bm{e}(s)}^2\\
  &\quad+C\eps^2\norm{\partial_t\bm{w}_*(s)}_V^2\norm{\bm{e}(s)}_V^2
       +C\norm{\partial_t\bm{R}^\eps(s)}_{V'}^2.
 \end{aligned}
\end{equation}

Since $\bm{e}(0)=\bm{0}$, we have $\bm{e}(s)=\int_0^s\partial_t\bm{e}(\varsigma)\,d\varsigma$, and the Cauchy--Schwarz inequality gives
\[
 \norm{\bm{e}(s)}^2
 \le s\int_0^s\norm{\partial_t\bm{e}(\varsigma)}^2\,d\varsigma
 \le T\int_0^t\EE_1(\varsigma)\,d\varsigma
 \qquad \forall\,0\le s\le t\le T_0.
\]
Integrating \eqref{eq:continuous-differentiated-energy-inequality} over $(0,t)$ for $t\in[0,T_0]$, and using $\norm{\bm{e}(s)}_V\le\delta\le1$, $\norm{\bm{u}}_{H^1_t\X}\le C$, $\norm{\partial_t\bm{w}_*}_{L^\infty_tV}\le C$, the residual bound in \Cref{lem:continuous-residual}, and the initial bound $\EE_1(0)\le C\eps^2$ implied by \Cref{lem:continuous-initial-energies}, we find
\[
 \EE_1(t)+\nu\int_0^t\norm{\partial_t\bm{e}(s)}_V^2\,ds
 \le C\eps^2+C\int_0^t\bigl(1+\norm{\bm{u}(s)}_\X^2\bigr)\EE_1(s)\,ds
 \qquad \forall t\in[0,T_0].
\]
Applying Gronwall's inequality (\Cref{lem:gronwall}) on $[0,T_0]$ gives
\begin{equation}\label{eq:continuous-differentiated-energy-bound}
 \sup_{0\le t\le T_0}\EE_1(t)
 +\nu\int_0^{T_0}\norm{\partial_t\bm{e}(s)}_V^2\,ds
 \le C\eps^2,
\end{equation}
where $C$ is independent of $T_0$ and $\eps$.
Using $\bm{e}(t)=\int_0^t\partial_t\bm{e}(s)\,ds$ and the Cauchy--Schwarz inequality in $V$, we deduce from \eqref{eq:continuous-differentiated-energy-bound} that
\begin{equation}\label{eq:continuous-velocity-V-bound}
 \sup_{0\le t\le T_0}\norm{\bm{e}(t)}_V
 \le \sqrt{T}\left(\int_0^{T_0}\norm{\partial_t\bm{e}(s)}_V^2\,ds\right)^{1/2}
 \le C_*\eps,
\end{equation}
with $C_*$ independent of $T_0$ and $\eps$.
Restricting $\eps$ further so that $C_*\eps\le\delta/2$, we see that if $T_0<T$, the continuity of $\bm{e}$ in $C([0,T];V)$ extends the bound $\norm{\bm{e}(t)}_V\le\delta$ beyond $T_0$, contradicting \eqref{eq:continuous-bootstrap}.
Thus $T_0=T$, and both \eqref{eq:continuous-differentiated-energy-bound} and \eqref{eq:continuous-velocity-V-bound} hold on $[0,T]$.

Finally, we recover the pressure bound from the momentum error equation \eqref{eq:continuous-error-momentum}.
Since all terms in \eqref{eq:continuous-error-momentum} belong to $C([0,T];V')$ with $\partial_t\bm{e}\in C([0,T];\bm{L}^2(\Omega))$ by \eqref{eq:continuous-error-regularity}, rearranging \eqref{eq:continuous-error-momentum} gives, for every $t\in[0,T]$ and $\bm{v}\in V$,
\[
 (\eta(t),\Div\bm{v})
 =(\partial_t\bm{e}(t),\bm{v})
  +\nu(\nabla\bm{e}(t),\nabla\bm{v})
  +\dual{\bm{G}(\bm{e}(t))}{\bm{v}}
  -\dual{\bm{R}^\eps(t)}{\bm{v}}.
\]
By the Cauchy--Schwarz inequality, $|(\partial_t\bm{e}(t),\bm{v})|\le\norm{\partial_t\bm{e}(t)}\norm{\bm{v}}\le C\norm{\partial_t\bm{e}(t)}\norm{\bm{v}}_V$, while $|\nu(\nabla\bm{e}(t),\nabla\bm{v})|\le\nu\norm{\bm{e}(t)}_V\norm{\bm{v}}_V$ and $|\dual{\bm{R}^\eps(t)}{\bm{v}}|\le\norm{\bm{R}^\eps(t)}_{V'}\norm{\bm{v}}_V$.
Moreover, recalling $\bm{G}(\bm{e})=\mathcal{N}(\widetilde{\bm{u}}^\eps,\bm{e})+\mathcal{N}(\bm{e},\widetilde{\bm{u}}^\eps)-\mathcal{N}(\bm{e},\bm{e})$, we use estimate \eqref{eq:continuous-convection-weak} in \Cref{lem:continuous-convection} to obtain
\[
 |\dual{\bm{G}(\bm{e}(t))}{\bm{v}}|
 \le C\bigl(\norm{\widetilde{\bm{u}}^\eps(t)}_V\norm{\bm{e}(t)}_V
      +\norm{\bm{e}(t)}_V^2\bigr)\norm{\bm{v}}_V.
\]
Substituting these bounds into the continuous inf--sup condition \eqref{eq:continuous-infsup}, we obtain, for every $t\in[0,T]$,
\begin{equation}\label{eq:continuous-pressure-bound}
 \begin{aligned}
  \beta\norm{\eta(t)}
  &\le \sup_{\bm{0}\ne\bm{v}\in V}\frac{(\eta(t),\Div\bm{v})}{\norm{\bm{v}}_V}\\
  &\le C\bigl(\norm{\partial_t\bm{e}(t)}
       +\nu\norm{\bm{e}(t)}_V
       +\norm{\bm{R}^\eps(t)}_{V'}\bigr)\\
  &\quad+C\bigl(\norm{\widetilde{\bm{u}}^\eps(t)}_V\norm{\bm{e}(t)}_V
       +\norm{\bm{e}(t)}_V^2\bigr)
   \le C\eps,
 \end{aligned}
\end{equation}
where the last inequality uses $\norm{\partial_t\bm{e}(t)}\le\EE_1(t)^{1/2}\le C\eps$ from \eqref{eq:continuous-error-variables} and \eqref{eq:continuous-differentiated-energy-bound}, $\norm{\bm{e}(t)}_V\le C_*\eps$ (with $\eps\le1$) from \eqref{eq:continuous-velocity-V-bound}, $\norm{\bm{R}^\eps(t)}_{V'}\le C\eps$ from \Cref{lem:continuous-residual}, and $\norm{\widetilde{\bm{u}}^\eps}_{L^\infty_tV}\le\norm{\bm{u}}_{L^\infty_tV}+\eps\norm{\bm{w}_*}_{L^\infty_tV}\le C$ from \eqref{eq:continuous-regularity} and \eqref{eq:continuous-lifting-regularity}.
Substituting \eqref{eq:continuous-velocity-V-bound} and \eqref{eq:continuous-pressure-bound} into the error splitting \eqref{eq:continuous-error-splitting} completes the proof of \eqref{eq:continuous-error}.
\end{proof}

\section{Error analysis of the fully discrete scheme}\label{sec:discrete}

In this section, we prove the unconditional energy stability of \Cref{scheme:ac} and the optimal error estimates in \Cref{thm:discrete}.
Extending the comparison strategy of \Cref{sec:continuous}, we measure the error against a discrete comparison pair obtained by adding two $O(\eps)$ velocity corrections to the Stokes projection, one reducing the continuity residual from $O(\eps)$ to $O(\eps\tau^2)$ and the other absorbing the BDF2 truncation error in the velocity derivative.
Together with optimal startup error bounds for \Cref{scheme:discrete-initialization}, this comparison pair allows us to obtain a second-order bound for the discrete time derivative of the velocity error and recover the optimal pressure estimate through the discrete inf--sup condition.
We first present preliminary estimates in \Cref{sec:discrete-notation}, then construct the comparison pair and derive the error equations and residual bounds in \Cref{sec:discrete-comparison}, analyze the prepared initialization in \Cref{sec:discrete-initialization}, and finally establish stability and complete the proof of \Cref{thm:discrete} in \Cref{sec:discrete-error}.

\subsection{Preliminaries}\label{sec:discrete-notation}

Throughout this section, $C$ denotes a generic positive constant independent of $h$, $\tau$, and $N$. 
In the error analysis, we take $0<h,\tau\le1$ without loss of generality.
We denote the discretely divergence-free subspace  by
\[
 Z_h=\ker\Bh=\bigl\{\bm{v}_h\in V_h:(\Div\bm{v}_h,q_h)=0,\ \forall q_h\in Q_h\bigr\},
\]
and the discrete dual norm on $V_h$ by 
\[
 \norm{\bm{F}_h}_{V_h'}=\sup_{\bm{0}\ne\bm{v}_h\in V_h}
 \frac{|(\bm{F}_h,\bm{v}_h)|}{\norm{\bm{v}_h}_V},
 \qquad \bm{F}_h\in V_h.
\]
Since the mesh family $\{\mathcal{T}_h\}$ is quasi-uniform, the standard inverse inequality holds on $V_h$:
\begin{equation}\label{eq:initial-inverse}
 \norm{\bm{v}_h}_V\le Ch^{-1}\norm{\bm{v}_h},
 \qquad \forall\bm{v}_h\in V_h.
\end{equation}

We first summarize the skew-symmetry and trilinear continuity properties of the discrete convection operator $\Nh$ defined in \eqref{eq:discrete-operators}. 

\begin{lemma}\label{lem:discrete-convection}
There exists a constant $C_{\mathcal{N}}>0$ depending only on $\Omega$ such that, for all $\bm{u}\in\X$, $\bm{w},\bm{z}\in V$, and $\bm{v}_h,\bm{w}_h\in V_h$,
\begin{align}
 (\Nh(\bm{w},\bm{w}_h),\bm{w}_h)&=0,\label{eq:discrete-convection-cancellation}\\
 |(\Nh(\bm{w},\bm{z}),\bm{v}_h)|
 &\le C_{\mathcal{N}}\norm{\bm{w}}_V\norm{\bm{z}}_V\norm{\bm{v}_h}_V,\label{eq:discrete-convection-weak}\\
 |(\Nh(\bm{u},\bm{w}),\bm{v}_h)|+|(\Nh(\bm{w},\bm{u}),\bm{v}_h)|
 &\le C_{\mathcal{N}}\norm{\bm{u}}_\X\norm{\bm{w}}\norm{\bm{v}_h}_V,\label{eq:discrete-convection-mixed}\\
 |(\Nh(\bm{u},\bm{w}),\bm{v}_h)|+|(\Nh(\bm{w},\bm{u}),\bm{v}_h)|
 &\le C_{\mathcal{N}}\norm{\bm{u}}_\X\norm{\bm{w}}_V\norm{\bm{v}_h}.\label{eq:initial-strong-convection}
\end{align}
Note that \eqref{eq:discrete-convection-weak} and \eqref{eq:discrete-convection-mixed} imply the corresponding $\norm{\cdot}_{V_h'}$ bounds.
\end{lemma}

\begin{proof}
Since $(\Nh(\bm{w},\bm{z}),\bm{v}_h)=\dual{\mathcal{N}(\bm{w},\bm{z})}{\bm{v}_h}$ for all $\bm{w},\bm{z}\in V$ and $\bm{v}_h\in V_h\subset V$, estimates \eqref{eq:discrete-convection-cancellation}--\eqref{eq:discrete-convection-mixed} follow directly from \Cref{lem:continuous-convection}.
Moreover, for $\bm{u}\in\X$, $\bm{w}\in V$, and $\bm{v}_h\in V_h$, H\"older's inequality and the Sobolev embedding $V\hookrightarrow\bm{L}^6(\Omega)$ give
\[
 \begin{aligned}
  |(\Nh(\bm{u},\bm{w}),\bm{v}_h)|+|(\Nh(\bm{w},\bm{u}),\bm{v}_h)|
  &\le C\bigl(\norm{\bm{u}}_{L^\infty}\norm{\nabla\bm{w}}
             +\norm{\nabla\bm{u}}_{L^3}\norm{\bm{w}}_{L^6}\bigr)\norm{\bm{v}_h}\\
  &\le C\norm{\bm{u}}_\X\norm{\bm{w}}_V\norm{\bm{v}_h},
 \end{aligned}
\]
which proves \eqref{eq:initial-strong-convection}.
\end{proof}

For any pair $(\bm{v},q)\in V\times Q$ satisfying $\Div\bm{v}=0$, we define its Stokes projection $(\widehat{\bm{v}}_h,\widehat{q}_h)=\Sh(\bm{v},q)\in Z_h\times Q_h$ by
\begin{equation}\label{eq:discrete-stokes-projection}
 \begin{aligned}
  \nu(\nabla(\widehat{\bm{v}}_h-\bm{v}),\nabla\bm{\varphi}_h)
  -(\widehat{q}_h-q,\Div\bm{\varphi}_h)&=0,
  &\qquad&\forall\bm{\varphi}_h\in V_h,\\
  (\Div\widehat{\bm{v}}_h,\psi_h)&=0,
  &\qquad&\forall\psi_h\in Q_h.
 \end{aligned}
\end{equation}
We recall the stability of the discrete Stokes problem from Brezzi's classical saddle-point theory \cite[Corollary~4.2.1]{BBF2013} and the approximation properties of the Stokes projection $\Sh$ \cite[Chapter~II, Theorems~1.8 and~1.9]{GiraultRaviart1986}.

\begin{lemma}\label{lem:discrete-stokes}
Assume that the discrete inf--sup condition \eqref{eq:discrete-infsup} holds.
Then the following statements hold:
\begin{enumerate}
\renewcommand{\theenumi}{\roman{enumi}}
\renewcommand{\labelenumi}{\textup{(\theenumi)}}
\item\label{itm:stokes-stability}
For every $(\bm{F}_h,g_h)\in V_h\times Q_h$, there exists a unique pair $(\bm{v}_h,q_h)\in V_h\times Q_h$ satisfying $\nu\Ah\bm{v}_h+\Bh^*q_h=\bm{F}_h$ and $\Bh\bm{v}_h=g_h$, with
\begin{equation}\label{eq:discrete-stokes-estimate}
 \norm{\bm{v}_h}_V+\norm{q_h}
 \le C\bigl(\norm{\bm{F}_h}_{V_h'}+\norm{g_h}\bigr).
\end{equation}
\item\label{itm:stokes-projection}
Suppose further that \Cref{ass:discrete-error} holds.
For any integer $s$ with $2\le s\le k+1$, if $\bm{v}\in\bm{H}^s(\Omega)\cap V$ and $q\in H^{s-1}(\Omega)\cap Q$ satisfy $\Div\bm{v}=0$, then $(\widehat{\bm{v}}_h,\widehat{q}_h)=\Sh(\bm{v},q)$ satisfies
\begin{equation}\label{eq:discrete-projection-bound}
 \norm{\widehat{\bm{v}}_h-\bm{v}}
 +h\norm{\widehat{\bm{v}}_h-\bm{v}}_V
 +h\norm{\widehat{q}_h-q}
 \le Ch^s\bigl(\norm{\bm{v}}_{H^s}+\norm{q}_{H^{s-1}}\bigr).
\end{equation}
\end{enumerate}
\end{lemma}

Under \Cref{ass:discrete-error} ($k\ge2$) and the regularity assumption \eqref{eq:discrete-regularity}, the Sobolev embedding $\bm{H}^{k+1}(\Omega)\cap V\hookrightarrow\X$ ($d=2,3$) implies that the exact solution satisfies
\begin{equation}\label{eq:exact-solution-X-regularity}
 \norm{\bm{u}}_{W^{3,\infty}_t(\bm{H}^{k+1}(\Omega)\cap V)}
 +\norm{\bm{u}}_{W^{3,\infty}_t\X}
 +\norm{p}_{W^{3,\infty}_t(H^k(\Omega)\cap Q)}\le C,
\end{equation}
where $C$ depends on $(\bm{u},p)$ through the norms in \eqref{eq:discrete-regularity}.
Since $\Sh$ is linear and independent of $t$, it commutes with time differentiation.
Applying \Cref{lem:discrete-stokes}\textup{(\ref{itm:stokes-projection})} with $s=k+1$ to $(\bm{u},p)$ and its first three time derivatives shows that $(\widehat{\bm{u}}_h(t),\widehat{p}_h(t))=\Sh(\bm{u}(t),p(t))\in Z_h\times Q_h$ on $[0,T]$ satisfies
\begin{equation}\label{eq:projection-time-bounds}
 \norm{\widehat{\bm{u}}_h-\bm{u}}_{W^{3,\infty}_t\bm{L}^2(\Omega)}
  +h\norm{\widehat{\bm{u}}_h-\bm{u}}_{W^{3,\infty}_tV}
  +h\norm{\widehat{p}_h-p}_{W^{3,\infty}_tQ}\le Ch^{k+1},
\end{equation}
and hence $\norm{\widehat{\bm{u}}_h}_{W^{3,\infty}_tV}+\norm{\widehat{p}_h}_{W^{3,\infty}_tQ}\le C$.

From \eqref{eq:differences}, we have $\Dt\zeta^n=\tfrac32\dt\zeta^n-\tfrac12\dt\zeta^{n-1}$ for any sequence $\{\zeta^n\}$.
For any function $\zeta$ on $[0,T]$ with values in a Banach space $Y$, we write $\zeta^n=\zeta(t_n)$ for $0\le n\le N$, and similarly $\partial_t\zeta^n=(\partial_t\zeta)(t_n)$ whenever $\partial_t\zeta$ is defined at $t_n$. 
For the starting history at $n=-1$, 
we prescribe reference values at $t_{-1}=-\tau$ by Taylor expansions at $t=0$ according to the available time regularity
\begin{subequations}\label{eq:taylor-ref-minus1-all}
 \begin{align}
  \zeta^{-1}&=\zeta(0)-\tau\partial_t\zeta(0)+\tfrac12\tau^2\partial_{tt}\zeta(0),\label{eq:taylor-ref-minus1}\\
  \zeta^{-1}&=\zeta(0)-\tau\partial_t\zeta(0),\label{eq:taylor-ref-minus1-first}
 \end{align}
\end{subequations}
using the second-order formula \eqref{eq:taylor-ref-minus1} for $\zeta\in W^{3,\infty}_tY\hookrightarrow C^2([0,T];Y)$, and the first-order formula \eqref{eq:taylor-ref-minus1-first} when only $\zeta\in W^{2,\infty}_tY\hookrightarrow C^1([0,T];Y)$ is guaranteed.
By the fundamental theorem of calculus on $[0,T]$ and \eqref{eq:taylor-ref-minus1-all} at $n=0$,
\begin{equation}\label{eq:diff-mean-value}
 \begin{aligned}
  \norm{\dt\zeta^n}_Y&\le\norm{\partial_t\zeta}_{L^\infty_tY},
  &\qquad 1\le n\le N,\\
  \norm{\dt\zeta^0}_Y&\le\norm{\partial_t\zeta(0)}_Y+\tfrac12\tau\norm{\partial_{tt}\zeta(0)}_Y,
 \end{aligned}
\end{equation}
with $\dt\zeta^0=\partial_t\zeta(0)$ and the last term absent under \eqref{eq:taylor-ref-minus1-first}.
By Taylor's formula with integral remainder, we have for all $\zeta\in W^{3,\infty}_tY$,
\begin{align}
 \norm{\Dt\zeta^n-\partial_t\zeta^n}_Y
 &\le C\tau^2\norm{\partial_{ttt}\zeta}_{L^\infty_tY},
 &&1\le n\le N,\label{eq:bdf2-truncation}\\
 \norm{\Et\zeta^n-\zeta^n}_Y
 &\le C\tau^2\norm{\partial_{tt}\zeta}_{L^\infty_tY},
 &&1\le n\le N,\label{eq:extrapolation-error}\\
 \norm{\dt(\Et\zeta^n-\zeta^n)}_Y
 &\le C\tau^2\norm{\partial_{ttt}\zeta}_{L^\infty_tY},
 &&2\le n\le N.\label{eq:diff-extrapolation-error}
\end{align}
For the energy analysis, we introduce the BDF2 $G$-stability quadratic form
\[
 \G(\zeta_1,\zeta_2)=\tfrac14\bigl(\norm{\zeta_1}^2+\norm{2\zeta_1-\zeta_2}^2\bigr)
\]
for $\zeta_1,\zeta_2$ in $L^2(\Omega)$ or $\bm{L}^2(\Omega)$.
It satisfies the norm bounds
\[
 \max\bigl\{\norm{\zeta_1}^2,\norm{2\zeta_1-\zeta_2}^2\bigr\}
 \le 4\G(\zeta_1,\zeta_2),
 \qquad
 \G(\zeta_1,\zeta_2)\le\tfrac32\bigl(\norm{\zeta_1}^2+\norm{\zeta_2}^2\bigr).
\]
Moreover, for any sequence $\{\zeta^n\}$ in $L^2(\Omega)$ or $\bm{L}^2(\Omega)$, a direct calculation gives the BDF2 energy identity~\cite{Dahlquist1978}
\begin{equation}\label{eq:bdf2-energy-identity}
 \tau(\Dt\zeta^n,\zeta^n)
 =\G(\zeta^n,\zeta^{n-1})-\G(\zeta^{n-1},\zeta^{n-2})
  +\tfrac14\norm{\delta^2\zeta^n}^2,
\end{equation}
where $\delta^2\zeta^n=\zeta^n-2\zeta^{n-1}+\zeta^{n-2}=\tau(\dt\zeta^n-\dt\zeta^{n-1})$ denotes the second backward difference.
Finally, we record the discrete Gronwall inequality~\cite[Lemma~5.1]{HeywoodRannacher1990}. 

\begin{lemma}[Discrete Gronwall inequality]\label{lem:discrete-gronwall}
For $\tau,K\ge0$, let $\{y_n\}_{n=1}^N$, $\{b_n\}_{n=1}^N$, $\{c_n\}_{n=1}^N$, and $\{\lambda_n\}_{n=1}^N$ be nonnegative sequences satisfying
\[
 y_m+\tau\sum_{n=1}^m b_n
 \le K+\tau\sum_{n=1}^m c_n+\tau\sum_{n=1}^m \lambda_n y_n,
 \qquad 1\le m\le N.
\]
If $\tau\lambda_n<1$ for all $1\le n\le N$, then for every $1\le m\le N$,
\[
 y_m+\tau\sum_{n=1}^m b_n
 \le \exp\left(\tau\sum_{n=1}^m\frac{\lambda_n}{1-\tau\lambda_n}\right)
     \left(K+\tau\sum_{n=1}^m c_n\right).
\]
\end{lemma}

\subsection{Comparison solution, error equations, and residual bounds}\label{sec:discrete-comparison}

Throughout \Cref{sec:discrete-comparison,sec:discrete-initialization}, we assume that the assumptions of \Cref{thm:discrete} hold.
In analogy with the continuous comparison pair $(\widetilde{\bm{u}}^\eps,\widetilde{p}^\eps)=(\bm{u}+\eps\bm{w}_*,p)$ in \eqref{eq:continuous-comparison-functions}, we construct a discrete comparison pair $(\widetilde{\bm{u}}_h^n,\widetilde{p}_h^n)\in V_h\times Q_h$ for $-1\le n\le N$ of the form
\begin{equation}\label{eq:discrete-comparison}
 \widetilde{\bm{u}}_h^n=\widehat{\bm{u}}_h^n+\eps\bm{\ell}_h^n,
 \qquad
 \widetilde{p}_h^n=\widehat{p}_h^n,
\end{equation}
where $(\bm{u}^{-1},p^{-1})$ and $(\widehat{\bm{u}}_h^{-1},\widehat{p}_h^{-1})\in Z_h\times Q_h$ at $n=-1$ follow the Taylor formula \eqref{eq:taylor-ref-minus1}, and $\eps\bm{\ell}_h^n\in V_h$ is an $O(\eps)$ velocity correction.
Specifically, we decompose $\bm{\ell}_h^n=\bm{w}_{*,h}^n+\bm{w}_{\tau,h}^n$ into a discrete Stokes lifting $\bm{w}_{*,h}^n$, mirroring $\bm{w}_*$ in \Cref{sec:continuous}, and a discretely divergence-free temporal correction $\bm{w}_{\tau,h}^n$ for the BDF2 truncation error. 

First, recall from \Cref{sec:continuous-initialization} that $\Div\bm{u}=0$ leaves an $O(\eps)$ residual $\eps\partial_t p$ in the artificial compressibility continuity equation, which is eliminated in \eqref{eq:continuous-comparison-system} via the comparison velocity $\widetilde{\bm{u}}^\eps=\bm{u}+\eps\bm{w}_*$, where $\bm{w}_*$ solves the Stokes lifting problem \eqref{eq:comparison-stokes-lifting}.
Analogously, since $\Bh\widehat{\bm{u}}_h^n=0$, substituting $(\widehat{\bm{u}}_h^n,\widehat{p}_h^n)$ directly into $\eps\Dt p_h^n-\Bh\bm{u}_h^n=0$ would leave an $O(\eps)$ residual $\eps\Dt\widehat{p}_h^n$.
Because the natural energy controls pressure only with weight $\sqrt{\eps}$, this residual would enter the energy estimate scaled by $\eps^{-1/2}$ and limit the error bound to $O(\sqrt{\eps})=O(\tau)$.
To match the leading part $\eps\partial_t\widehat{p}_h^n$, we define $(\bm{w}_{*,h}(t),\rho_{*,h}(t))\in V_h\times Q_h$ for each $t\in[0,T]$ by the discrete Stokes lifting
\begin{equation}\label{eq:discrete-comparison-lifting}
 \nu\Ah\bm{w}_{*,h}+\Bh^*\rho_{*,h}=\bm{0},
 \qquad \Bh\bm{w}_{*,h}=\partial_t\widehat{p}_h.
\end{equation}
Since the discrete Stokes operator in \eqref{eq:discrete-comparison-lifting} is linear, invertible, and independent of $t$, the regularity $\widehat{p}_h\in W^{3,\infty}_tQ$ from \eqref{eq:projection-time-bounds} guarantees only $\bm{w}_{*,h}\in W^{2,\infty}_tV\hookrightarrow C^1([0,T];V)$. 
Accordingly, we define $\bm{w}_{*,h}^{-1}$ by the first-order Taylor formula \eqref{eq:taylor-ref-minus1-first}. 

Second, as in \Cref{sec:continuous-error}, recovering the pressure bound via the discrete inf--sup condition \eqref{eq:discrete-infsup} requires bounding the discrete velocity time derivative, for which we apply $\dt$ to the discrete error equations.
Under $W^{3,\infty}$ time regularity, however, applying $\dt$ directly to the $O(\tau^2)$ BDF2 velocity truncation error $\partial_t\widehat{\bm{u}}_h^n-\Dt\widehat{\bm{u}}_h^n$ would lose one power of $\tau$.
To absorb this truncation error without affecting the discrete divergence in \eqref{eq:discrete-comparison-lifting}, we set $\bm{w}_{\tau,h}^{-1}=\bm{w}_{\tau,h}^0=\bm{0}$ and define $\bm{w}_{\tau,h}^n\in Z_h$ recursively for $1\le n\le N$ by
\begin{equation}\label{eq:discrete-time-correction}
 \eps\Dt\bm{w}_{\tau,h}^n
 =\partial_t\widehat{\bm{u}}_h^n-\Dt\widehat{\bm{u}}_h^n,
 \qquad 1\le n\le N.
\end{equation}

By construction, since $\bm{w}_{\tau,h}^{-1}=\bm{w}_{\tau,h}^0=\bm{0}$, $\dt\bm{w}_{*,h}^0=\partial_t\bm{w}_{*,h}(0)$, and $\Bh\widehat{\bm{u}}_h^n=\Bh\bm{w}_{\tau,h}^n=0$, the comparison pair satisfies
\begin{equation}\label{eq:discrete-comparison-identities}
 \begin{gathered}
  \bm{\ell}_h^0=\bm{w}_{*,h}^0,\qquad
  \dt\bm{\ell}_h^0=\partial_t\bm{w}_{*,h}(0),\\
  \Bh\widetilde{\bm{u}}_h^n=\eps\partial_t\widehat{p}_h^n\quad (0\le n\le N),\\
  \Dt\widetilde{\bm{u}}_h^n=\partial_t\widehat{\bm{u}}_h^n+\eps\Dt\bm{w}_{*,h}^n\quad (1\le n\le N).
 \end{gathered}
\end{equation}
We next establish the uniform boundedness of these velocity corrections and the resulting approximation estimates for $(\widetilde{\bm{u}}_h^n,\widetilde{p}_h^n)$.

\begin{lemma}\label{lem:discrete-comparison-approx}
Under the assumptions of \Cref{thm:discrete}, the following estimates hold:
\begin{enumerate}
\renewcommand{\theenumi}{\roman{enumi}}
\renewcommand{\labelenumi}{\textup{(\theenumi)}}
\item\label{itm:comparison-correction-bounds}
The velocity corrections satisfy
\begin{equation}\label{eq:discrete-correction-bounds}
 \begin{aligned}
  \max_{-1\le n\le N}\norm{\bm{\ell}_h^n}_V
   +\max_{0\le n\le N}\norm{\dt\bm{\ell}_h^n}_V&\le C,\\
  \max_{1\le n\le N}\norm{\Dt\bm{w}_{*,h}^n}_V
   +\max_{2\le n\le N}\norm{\dt\Dt\bm{w}_{*,h}^n}_V&\le C.
 \end{aligned}
\end{equation}
\item\label{itm:comparison-approx-bounds}
The comparison approximation errors $\bm{\sigma}^n=\widetilde{\bm{u}}_h^n-\bm{u}^n$ and $\chi^n=\widetilde{p}_h^n-p^n$ satisfy
\begin{equation}\label{eq:discrete-comparison-error}
 \begin{aligned}
  \max_{-1\le n\le N}\norm{\bm{\sigma}^n}
   +\max_{0\le n\le N}\norm{\dt\bm{\sigma}^n}&\le C(h^{k+1}+\tau^2),\\
  \max_{-1\le n\le N}\bigl(\norm{\bm{\sigma}^n}_V+\norm{\chi^n}\bigr)
   +\max_{0\le n\le N}\norm{\dt\bm{\sigma}^n}_V&\le C(h^k+\tau^2).
 \end{aligned}
\end{equation}
\end{enumerate}
\end{lemma}

\begin{proof}
For \textup{(\ref{itm:comparison-correction-bounds})}, applying \Cref{lem:discrete-stokes}\textup{(\ref{itm:stokes-stability})} to \eqref{eq:discrete-comparison-lifting} and its first two time derivatives, together with \eqref{eq:projection-time-bounds}, gives
\[
 \norm{\bm{w}_{*,h}}_{W^{2,\infty}_tV}
 \le C\norm{\partial_t\widehat{p}_h}_{W^{2,\infty}_tQ}\le C.
\]
Combined with \eqref{eq:taylor-ref-minus1-first} and \eqref{eq:diff-mean-value}, this bound gives $\norm{\bm{w}_{*,h}^n}_V\le C$ for $-1\le n\le N$, $\norm{\dt\bm{w}_{*,h}^n}_V\le C$ for $0\le n\le N$, and hence $\norm{\Dt\bm{w}_{*,h}^n}_V\le C$ for $1\le n\le N$.
Moreover, using $\dt\bm{w}_{*,h}^0=\partial_t\bm{w}_{*,h}(0)$ and Taylor's formula on $[0,T]$, we have $\norm{\tau^{-1}(\dt\bm{w}_{*,h}^j-\dt\bm{w}_{*,h}^{j-1})}_V\le\norm{\partial_{tt}\bm{w}_{*,h}}_{L^\infty_tV}$ for all $1\le j\le N$, so that for $2\le n\le N$,
\[
 \begin{aligned}
  \norm{\dt\Dt\bm{w}_{*,h}^n}_V
  &=\norm[\big]{\tfrac32\tau^{-1}(\dt\bm{w}_{*,h}^n-\dt\bm{w}_{*,h}^{n-1})
    -\tfrac12\tau^{-1}(\dt\bm{w}_{*,h}^{n-1}-\dt\bm{w}_{*,h}^{n-2})}_V\\
  &\le 2\norm{\partial_{tt}\bm{w}_{*,h}}_{L^\infty_tV}\le C.
 \end{aligned}
\]
Next, for $\bm{w}_{\tau,h}^n$, since $\Dt\bm{w}_{\tau,h}^n=\tfrac32\dt\bm{w}_{\tau,h}^n-\tfrac12\dt\bm{w}_{\tau,h}^{n-1}$ and $\dt\bm{w}_{\tau,h}^0=\bm{0}$, \eqref{eq:discrete-time-correction} is equivalent to the two-term recurrence
\[
 \dt\bm{w}_{\tau,h}^n=\tfrac13\dt\bm{w}_{\tau,h}^{n-1}
 +\frac{2}{3\eps}\bigl(\partial_t\widehat{\bm{u}}_h^n-\Dt\widehat{\bm{u}}_h^n\bigr),
 \qquad 1\le n\le N.
\]
By \eqref{eq:projection-time-bounds}, \eqref{eq:bdf2-truncation}, and $\eps=\kappa\tau^2$, $\eps^{-1}(\partial_t\widehat{\bm{u}}_h^n-\Dt\widehat{\bm{u}}_h^n)$ is bounded by $C$ in $V$ for all $1\le n\le N$, so induction on $n$ and telescoping $\bm{w}_{\tau,h}^n=\tau\sum_{j=1}^n\dt\bm{w}_{\tau,h}^j$ give
\[
 \max_{-1\le n\le N}\norm{\bm{w}_{\tau,h}^n}_V
 +\max_{0\le n\le N}\norm{\dt\bm{w}_{\tau,h}^n}_V\le C.
\]
Combining the bounds for $\bm{w}_{*,h}^n$ and $\bm{w}_{\tau,h}^n$ completes the proof of \eqref{eq:discrete-correction-bounds}.

For \textup{(\ref{itm:comparison-approx-bounds})}, it follows from \eqref{eq:discrete-correction-bounds} and $\eps=\kappa\tau^2$ that both $\eps\bm{\ell}_h^n$ and $\eps\dt\bm{\ell}_h^n$ are bounded by $C\tau^2$ in $V$ and $\bm{L}^2(\Omega)$.
Writing $\bm{\sigma}^n=(\widehat{\bm{u}}_h^n-\bm{u}^n)+\eps\bm{\ell}_h^n$ and $\chi^n=\widehat{p}_h^n-p^n$, and applying \eqref{eq:projection-time-bounds} together with \eqref{eq:diff-mean-value}, we obtain \eqref{eq:discrete-comparison-error}.
\end{proof}

\subsubsection*{Error equations}
Using $(\widetilde{\bm{u}}_h^n,\widetilde{p}_h^n)$ as a comparison reference, we define the discrete finite element errors for $-1\le n\le N$ by
\[
 \bm{e}_h^n=\widetilde{\bm{u}}_h^n-\bm{u}_h^n,
 \qquad
 \eta_h^n=\widetilde{p}_h^n-p_h^n,
\]
so that $\bm{u}_h^n-\bm{u}(t_n)=\bm{\sigma}^n-\bm{e}_h^n$ and $p_h^n-p(t_n)=\chi^n-\eta_h^n$ for all $0\le n\le N$.
By the triangle inequality and \Cref{lem:discrete-comparison-approx}\textup{(\ref{itm:comparison-approx-bounds})}, for all $0\le n\le N$,
\begin{equation}\label{eq:discrete-error-splitting}
 \begin{aligned}
  \norm{\bm{u}_h^n-\bm{u}(t_n)}
   &\le C(h^{k+1}+\tau^2)+\norm{\bm{e}_h^n},\\
  \norm{\bm{u}_h^n-\bm{u}(t_n)}_V+\norm{p_h^n-p(t_n)}
   &\le C(h^k+\tau^2)+\norm{\bm{e}_h^n}_V+\norm{\eta_h^n}.
 \end{aligned}
\end{equation}
Therefore, the remaining task is to estimate the discrete errors $(\bm{e}_h^n,\eta_h^n)$. 

We now derive the discrete error equations for $1\le n\le N$.
Testing the continuous weak momentum equation \eqref{eq:NS-weak} at $t=t_n$ ($0\le n\le N$) with $\bm{v}_h\in V_h$ and applying the Stokes projection orthogonality \eqref{eq:discrete-stokes-projection} gives
\begin{equation}\label{eq:projected-ns-momentum}
 \Pi_h^V\partial_t\bm{u}^n+\nu\Ah\widehat{\bm{u}}_h^n
 +\Nh(\bm{u}^n,\bm{u}^n)+\Bh^*\widehat{p}_h^n=\bm{f}_h^n,
 \qquad 0\le n\le N.
\end{equation}
Substituting $\widehat{\bm{u}}_h^n=\widetilde{\bm{u}}_h^n-\eps\bm{\ell}_h^n$ and $\widehat{p}_h^n=\widetilde{p}_h^n$ into \eqref{eq:projected-ns-momentum} and using \eqref{eq:discrete-comparison-identities}, we find that $(\widetilde{\bm{u}}_h^n,\widetilde{p}_h^n)$ satisfies, for all $1\le n\le N$,
\begin{equation}\label{eq:discrete-comparison-system}
 \begin{aligned}
  \Dt\widetilde{\bm{u}}_h^n+\nu\Ah\widetilde{\bm{u}}_h^n
   +\Nh(\Et\widetilde{\bm{u}}_h^n,\widetilde{\bm{u}}_h^n)+\Bh^*\widetilde{p}_h^n
   &=\bm{f}_h^n+\bm{R}_h^n,\\
  \eps\Dt\widetilde{p}_h^n-\Bh\widetilde{\bm{u}}_h^n&=S_h^n,
 \end{aligned}
\end{equation}
with momentum and continuity consistency residuals
\begin{equation}\label{eq:discrete-residuals}
 \begin{aligned}
  \bm{R}_h^n={}&\Pi_h^V\bigl(\partial_t\widehat{\bm{u}}_h^n-\partial_t\bm{u}^n\bigr)
      +\eps\bigl(\Dt\bm{w}_{*,h}^n+\nu\Ah\bm{\ell}_h^n\bigr)\\
     &+\Nh(\Et\widetilde{\bm{u}}_h^n,\widetilde{\bm{u}}_h^n)-\Nh(\bm{u}^n,\bm{u}^n),\\
  S_h^n={}&\eps\bigl(\Dt\widehat{p}_h^n-\partial_t\widehat{p}_h^n\bigr).
 \end{aligned}
\end{equation}
Using the bilinear identity
\[
 \Nh(\Et\widetilde{\bm{u}}_h^n,\widetilde{\bm{u}}_h^n)-\Nh(\Et\bm{u}_h^n,\bm{u}_h^n)
 =\Nh(\Et\bm{u}_h^n,\bm{e}_h^n)+\Nh(\Et\bm{e}_h^n,\widetilde{\bm{u}}_h^n),
\]
and subtracting \eqref{eq:scheme} from \eqref{eq:discrete-comparison-system}, we arrive at the discrete error equations for all $1\le n\le N$:
\begin{subequations}\label{eq:discrete-error-equations}
 \begin{align}
  \Dt\bm{e}_h^n+\nu\Ah\bm{e}_h^n+\Bh^*\eta_h^n
   +\Nh(\Et\bm{u}_h^n,\bm{e}_h^n)
   +\Nh(\Et\bm{e}_h^n,\widetilde{\bm{u}}_h^n)
   &=\bm{R}_h^n,\label{eq:discrete-error-momentum}\\
  \eps\Dt\eta_h^n-\Bh\bm{e}_h^n&=S_h^n.\label{eq:discrete-error-continuity}
 \end{align}
\end{subequations}

Note that the lifting $\bm{w}_{*,h}^n$ reduces $S_h^n$ from $O(\eps)$ to $O(\eps\tau^2)$, while $\bm{w}_{\tau,h}^n$ eliminates the BDF2 truncation error $\partial_t\widehat{\bm{u}}_h^n-\Dt\widehat{\bm{u}}_h^n$ from $\bm{R}_h^n$ and enters only with factor $\eps=\kappa\tau^2$ in $\eps\nu\Ah\bm{\ell}_h^n$ and $\widetilde{\bm{u}}_h^n$, so its contributions remain $O(\tau^2)$ after applying $\dt$.
We conclude this subsection with optimal bounds for the consistency residuals \eqref{eq:discrete-residuals} and their backward differences. 

\begin{lemma}\label{lem:discrete-residuals}
Under the assumptions of \Cref{thm:discrete}, the residuals in \eqref{eq:discrete-residuals} satisfy
\begin{equation}\label{eq:discrete-residual-bounds}
 \begin{aligned}
  \max_{1\le n\le N}\norm{\bm{R}_h^n}_{V_h'}
  +\max_{2\le n\le N}\norm{\dt\bm{R}_h^n}_{V_h'}&\le C(h^{k+1}+\tau^2),\\
  \max_{1\le n\le N}\norm{S_h^n}\le C\tau^4,\qquad
  \max_{2\le n\le N}\norm{\dt S_h^n}&\le C\tau^3.
 \end{aligned}
\end{equation}
\end{lemma}

\begin{proof}
For $1\le n\le N$, we decompose $\bm{R}_h^n=\bm{R}_{1,h}^n+\bm{R}_{2,h}^n+\bm{R}_{3,h}^n$ in \eqref{eq:discrete-residuals} with
\[
 \begin{gathered}
  \bm{R}_{1,h}^n=\Pi_h^V\bigl(\partial_t\widehat{\bm{u}}_h^n-\partial_t\bm{u}^n\bigr),
  \qquad
  \bm{R}_{2,h}^n=\eps\bigl(\Dt\bm{w}_{*,h}^n+\nu\Ah\bm{\ell}_h^n\bigr),\\
  \bm{R}_{3,h}^n=\Nh(\Et\widetilde{\bm{u}}_h^n,\widetilde{\bm{u}}_h^n)-\Nh(\bm{u}^n,\bm{u}^n). 
 \end{gathered}
\]

First, estimates \eqref{eq:projection-time-bounds} and \eqref{eq:diff-mean-value} imply that $\norm{\partial_t\widehat{\bm{u}}_h^n-\partial_t\bm{u}^n}\le Ch^{k+1}$ ($1\le n\le N$) and $\norm{\dt(\partial_t\widehat{\bm{u}}_h^n-\partial_t\bm{u}^n)}\le\norm{\partial_{tt}(\widehat{\bm{u}}_h-\bm{u})}_{L^\infty_t\bm{L}^2(\Omega)}\le Ch^{k+1}$ ($2\le n\le N$).
For any $\bm{g}\in\bm{L}^2(\Omega)$ and $\bm{v}_h\in V_h$, $|(\Pi_h^V\bm{g},\bm{v}_h)|=|(\bm{g},\bm{v}_h)|\le\norm{\bm{g}}\norm{\bm{v}_h}\le C\norm{\bm{g}}\norm{\bm{v}_h}_V$, so $\norm{\Pi_h^V\bm{g}}_{V_h'}\le C\norm{\bm{g}}$.
Since $\dt$ commutes with $\Pi_h^V$, we obtain
\[
 \max_{1\le n\le N}\norm{\bm{R}_{1,h}^n}_{V_h'}
 +\max_{2\le n\le N}\norm{\dt\bm{R}_{1,h}^n}_{V_h'}
 \le Ch^{k+1}.
\]

Second, we have $\dt\bm{R}_{2,h}^n=\eps(\dt\Dt\bm{w}_{*,h}^n+\nu\Ah\dt\bm{\ell}_h^n)$ for $2\le n\le N$.
Using $\norm{\bm{v}_h}_{V_h'}\le C\norm{\bm{v}_h}\le C\norm{\bm{v}_h}_V$ and $\norm{\Ah\bm{v}_h}_{V_h'}=\norm{\bm{v}_h}_V$ on $V_h$, we obtain $\norm{\bm{R}_{2,h}^n}_{V_h'}\le C\eps(\norm{\Dt\bm{w}_{*,h}^n}_V+\norm{\bm{\ell}_h^n}_V)$ and $\norm{\dt\bm{R}_{2,h}^n}_{V_h'}\le C\eps(\norm{\dt\Dt\bm{w}_{*,h}^n}_V+\norm{\dt\bm{\ell}_h^n}_V)$, so $\eps=\kappa\tau^2$ and \eqref{eq:discrete-correction-bounds} in \Cref{lem:discrete-comparison-approx} give
\[
 \max_{1\le n\le N}\norm{\bm{R}_{2,h}^n}_{V_h'}
 +\max_{2\le n\le N}\norm{\dt\bm{R}_{2,h}^n}_{V_h'}
 \le C\tau^2.
\]

Third, for the residual $\bm{R}_{3,h}^n$, set $\bm{\sigma}_E^n=\Et\widetilde{\bm{u}}_h^n-\bm{u}^n=\Et\bm{\sigma}^n+(\Et\bm{u}^n-\bm{u}^n)$ for $1\le n\le N$, so that $\dt\bm{\sigma}_E^n=\Et\dt\bm{\sigma}^n+\dt(\Et\bm{u}^n-\bm{u}^n)$ for $2\le n\le N$.
By \eqref{eq:exact-solution-X-regularity}, \eqref{eq:extrapolation-error}--\eqref{eq:diff-extrapolation-error}, and \eqref{eq:discrete-comparison-error},
\begin{equation}\label{eq:convection-extrap-error}
 \begin{aligned}
  \max_{1\le n\le N}\norm{\bm{\sigma}_E^n}
   +\max_{2\le n\le N}\norm{\dt\bm{\sigma}_E^n}&\le C(h^{k+1}+\tau^2),\\
  \max_{1\le n\le N}\norm{\bm{\sigma}_E^n}_V
   +\max_{2\le n\le N}\norm{\dt\bm{\sigma}_E^n}_V&\le C(h^k+\tau^2).
 \end{aligned}
\end{equation}
Substituting $\Et\widetilde{\bm{u}}_h^n=\bm{u}^n+\bm{\sigma}_E^n$ and $\widetilde{\bm{u}}_h^n=\bm{u}^n+\bm{\sigma}^n$ into $\bm{R}_{3,h}^n$ and expanding by bilinearity gives
\[
 \bm{R}_{3,h}^n=\Nh(\bm{\sigma}_E^n,\bm{u}^n)+\Nh(\bm{u}^n,\bm{\sigma}^n)+\Nh(\bm{\sigma}_E^n,\bm{\sigma}^n).
\]
Applying \eqref{eq:discrete-convection-mixed} to the first two terms and \eqref{eq:discrete-convection-weak} to the third, and using $\norm{\bm{u}^n}_\X\le C$ from \eqref{eq:exact-solution-X-regularity} together with \eqref{eq:discrete-comparison-error}, \eqref{eq:convection-extrap-error}, and $(h^k+\tau^2)^2\le 2(h^{k+1}+\tau^2)$ for $k\ge2$, we obtain $\norm{\bm{R}_{3,h}^n}_{V_h'}\le C(h^{k+1}+\tau^2)$ for $1\le n\le N$.
For $2\le n\le N$, applying the discrete product rule $\dt\Nh(\bm{a}^n,\bm{b}^n)=\Nh(\dt\bm{a}^n,\bm{b}^n)+\Nh(\bm{a}^{n-1},\dt\bm{b}^n)$ to each term of $\bm{R}_{3,h}^n$, we have
\[
 \begin{aligned}
  \dt\bm{R}_{3,h}^n
  &=\Nh(\dt\bm{\sigma}_E^n,\bm{u}^n)+\Nh(\bm{\sigma}_E^{n-1},\dt\bm{u}^n)
    +\Nh(\dt\bm{u}^n,\bm{\sigma}^n)+\Nh(\bm{u}^{n-1},\dt\bm{\sigma}^n)\\
  &\quad+\Nh(\dt\bm{\sigma}_E^n,\bm{\sigma}^n)
    +\Nh(\bm{\sigma}_E^{n-1},\dt\bm{\sigma}^n).
 \end{aligned}
\]
Since $\max_{0\le j\le N}\norm{\bm{u}^j}_\X\le C$ and $\max_{1\le j\le N}\norm{\dt\bm{u}^j}_\X\le\norm{\partial_t\bm{u}}_{L^\infty_t\X}\le C$ by \eqref{eq:exact-solution-X-regularity} and \eqref{eq:diff-mean-value}, applying \eqref{eq:discrete-convection-mixed} to the first four terms and \eqref{eq:discrete-convection-weak} to the last two, together with \eqref{eq:discrete-comparison-error} and \eqref{eq:convection-extrap-error}, gives $\norm{\dt\bm{R}_{3,h}^n}_{V_h'}\le C(h^{k+1}+\tau^2)$ for $2\le n\le N$.

Finally, for $S_h^n=\eps(\Dt\widehat{p}_h^n-\partial_t\widehat{p}_h^n)$, applying \eqref{eq:bdf2-truncation} together with $\norm{\widehat{p}_h}_{W^{3,\infty}_tQ}\le C$ from \eqref{eq:projection-time-bounds} and $\eps=\kappa\tau^2$ gives $\norm{S_h^n}\le C\eps\tau^2\norm{\partial_{ttt}\widehat{p}_h}_{L^\infty_tQ}\le C\tau^4$ for $1\le n\le N$.
Consequently, for $2\le n\le N$, $\norm{\dt S_h^n}=\tau^{-1}\norm{S_h^n-S_h^{n-1}}\le 2\tau^{-1}\max_{1\le j\le N}\norm{S_h^j}\le C\tau^3$, which completes the proof.
\end{proof}

\subsection{Prepared initial error estimates}\label{sec:discrete-initialization}

In this subsection, we establish optimal startup error estimates for \Cref{scheme:discrete-initialization} and the first step of \Cref{scheme:ac}.
We first bound the derivative approximations \eqref{eq:initial-extractor}--\eqref{eq:initial-increment} in \Cref{lem:initial-extractor,lem:initial-increment}, and then estimate the startup errors $(\bm{e}_h^j,\eta_h^j)$ ($-1\le j\le1$) and initial velocity differences $\dt\bm{e}_h^j$ ($0\le j\le1$) in \Cref{lem:discrete-initial-energies}.

We measure the errors of \eqref{eq:initial-extractor} and \eqref{eq:initial-increment} relative to the Stokes projection at $t_0=0$ and $t_1=\tau$ via
\begin{equation}\label{eq:initial-taylor-errors}
 \bm{\xi}_h^0=\partial_t\widehat{\bm{u}}_h(0)-\udoth^0,\quad
 \bm{\xi}_h^1=\partial_t\widehat{\bm{u}}_h(\tau)-\udoth^1,\quad
 \theta_h^1=\partial_t\widehat{p}_h(\tau)-\pdoth^1,
\end{equation}
and denote the initial velocity-derivative error by 
\[ \dot{\bm{e}}^0=\partial_t\bm{u}(0)-\udoth^0=\bigl(\partial_t\bm{u}(0)-\partial_t\widehat{\bm{u}}_h(0)\bigr)+\bm{\xi}_h^0. 
\]

\begin{lemma}\label{lem:initial-extractor}
Under the assumptions of \Cref{thm:discrete}, the errors $\bm{\xi}_h^0\in Z_h$ and $\dot{\bm{e}}^0\in V$ for \eqref{eq:initial-extractor} satisfy
\begin{align}
 \norm{\bm{\xi}_h^0}+\norm{\Div\bm{\xi}_h^0}+h\norm{\bm{\xi}_h^0}_V
 &\le Ch^k,\label{eq:initial-extractor-bounds}\\
 |(\dot{\bm{e}}^0,\bm{v}_h)|
 &\le Ch^k\norm{\Div\bm{v}_h},
 \qquad \forall\bm{v}_h\in Z_h.\label{eq:initial-extractor-weak}
\end{align}
\end{lemma}

\begin{proof}
Testing \eqref{eq:initial-extractor} with $\bm{v}_h$, using $\bm{F}_0=\partial_t\bm{u}(0)+\nabla p(0)$ by \eqref{eq:ns}, integrating $(\nabla p(0),\bm{v}_h)$ by parts, and substituting $\udoth^0=\partial_t\bm{u}(0)-\dot{\bm{e}}^0$ together with $\Div\partial_t\bm{u}(0)=0$ gives
\begin{equation}\label{eq:extractor-orthogonality}
 (\dot{\bm{e}}^0,\bm{v}_h)+\gamma(\Div\dot{\bm{e}}^0,\Div\bm{v}_h)
 =\bigl(p(0)-\Pi_h^Qp(0),\Div\bm{v}_h\bigr),
 \qquad \forall\bm{v}_h\in Z_h.
\end{equation}
Substituting $\dot{\bm{e}}^0=\bigl(\partial_t\bm{u}(0)-\partial_t\widehat{\bm{u}}_h(0)\bigr)+\bm{\xi}_h^0$ into \eqref{eq:extractor-orthogonality} and setting $\bm{v}_h=\bm{\xi}_h^0\in Z_h$, we have
\[
 \begin{aligned}
  \norm{\bm{\xi}_h^0}^2+\gamma\norm{\Div\bm{\xi}_h^0}^2
  &=\bigl(p(0)-\Pi_h^Qp(0),\Div\bm{\xi}_h^0\bigr)
    -\bigl(\partial_t\bm{u}(0)-\partial_t\widehat{\bm{u}}_h(0),\bm{\xi}_h^0\bigr)\\
  &\quad-\gamma\bigl(\Div(\partial_t\bm{u}(0)-\partial_t\widehat{\bm{u}}_h(0)),\Div\bm{\xi}_h^0\bigr).
 \end{aligned}
\]
Applying the Cauchy--Schwarz inequality, the pressure approximation estimate in \eqref{eq:initial-interpolation}, the Stokes projection bound \eqref{eq:projection-time-bounds}, and Young's inequality (for fixed $\gamma>0$), we obtain $\norm{\bm{\xi}_h^0}+\norm{\Div\bm{\xi}_h^0}\le Ch^k$.
Combining $\norm{\bm{\xi}_h^0}\le Ch^k$ with the inverse inequality \eqref{eq:initial-inverse} proves \eqref{eq:initial-extractor-bounds}.
Moreover, \eqref{eq:projection-time-bounds} and \eqref{eq:initial-extractor-bounds} imply $\norm{\Div\dot{\bm{e}}^0}\le\sqrt{d}\,\norm{\partial_t\bm{u}(0)-\partial_t\widehat{\bm{u}}_h(0)}_V+\norm{\Div\bm{\xi}_h^0}\le Ch^k$, so applying the Cauchy--Schwarz inequality to \eqref{eq:extractor-orthogonality} together with \eqref{eq:initial-interpolation} establishes \eqref{eq:initial-extractor-weak}.
\end{proof}

Next, we analyze the backward Euler prediction step \eqref{eq:initial-increment} and establish the following error estimates.

\begin{lemma}\label{lem:initial-increment}
Under the assumptions of \Cref{thm:discrete}, the error pair $(\bm{\xi}_h^1,\theta_h^1)\in Z_h\times Q_h$ for \eqref{eq:initial-increment} satisfies
\begin{equation}\label{eq:initial-increment-bound}
 \norm{\bm{\xi}_h^1}+\sqrt{\tau}\norm{\bm{\xi}_h^1}_V+\tau\norm{\theta_h^1}\le C(h^k+\tau^2).
\end{equation}
\end{lemma}

\begin{proof}
Differentiating the momentum equation in \eqref{eq:NS-weak} with respect to $t$ at $t=\tau$, testing with $\bm{v}_h\in V_h$, and applying the Stokes projection orthogonality \eqref{eq:discrete-stokes-projection} to $(\partial_t\bm{u}(\tau),\partial_t p(\tau))$ gives
\[
 \Pi_h^V\partial_{tt}\bm{u}(\tau)+\nu\Ah\partial_t\widehat{\bm{u}}_h(\tau)+\Bh^*\partial_t\widehat{p}_h(\tau)
 =\partial_t\bm{f}_h(\tau)-\Pi_h^V\partial_t\bigl[\mathcal{N}(\bm{u},\bm{u})\bigr](\tau).
\]
Replacing $\partial_{tt}\bm{u}(\tau)$, $\partial_t\bm{f}_h(\tau)$, and $\partial_t[\mathcal{N}(\bm{u},\bm{u})](\tau)$ by their backward differences on $[0,\tau]$, we rewrite this relation in the backward Euler form matching \eqref{eq:initial-increment}:
\[
 \begin{aligned}
  &\frac{\partial_t\widehat{\bm{u}}_h(\tau)-\partial_t\widehat{\bm{u}}_h(0)}{\tau}
   +\nu\Ah\partial_t\widehat{\bm{u}}_h(\tau)+\Bh^*\partial_t\widehat{p}_h(\tau)\\
  &\qquad=\frac{\bm{f}_h(\tau)-\bm{f}_h(0)}{\tau}
    -\frac{\Nh(\bm{u}(\tau),\bm{u}(\tau))-\Nh(\bm{u}_0,\bm{u}_0)}{\tau}
    +\Pi_h^V\bm{r}_\tau,
 \end{aligned}
\]
where
\[
 \begin{aligned}
  \bm{r}_\tau={}&\bigl(\partial_{tt}\widehat{\bm{u}}_h(\tau)-\partial_{tt}\bm{u}(\tau)\bigr)
   +\left(\frac{\partial_t\widehat{\bm{u}}_h(\tau)-\partial_t\widehat{\bm{u}}_h(0)}{\tau}-\partial_{tt}\widehat{\bm{u}}_h(\tau)\right)\\
   &+\left(\partial_t\bm{f}(\tau)-\frac{\bm{f}(\tau)-\bm{f}(0)}{\tau}\right)\\
   &-\left(\partial_t\bigl[\mathcal{N}(\bm{u},\bm{u})\bigr](\tau)
      -\frac{\mathcal{N}(\bm{u}(\tau),\bm{u}(\tau))-\mathcal{N}(\bm{u}_0,\bm{u}_0)}{\tau}\right).
 \end{aligned}
\]
Subtracting \eqref{eq:initial-increment} directly gives the backward Euler error system
\begin{equation}\label{eq:initial-taylor-resolvent}
 \frac{\bm{\xi}_h^1-\bm{\xi}_h^0}{\tau}+\nu\Ah\bm{\xi}_h^1+\Bh^*\theta_h^1=\dot{\bm{R}}_h^1,
 \qquad \Bh\bm{\xi}_h^1=0,
\end{equation}
where $\dot{\bm{R}}_h^1=\Pi_h^V\bm{r}_\tau+\dot{\bm{R}}_{\mathrm{nl},h}^1$ and, with the velocity prediction error $\bm{e}_{\mathrm{pred}}^1=\bm{u}(\tau)-(\bm{u}_0+\tau\udoth^0)$,
\[
 \begin{aligned}
  \dot{\bm{R}}_{\mathrm{nl},h}^1&=\frac{\Nh(\bm{u}_0+\tau\udoth^0,\bm{u}_0+\tau\udoth^0)-\Nh(\bm{u}(\tau),\bm{u}(\tau))}{\tau}\\
  &=-\tau^{-1}\bigl[\Nh(\bm{u}(\tau),\bm{e}_{\mathrm{pred}}^1)+\Nh(\bm{e}_{\mathrm{pred}}^1,\bm{u}(\tau))-\Nh(\bm{e}_{\mathrm{pred}}^1,\bm{e}_{\mathrm{pred}}^1)\bigr].
 \end{aligned}
\]
By \eqref{eq:exact-solution-X-regularity} with $k\ge2$ and \eqref{eq:projection-time-bounds}, we have $\bm{f},\mathcal{N}(\bm{u},\bm{u})\in W^{2,\infty}_t\bm{L}^2(\Omega)$, $\widehat{\bm{u}}_h\in W^{3,\infty}_tV$, and hence $\norm{\bm{r}_\tau}\le C(h^{k+1}+\tau)$.
To bound $\dot{\bm{R}}_{\mathrm{nl},h}^1$, decompose $\bm{e}_{\mathrm{pred}}^1=\bm{r}_{u,1}+\tau\dot{\bm{e}}^0$ with the Taylor remainder $\bm{r}_{u,1}=\bm{u}(\tau)-\bm{u}_0-\tau\partial_t\bm{u}(0)$.
Since $\norm{\bm{r}_{u,1}}_V\le C\tau^2$ by \eqref{eq:exact-solution-X-regularity}, while $\norm{\dot{\bm{e}}^0}\le Ch^k$ and $\norm{\dot{\bm{e}}^0}_V\le Ch^{k-1}$ by \eqref{eq:projection-time-bounds} and \eqref{eq:initial-extractor-bounds}, we obtain $\norm{\bm{e}_{\mathrm{pred}}^1}_V\le C\tau(h^{k-1}+\tau)$.
Applying \eqref{eq:initial-strong-convection} to the $\bm{r}_{u,1}$ terms, \eqref{eq:discrete-convection-mixed} to the $\tau\dot{\bm{e}}^0$ terms, and \eqref{eq:discrete-convection-weak} to $\Nh(\bm{e}_{\mathrm{pred}}^1,\bm{e}_{\mathrm{pred}}^1)$ (with $2k-2\ge k$ for $k\ge2$) gives, for every $\bm{v}_h\in V_h$,
\begin{equation}\label{eq:initial-residual-mixed}
 |(\dot{\bm{R}}_h^1,\bm{v}_h)|
 \le C(h^{k+1}+\tau)\norm{\bm{v}_h}+C(h^k+\tau^2)\norm{\bm{v}_h}_V.
\end{equation}

Testing \eqref{eq:initial-taylor-resolvent} with $\tau\bm{\xi}_h^1\in Z_h$ eliminates $\tau(\Bh^*\theta_h^1,\bm{\xi}_h^1)$ and, by \eqref{eq:initial-extractor-bounds}, \eqref{eq:initial-residual-mixed}, and Young's inequality, leads to
\[
 \begin{aligned}
  \norm{\bm{\xi}_h^1}^2+\tau\nu\norm{\bm{\xi}_h^1}_V^2
  &=(\bm{\xi}_h^0,\bm{\xi}_h^1)+\tau(\dot{\bm{R}}_h^1,\bm{\xi}_h^1)\\
  &\le C(h^k+\tau^2)\norm{\bm{\xi}_h^1}+C\tau(h^k+\tau^2)\norm{\bm{\xi}_h^1}_V\\
  &\le\tfrac12\norm{\bm{\xi}_h^1}^2
      +\frac{\tau\nu}{2}\norm{\bm{\xi}_h^1}_V^2+C(h^k+\tau^2)^2,
 \end{aligned}
\]
which gives $\norm{\bm{\xi}_h^1}+\sqrt{\tau}\norm{\bm{\xi}_h^1}_V\le C(h^k+\tau^2)$.
Testing the first equation in \eqref{eq:initial-taylor-resolvent} with $\tau\bm{v}_h$ for any $\bm{v}_h\in V_h$ gives
\[
 \tau(\theta_h^1,\Div\bm{v}_h)
 =(\bm{\xi}_h^1-\bm{\xi}_h^0,\bm{v}_h)
  +\tau\nu(\nabla\bm{\xi}_h^1,\nabla\bm{v}_h)
  -\tau(\dot{\bm{R}}_h^1,\bm{v}_h).
\]
Note that \eqref{eq:initial-residual-mixed} and Poincar\'e's inequality $\norm{\bm{v}_h}\le C\norm{\bm{v}_h}_V$ imply $\tau\norm{\dot{\bm{R}}_h^1}_{V_h'}\le C\tau(h^k+\tau)\le C(h^k+\tau^2)$.
Applying the discrete inf--sup condition \eqref{eq:discrete-infsup} together with $\tau\norm{\bm{\xi}_h^1}_V\le\sqrt{\tau}\norm{\bm{\xi}_h^1}_V$, we obtain
\[
 \begin{aligned}
  \beta_0\tau\norm{\theta_h^1}
  &\le\sup_{\bm{0}\ne\bm{v}_h\in V_h}
     \frac{\tau|(\theta_h^1,\Div\bm{v}_h)|}{\norm{\bm{v}_h}_V}\\
  &\le C\bigl(\norm{\bm{\xi}_h^1}+\norm{\bm{\xi}_h^0}\bigr)
      +\tau\nu\norm{\bm{\xi}_h^1}_V
      +\tau\norm{\dot{\bm{R}}_h^1}_{V_h'}
   \le C(h^k+\tau^2),
 \end{aligned}
\]
which completes the proof of \eqref{eq:initial-increment-bound}.
\end{proof}

Combining \Cref{lem:initial-extractor,lem:initial-increment}, we obtain the startup error bounds at $n=-1,0,1$ and initial difference bounds at $n=0,1$ required in \Cref{sec:discrete-error}.

\begin{lemma}\label{lem:discrete-initial-energies}
Under the assumptions of \Cref{thm:discrete}, the startup errors $(\bm{e}_h^j,\eta_h^j)$ ($-1\le j\le1$) for \Cref{scheme:ac} initialized by \Cref{scheme:discrete-initialization} satisfy
\begin{align}
 \max_{-1\le j\le1}\norm{\bm{e}_h^j}
 &\le C(h^{k+1}+\tau^3),\label{eq:discrete-initial-l2-bound}\\
 \max_{-1\le j\le1}\bigl(\norm{\bm{e}_h^j}_V+\norm{\eta_h^j}\bigr)
 &\le C(h^k+\tau^2),\label{eq:discrete-initial-energy-bounds}\\
 \max_{0\le j\le1}\norm{\dt\bm{e}_h^j}+\sqrt{\tau}\norm{\dt\bm{e}_h^1}_V
 &\le C(h^k+\tau^2).\label{eq:discrete-initial-history-bounds}
\end{align}
\end{lemma}

\begin{proof}
We first estimate the errors $(\bm{e}_h^0,\eta_h^0)$ of the prepared initial state. 
By \eqref{eq:discrete-comparison} and \eqref{eq:discrete-comparison-identities}, the comparison pair at $n=0$ is given by
\[
 \widetilde{\bm{u}}_h^0=\widehat{\bm{u}}_h(0)+\eps\bm{w}_{*,h}^0,
 \qquad
 \widetilde{p}_h^0=\widehat{p}_h(0).
\]
Substituting them into the projected momentum equation \eqref{eq:projected-ns-momentum} at $n=0$ gives
\[
 \Pi_h^V\partial_t\bm{u}(0)+\nu\Ah\widetilde{\bm{u}}_h^0
 +\Nh(\bm{u}_0,\bm{u}_0)+\Bh^*\widetilde{p}_h^0
 =\bm{f}_h(0)+\eps\nu\Ah\bm{w}_{*,h}^0.
\]
Subtracting the momentum equation $\nu\Ah\bm{u}_h^0+\Bh^*p_h^0=\bm{f}_h(0)-\udoth^0-\Nh(\bm{u}_0,\bm{u}_0)$ in \eqref{eq:initial-state} and using $\udoth^0=\partial_t\widehat{\bm{u}}_h(0)-\bm{\xi}_h^0$, we obtain the momentum part of the error equation
\begin{equation}\label{eq:initial-error-stokes}
 \nu\Ah\bm{e}_h^0+\Bh^*\eta_h^0=\bm{R}_h^0-\bm{\xi}_h^0,
 \qquad
 \Bh\bm{e}_h^0=\eps\bigl(\partial_t\widehat{p}_h(0)-\pdoth^1\bigr),
\end{equation}
where $\bm{R}_h^0=\Pi_h^V\bigl(\partial_t\widehat{\bm{u}}_h(0)-\partial_t\bm{u}(0)\bigr)+\eps\nu\Ah\bm{w}_{*,h}^0$. 
Meanwhile, the continuity part can be obtained by $\Bh\widetilde{\bm{u}}_h^0=\eps\partial_t\widehat{p}_h(0)$ from \eqref{eq:discrete-comparison-identities} and the divergence equation $\Bh\bm{u}_h^0=\eps\pdoth^1$ in \eqref{eq:initial-state}. 
Since $\partial_t\widehat{p}_h(0)-\pdoth^1=\theta_h^1-\bigl(\partial_t\widehat{p}_h(\tau)-\partial_t\widehat{p}_h(0)\bigr)$, the mean value theorem, \eqref{eq:projection-time-bounds}, and \eqref{eq:initial-increment-bound} give
\begin{equation*}
  \tau\norm{\partial_t\widehat{p}_h(0)-\pdoth^1}
  \le\tau\norm{\theta_h^1}+\tau^2\norm{\partial_{tt}\widehat{p}_h}_{L^\infty_tQ}
   \le C(h^k+\tau^2).
\end{equation*}
Therefore, $\eps=\kappa\tau^2=\sqrt{\kappa\eps}\,\tau$ implies
\begin{equation}\label{eq:initial-div-rhs-bound}
 \norm{\Bh\bm{e}_h^0}
  =\eps\norm{\partial_t\widehat{p}_h(0)-\pdoth^1}
   \le C\sqrt{\eps}(h^k+\tau^2)
   =C\sqrt{\kappa}\tau(h^k+\tau^2).
\end{equation}
Using $\norm{\Ah\bm{w}_{*,h}^0}_{V_h'}=\norm{\bm{w}_{*,h}^0}_V=\norm{\bm{\ell}_h^0}_V$ together with \eqref{eq:projection-time-bounds}, \eqref{eq:discrete-correction-bounds}, and \eqref{eq:initial-extractor-bounds}, we obtain $\norm{\bm{R}_h^0-\bm{\xi}_h^0}_{V_h'}\le C(h^k+\tau^2)$.
Applying \Cref{lem:discrete-stokes}\textup{(\ref{itm:stokes-stability})} to \eqref{eq:initial-error-stokes} then gives 
\[
\norm{\bm{e}_h^0}_V+\norm{\eta_h^0}\le C(h^k+\tau^2).
\]

To establish the optimal $\bm{L}^2(\Omega)$ bound for $\bm{e}_h^0$, we use a classical duality argument \cite{GiraultRaviart1986}.
Let $(\bm{\Phi},\Psi)\in V\times Q$ be the weak solution of the dual Stokes problem
\begin{equation}\label{eq:initial-dual-stokes}
 \begin{aligned}
  \nu(\nabla\bm{v},\nabla\bm{\Phi})-(\Psi,\Div\bm{v})&=(\bm{e}_h^0,\bm{v}),
  &\qquad&\forall\bm{v}\in V,\\
  (\Div\bm{\Phi},q)&=0,
  &\qquad&\forall q\in Q,
 \end{aligned}
\end{equation}
so that its Stokes projection $(\widehat{\bm{\Phi}}_h,\widehat{\Psi}_h)=\Sh(\bm{\Phi},\Psi)\in Z_h\times Q_h$ solves
\begin{equation}\label{eq:initial-discrete-dual-stokes}
 \nu\Ah\widehat{\bm{\Phi}}_h+\Bh^*\widehat{\Psi}_h=\bm{e}_h^0,
 \qquad
 \Bh\widehat{\bm{\Phi}}_h=0.
\end{equation}
Taking the inner product of the first equation in \eqref{eq:initial-discrete-dual-stokes} with $\bm{e}_h^0$ gives
\[
 \norm{\bm{e}_h^0}^2
 =(\nu\Ah\bm{e}_h^0,\widehat{\bm{\Phi}}_h)+(\Bh\bm{e}_h^0,\widehat{\Psi}_h),
\]
and we estimate the two terms on the right-hand side separately.
For the first term, testing the momentum equation in \eqref{eq:initial-error-stokes} with $\widehat{\bm{\Phi}}_h\in Z_h$ gives $(\nu\Ah\bm{e}_h^0,\widehat{\bm{\Phi}}_h)=(\bm{R}_h^0-\bm{\xi}_h^0,\widehat{\bm{\Phi}}_h)$ since $(\Bh^*\eta_h^0,\widehat{\bm{\Phi}}_h)=0$.
In $\bm{R}_h^0=\Pi_h^V(\partial_t\widehat{\bm{u}}_h(0)-\partial_t\bm{u}(0))+\eps\nu\Ah\bm{w}_{*,h}^0$, \eqref{eq:discrete-comparison-lifting} at $t=0$ and $\widehat{\bm{\Phi}}_h\in Z_h$ imply $\eps\nu(\Ah\bm{w}_{*,h}^0,\widehat{\bm{\Phi}}_h)=-\eps(\Bh^*\rho_{*,h}^0,\widehat{\bm{\Phi}}_h)=0$.
Recalling $\dot{\bm{e}}^0=(\partial_t\bm{u}(0)-\partial_t\widehat{\bm{u}}_h(0))+\bm{\xi}_h^0$, we obtain
\[
 (\nu\Ah\bm{e}_h^0,\widehat{\bm{\Phi}}_h)
 =\bigl(\partial_t\widehat{\bm{u}}_h(0)-\partial_t\bm{u}(0)-\bm{\xi}_h^0,\widehat{\bm{\Phi}}_h\bigr)
 =-(\dot{\bm{e}}^0,\widehat{\bm{\Phi}}_h).
\]
By \Cref{ass:discrete-error}\textup{(\ref{ass:discrete-stokes-regularity})}, we have $(\bm{\Phi},\Psi)\in(\bm{H}^2(\Omega)\cap V)\times(H^1(\Omega)\cap Q)$ with $\norm{\bm{\Phi}}_{H^2}+\norm{\Psi}_{H^1}\le C\norm{\bm{e}_h^0}$.
Applying \eqref{eq:initial-extractor-weak} in \Cref{lem:initial-extractor} together with $\Div\bm{\Phi}=0$ and \Cref{lem:discrete-stokes}\textup{(\ref{itm:stokes-projection})} ($s=2$) then gives
\[
 \begin{aligned}
  |(\nu\Ah\bm{e}_h^0,\widehat{\bm{\Phi}}_h)|
  =|(\dot{\bm{e}}^0,\widehat{\bm{\Phi}}_h)|
  &\le Ch^k\norm{\Div\widehat{\bm{\Phi}}_h}
   =Ch^k\norm{\Div(\widehat{\bm{\Phi}}_h-\bm{\Phi})}\\
  &\le C\sqrt{d}\,h^k\norm{\widehat{\bm{\Phi}}_h-\bm{\Phi}}_V
   \le Ch^{k+1}\norm{\bm{e}_h^0}.
 \end{aligned}
\]
For the second term, applying \Cref{lem:discrete-stokes}\textup{(\ref{itm:stokes-stability})} to \eqref{eq:initial-discrete-dual-stokes} with $\norm{\bm{e}_h^0}_{V_h'}\le C\norm{\bm{e}_h^0}$ gives $\norm{\widehat{\Psi}_h}\le C\norm{\bm{e}_h^0}$, which combined with \eqref{eq:initial-div-rhs-bound} leads to
\[
 |(\Bh\bm{e}_h^0,\widehat{\Psi}_h)|
 \le\norm{\Bh\bm{e}_h^0}\norm{\widehat{\Psi}_h}
 \le C\tau(h^k+\tau^2)\norm{\bm{e}_h^0}.
\]
Combining the two bounds with $\tau h^k\le\frac{k}{k+1}h^{k+1}+\frac{1}{k+1}\tau^{k+1}\le h^{k+1}+\tau^3$ for $k\ge2$, we conclude that
\[
 \norm{\bm{e}_h^0}\le C(h^{k+1}+\tau^3).
\]

Next, we estimate $(\dt\bm{e}_h^0,\dt\eta_h^0)$ and $(\bm{e}_h^{-1},\eta_h^{-1})$.
By \eqref{eq:taylor-ref-minus1}, \eqref{eq:discrete-comparison}, and $\dt\bm{\ell}_h^0=\partial_t\bm{w}_{*,h}(0)$ from \eqref{eq:discrete-comparison-identities}, we have $\dt\widetilde{\bm{u}}_h^0=\partial_t\widehat{\bm{u}}_h(0)-\tfrac12\tau\partial_{tt}\widehat{\bm{u}}_h(0)+\eps\partial_t\bm{w}_{*,h}(0)$ and $\dt\widetilde{p}_h^0=\partial_t\widehat{p}_h(0)-\tfrac12\tau\partial_{tt}\widehat{p}_h(0)$.
Subtracting $\dt\bm{u}_h^0=\tfrac32\udoth^0-\tfrac12\udoth^1$ and $\dt p_h^0=\pdoth^1$ gives
\[
 \begin{aligned}
  \dt\bm{e}_h^0&=\tfrac32\bm{\xi}_h^0-\tfrac12\bm{\xi}_h^1+\bm{r}_{u,0}+\eps\partial_t\bm{w}_{*,h}(0),\\
  \dt\eta_h^0&=\partial_t\widehat{p}_h(0)-\pdoth^1-\tfrac12\tau\partial_{tt}\widehat{p}_h(0),
 \end{aligned}
\]
where $\bm{r}_{u,0}=\tfrac12\bigl(\partial_t\widehat{\bm{u}}_h(\tau)-\partial_t\widehat{\bm{u}}_h(0)-\tau\partial_{tt}\widehat{\bm{u}}_h(0)\bigr)=\tfrac12\int_0^\tau(\tau-s)\partial_{ttt}\widehat{\bm{u}}_h(s)\,ds$ satisfies $\norm{\bm{r}_{u,0}}\le C\norm{\bm{r}_{u,0}}_V\le C\tau^2$ by \eqref{eq:projection-time-bounds}.
At $n=0$, \eqref{eq:discrete-correction-bounds} gives $\norm{\partial_t\bm{w}_{*,h}(0)}_V=\norm{\dt\bm{\ell}_h^0}_V\le C$, so $\eps=\kappa\tau^2$ implies $\eps\norm{\partial_t\bm{w}_{*,h}(0)}_V\le C\tau^2$.
Taking the $\bm{L}^2(\Omega)$ norm of $\dt\bm{e}_h^0$ and using these bounds together with \eqref{eq:initial-extractor-bounds} and \eqref{eq:initial-increment-bound}, we obtain
\[
 \norm{\dt\bm{e}_h^0}\le C(h^k+\tau^2).
\]
For the $V$-norm of $\dt\bm{e}_h^0$, \eqref{eq:initial-extractor-bounds} in \Cref{lem:initial-extractor} and Young's inequality give $\tau\norm{\bm{\xi}_h^0}_V\le C\tau h^{k-1}\le C\bigl(\frac{k-1}{k}h^k+\frac{1}{k}\tau^k\bigr)\le C(h^k+\tau^2)$ for $k\ge2$, while \eqref{eq:initial-increment-bound} in \Cref{lem:initial-increment} with $\tau\le1$ gives $\tau\norm{\bm{\xi}_h^1}_V\le\sqrt{\tau}\norm{\bm{\xi}_h^1}_V\le C(h^k+\tau^2)$.
Combining these estimates, we have
\[
 \tau\norm{\dt\bm{e}_h^0}_V\le C(h^k+\tau^2).
\]
Similarly, for the pressure difference $\dt\eta_h^0$, \eqref{eq:projection-time-bounds} and \eqref{eq:initial-div-rhs-bound} imply
\[
 \tau\norm{\dt\eta_h^0}
 \le\tau\norm{\partial_t\widehat{p}_h(0)-\pdoth^1}
    +\tfrac12\tau^2\norm{\partial_{tt}\widehat{p}_h}_{L^\infty_tQ}
 \le C(h^k+\tau^2).
\]
Writing $\bm{e}_h^{-1}=\bm{e}_h^0-\tau\dt\bm{e}_h^0$ and $\eta_h^{-1}=\eta_h^0-\tau\dt\eta_h^0$ and using $\tau(h^k+\tau^2)\le 2(h^{k+1}+\tau^3)$, we combine these bounds with the $j=0$ estimates above to obtain the $j=-1,0$ bounds in \eqref{eq:discrete-initial-l2-bound}--\eqref{eq:discrete-initial-energy-bounds} and the $j=0$ bound in \eqref{eq:discrete-initial-history-bounds}.

Finally, we estimate $(\dt\bm{e}_h^1,\dt\eta_h^1)$.
Using $\Dt\zeta^1=\tfrac32\dt\zeta^1-\tfrac12\dt\zeta^0$ and $\zeta^1=\zeta^0+\tau\dt\zeta^1$ for $\zeta\in\{\bm{e}_h,\eta_h\}$, we subtract the momentum equation in \eqref{eq:initial-error-stokes} from \eqref{eq:discrete-error-momentum} at $n=1$ and expand \eqref{eq:discrete-error-continuity} at $n=1$ to obtain
\[
 \begin{aligned}
  &\tfrac32\dt\bm{e}_h^1+\tau\nu\Ah\dt\bm{e}_h^1
   +\tau\Nh(\Et\bm{u}_h^1,\dt\bm{e}_h^1)+\tau\Bh^*\dt\eta_h^1\\
  &\qquad=\tfrac12\dt\bm{e}_h^0+\bm{\xi}_h^0+\bm{R}_h^1-\bm{R}_h^0
   -\Nh(\Et\bm{u}_h^1,\bm{e}_h^0)-\Nh(\Et\bm{e}_h^1,\widetilde{\bm{u}}_h^1),\\
  &\tfrac32\eps\dt\eta_h^1-\tau\Bh\dt\bm{e}_h^1
   =S_h^1+\tfrac12\eps\dt\eta_h^0+\Bh\bm{e}_h^0.
 \end{aligned}
\]
Using $\bm{w}_{*,h}^0=\bm{\ell}_h^0$ and $\Et\widetilde{\bm{u}}_h^1-\Et\bm{e}_h^1=\Et\bm{u}_h^1$, we expand $\bm{R}_h^1-\bm{R}_h^0$ via \eqref{eq:discrete-residuals} and \eqref{eq:initial-error-stokes} and combine the convection terms by bilinearity:
\[
 \begin{aligned}
  &\bm{R}_h^1-\bm{R}_h^0
   -\Nh(\Et\bm{u}_h^1,\bm{e}_h^0)-\Nh(\Et\bm{e}_h^1,\widetilde{\bm{u}}_h^1)\\
  &\quad=\tau\Pi_h^V\dt\bigl(\partial_t\widehat{\bm{u}}_h^1-\partial_t\bm{u}^1\bigr)
    +\eps\Dt\bm{w}_{*,h}^1+\tau\eps\nu\Ah\dt\bm{\ell}_h^1\\
  &\qquad+\Nh(\Et\bm{u}_h^1,\widetilde{\bm{u}}_h^1-\bm{e}_h^0)
    -\Nh(\bm{u}^1,\bm{u}^1).
 \end{aligned}
\]
Testing the $n=1$ momentum and continuity equations with $\dt\bm{e}_h^1$ and $\dt\eta_h^1$, respectively, and adding them eliminates the pressure--divergence and left-hand convection terms and gives
\begin{equation}\label{eq:first-step-energy-identity}
 \begin{aligned}
  &\tfrac32\bigl(\norm{\dt\bm{e}_h^1}^2+\eps\norm{\dt\eta_h^1}^2\bigr)
   +\nu\tau\norm{\dt\bm{e}_h^1}_V^2\\
  &\quad=\Bigl(\tfrac12\dt\bm{e}_h^0+\bm{\xi}_h^0
         +\tau\Pi_h^V\dt(\partial_t\widehat{\bm{u}}_h^1-\partial_t\bm{u}^1)
         +\eps\Dt\bm{w}_{*,h}^1,\dt\bm{e}_h^1\Bigr)\\
  &\qquad+\tau\eps\nu(\nabla\dt\bm{\ell}_h^1,\nabla\dt\bm{e}_h^1)
        +\bigl(\Nh(\Et\bm{u}_h^1,\widetilde{\bm{u}}_h^1-\bm{e}_h^0)
         -\Nh(\bm{u}^1,\bm{u}^1),\dt\bm{e}_h^1\bigr)\\
  &\qquad+\bigl(S_h^1+\tfrac12\eps\dt\eta_h^0+\Bh\bm{e}_h^0,\dt\eta_h^1\bigr).
 \end{aligned}
\end{equation}
We now estimate the right-hand side of \eqref{eq:first-step-energy-identity}.

First, by \eqref{eq:projection-time-bounds}, \eqref{eq:diff-mean-value}, \eqref{eq:discrete-correction-bounds}, \eqref{eq:initial-extractor-bounds}, the $j=0$ bound in \eqref{eq:discrete-initial-history-bounds}, and $\eps=\kappa\tau^2$, we have
\[
 \norm[\big]{\tfrac12\dt\bm{e}_h^0+\bm{\xi}_h^0}\le C(h^k+\tau^2),
 \qquad
 \norm[\big]{\tau\Pi_h^V\dt(\partial_t\widehat{\bm{u}}_h^1-\partial_t\bm{u}^1)}
 +\norm{\eps\Dt\bm{w}_{*,h}^1}\le C(h^{k+1}+\tau^2).
\]
Applying the Cauchy--Schwarz inequality, \eqref{eq:discrete-correction-bounds}, and $\eps=\kappa\tau^2$ bounds the first two terms on the right-hand side of \eqref{eq:first-step-energy-identity} by
\begin{gather*}
 \Bigl|\Bigl(\tfrac12\dt\bm{e}_h^0+\bm{\xi}_h^0
   +\tau\Pi_h^V\dt(\partial_t\widehat{\bm{u}}_h^1-\partial_t\bm{u}^1)
   +\eps\Dt\bm{w}_{*,h}^1,\dt\bm{e}_h^1\Bigr)\Bigr|
 \le C(h^k+\tau^2)\norm{\dt\bm{e}_h^1},\\
 \tau\eps\nu\bigl|(\nabla\dt\bm{\ell}_h^1,\nabla\dt\bm{e}_h^1)\bigr|
 \le\tau\eps\nu\norm{\dt\bm{\ell}_h^1}_V\norm{\dt\bm{e}_h^1}_V
 \le C\tau^3\norm{\dt\bm{e}_h^1}_V.
\end{gather*}

Second, for the convection term in \eqref{eq:first-step-energy-identity}, recall $\bm{\sigma}^1=\widetilde{\bm{u}}_h^1-\bm{u}^1$ from \Cref{lem:discrete-comparison-approx}\textup{(\ref{itm:comparison-approx-bounds})} and $\bm{\sigma}_E^1=\Et\widetilde{\bm{u}}_h^1-\bm{u}^1$ from the proof of \Cref{lem:discrete-residuals}.
Writing $\Et\bm{u}_h^1=\Et\widetilde{\bm{u}}_h^1-\Et\bm{e}_h^1=\bm{u}^1+(\bm{\sigma}_E^1-\Et\bm{e}_h^1)$ and $\widetilde{\bm{u}}_h^1-\bm{e}_h^0=\bm{u}^1+(\bm{\sigma}^1-\bm{e}_h^0)$, we expand by bilinearity to obtain
\[
 \begin{aligned}
  &\Nh(\Et\bm{u}_h^1,\widetilde{\bm{u}}_h^1-\bm{e}_h^0)-\Nh(\bm{u}^1,\bm{u}^1)\\
  &\quad=\Nh(\bm{\sigma}_E^1-\Et\bm{e}_h^1,\bm{u}^1)
    +\Nh(\bm{u}^1,\bm{\sigma}^1-\bm{e}_h^0)\\
  &\qquad+\Nh(\bm{\sigma}_E^1-\Et\bm{e}_h^1,\bm{\sigma}^1-\bm{e}_h^0).
 \end{aligned}
\]
Since $\Et\bm{e}_h^1=2\bm{e}_h^0-\bm{e}_h^{-1}$, estimates \eqref{eq:discrete-comparison-error}, \eqref{eq:convection-extrap-error}, and the $j=-1,0$ bounds in \eqref{eq:discrete-initial-energy-bounds} established above give
\[
 \norm{\bm{\sigma}_E^1-\Et\bm{e}_h^1}_V+\norm{\bm{\sigma}^1-\bm{e}_h^0}_V
 \le C(h^k+\tau^2).
\]
Testing the first two terms on the right-hand side with $\dt\bm{e}_h^1$ and applying \eqref{eq:initial-strong-convection} together with $\norm{\bm{u}^1}_\X\le C$, we obtain
\[
 \begin{aligned}
  &\bigl|\bigl(\Nh(\bm{\sigma}_E^1-\Et\bm{e}_h^1,\bm{u}^1)
   +\Nh(\bm{u}^1,\bm{\sigma}^1-\bm{e}_h^0),\dt\bm{e}_h^1\bigr)\bigr|\\
  &\quad\le C_{\mathcal{N}}\norm{\bm{u}^1}_\X
       \bigl(\norm{\bm{\sigma}_E^1-\Et\bm{e}_h^1}_V
        +\norm{\bm{\sigma}^1-\bm{e}_h^0}_V\bigr)\norm{\dt\bm{e}_h^1}\\
  &\quad\le C(h^k+\tau^2)\norm{\dt\bm{e}_h^1}.
 \end{aligned}
\]
For the third term, applying \eqref{eq:discrete-convection-weak} gives
\[
 \begin{aligned}
  \bigl|\bigl(\Nh(\bm{\sigma}_E^1-\Et\bm{e}_h^1,\bm{\sigma}^1-\bm{e}_h^0),\dt\bm{e}_h^1\bigr)\bigr|
  &\le C_{\mathcal{N}}\norm{\bm{\sigma}_E^1-\Et\bm{e}_h^1}_V
       \norm{\bm{\sigma}^1-\bm{e}_h^0}_V\norm{\dt\bm{e}_h^1}_V\\
  &\le C(h^k+\tau^2)^2\norm{\dt\bm{e}_h^1}_V.
 \end{aligned}
\]
Since $\dt\bm{e}_h^1\in V_h$, $k\ge2$, and $0<h,\tau\le1$, the inverse inequality \eqref{eq:initial-inverse} implies $h^k\norm{\dt\bm{e}_h^1}_V\le Ch^{k-1}\norm{\dt\bm{e}_h^1}\le C\norm{\dt\bm{e}_h^1}$.
Thus $(h^k+\tau^2)\norm{\dt\bm{e}_h^1}_V\le C\bigl(\norm{\dt\bm{e}_h^1}+\sqrt{\tau}\norm{\dt\bm{e}_h^1}_V\bigr)$, so the third term is bounded by $C(h^k+\tau^2)\bigl(\norm{\dt\bm{e}_h^1}+\sqrt{\tau}\norm{\dt\bm{e}_h^1}_V\bigr)$.
Combining the bounds for all three terms, we obtain
\[
 \bigl|\bigl(\Nh(\Et\bm{u}_h^1,\widetilde{\bm{u}}_h^1-\bm{e}_h^0)
  -\Nh(\bm{u}^1,\bm{u}^1),\dt\bm{e}_h^1\bigr)\bigr|
 \le C(h^k+\tau^2)\bigl(\norm{\dt\bm{e}_h^1}+\sqrt{\tau}\norm{\dt\bm{e}_h^1}_V\bigr).
\]

Third, for the continuity term in \eqref{eq:first-step-energy-identity}, we bound each term of $S_h^1+\tfrac12\eps\dt\eta_h^0+\Bh\bm{e}_h^0$ in $L^2(\Omega)$.
By \eqref{eq:discrete-residual-bounds}, $\tau=\kappa^{-1/2}\sqrt{\eps}$, and $\tau\le1$, we have $\norm{S_h^1}\le C\tau^4=C\kappa^{-1/2}\sqrt{\eps}\,\tau^3\le C\sqrt{\eps}\,\tau^2$.
Using $\eps=\sqrt{\kappa\eps}\,\tau$ together with the bound $\tau\norm{\dt\eta_h^0}\le C(h^k+\tau^2)$ established above gives $\eps\norm{\dt\eta_h^0}\le C\sqrt{\eps}(h^k+\tau^2)$.
Combining these two bounds with $\norm{\Bh\bm{e}_h^0}\le C\sqrt{\eps}(h^k+\tau^2)$ from \eqref{eq:initial-div-rhs-bound} implies $\norm{S_h^1+\tfrac12\eps\dt\eta_h^0+\Bh\bm{e}_h^0}\le C\sqrt{\eps}(h^k+\tau^2)$.
Then we have
\[
 \bigl|\bigl(S_h^1+\tfrac12\eps\dt\eta_h^0+\Bh\bm{e}_h^0,\dt\eta_h^1\bigr)\bigr|
 \le C(h^k+\tau^2)\sqrt{\eps}\norm{\dt\eta_h^1}.
\]

Substituting these estimates into \eqref{eq:first-step-energy-identity} and using $\tau\le1$, we obtain
\[
 \begin{aligned}
  &\tfrac32\bigl(\norm{\dt\bm{e}_h^1}^2+\eps\norm{\dt\eta_h^1}^2\bigr)
   +\nu\tau\norm{\dt\bm{e}_h^1}_V^2\\
  &\quad\le C(h^k+\tau^2)\bigl(\norm{\dt\bm{e}_h^1}
       +\sqrt{\tau}\norm{\dt\bm{e}_h^1}_V
       +\sqrt{\eps}\norm{\dt\eta_h^1}\bigr).
 \end{aligned}
\]
Applying Young's inequality gives $\norm{\dt\bm{e}_h^1}+\sqrt{\eps}\norm{\dt\eta_h^1}+\sqrt{\tau}\norm{\dt\bm{e}_h^1}_V\le C(h^k+\tau^2)$, establishing the $j=1$ bound in \eqref{eq:discrete-initial-history-bounds}.
Writing $\bm{e}_h^1=\bm{e}_h^0+\tau\dt\bm{e}_h^1$ and $\eta_h^1=\eta_h^0+\tau\dt\eta_h^1$, and using $\tau=\kappa^{-1/2}\sqrt{\eps}$ and $\tau(h^k+\tau^2)\le 2(h^{k+1}+\tau^3)$, we obtain the $j=1$ bounds in \eqref{eq:discrete-initial-l2-bound}--\eqref{eq:discrete-initial-energy-bounds}, completing the proof.
\end{proof}

\subsection{Stability and error estimates}\label{sec:discrete-error}

Before turning to the convergence analysis, we establish the unconditional energy stability of \Cref{scheme:ac}.

\begin{theorem}[Unconditional energy stability]\label{thm:discrete-stability}
For any $h,\tau,\eps>0$, any $\bm{f}(t_n)\in\bm{L}^2(\Omega)$ ($1\le n\le N$), and any initial data $(\bm{u}_h^j,p_h^j)\in V_h\times Q_h$ ($j=-1,0$), the solution of \Cref{scheme:ac} satisfies, for every $1\le m\le N$,
\begin{equation}\label{eq:scheme-energy-stability}
 \begin{aligned}
  &\G(\bm{u}_h^m,\bm{u}_h^{m-1})+\eps\G(p_h^m,p_h^{m-1})
   +\tfrac14\sum_{n=1}^m\bigl(\norm{\delta^2\bm{u}_h^n}^2
     +\eps\norm{\delta^2 p_h^n}^2\bigr)\\
  &\quad+\frac{\nu\tau}{2}\sum_{n=1}^m\norm{\bm{u}_h^n}_V^2
   \le \G(\bm{u}_h^0,\bm{u}_h^{-1})+\eps\G(p_h^0,p_h^{-1})
   +\frac{\tau}{2\nu}\sum_{n=1}^m\norm{\bm{f}_h(t_n)}_{V_h'}^2.
 \end{aligned}
\end{equation}
\end{theorem}

\begin{proof}
Testing the momentum and continuity equations in \eqref{eq:scheme} with $\tau\bm{u}_h^n$ and $\tau p_h^n$, respectively, and adding the two equations, we see that the pressure--divergence terms cancel by \eqref{eq:discrete-operators} and the convection term vanishes by \eqref{eq:discrete-convection-cancellation}.
Applying the BDF2 energy identity \eqref{eq:bdf2-energy-identity} gives
\[
 \begin{aligned}
  &\bigl[\G(\bm{u}_h^n,\bm{u}_h^{n-1})+\eps\G(p_h^n,p_h^{n-1})\bigr]
   -\bigl[\G(\bm{u}_h^{n-1},\bm{u}_h^{n-2})+\eps\G(p_h^{n-1},p_h^{n-2})\bigr]\\
  &\qquad+\tfrac14\bigl(\norm{\delta^2\bm{u}_h^n}^2
   +\eps\norm{\delta^2 p_h^n}^2\bigr)
   +\nu\tau\norm{\bm{u}_h^n}_V^2
   =\tau(\bm{f}_h(t_n),\bm{u}_h^n).
 \end{aligned}
\]
Bounding the right-hand side by $\tau|(\bm{f}_h(t_n),\bm{u}_h^n)|\le\frac{\nu\tau}{2}\norm{\bm{u}_h^n}_V^2+\frac{\tau}{2\nu}\norm{\bm{f}_h(t_n)}_{V_h'}^2$ and summing over $1\le n\le m$ gives \eqref{eq:scheme-energy-stability}.
\end{proof}

We now turn to the proof of \Cref{thm:discrete}, which by the error splitting \eqref{eq:discrete-error-splitting} reduces to bounding the discrete errors $(\bm{e}_h^n,\eta_h^n)$.
As in \eqref{eq:scheme-energy-stability}, a direct energy estimate for the error system \eqref{eq:discrete-error-equations} controls only $\sqrt{\eps}\norm{\eta_h^n}$.
To obtain the optimal bound for $\norm{\eta_h^n}$, we apply the discrete inf--sup condition \eqref{eq:discrete-infsup} to $\eta_h^n$ using the momentum error equation \eqref{eq:discrete-error-momentum}, which requires $O(h^k+\tau^2)$ bounds for both $\Dt\bm{e}_h^n$ in $\bm{L}^2(\Omega)$ and $\bm{e}_h^n$ in $V$.
In particular, controlling $\Dt\bm{e}_h^n$ and obtaining the optimal $V$-norm bound for $\bm{e}_h^n$ rely on estimating the backward-differenced error $(\dt\bm{e}_h^n,\dt\eta_h^n)$ alongside $(\bm{e}_h^n,\eta_h^n)$.
Accordingly, we define the two discrete error energies by
\begin{equation}\label{eq:discrete-error-energies}
 \begin{aligned}
  \EE_0^n&=\G(\bm{e}_h^n,\bm{e}_h^{n-1})+\eps\G(\eta_h^n,\eta_h^{n-1}),
  &\qquad 0\le n\le N,\\
  \EE_1^n&=\G(\dt\bm{e}_h^n,\dt\bm{e}_h^{n-1})+\eps\G(\dt\eta_h^n,\dt\eta_h^{n-1}),
  &\qquad 1\le n\le N.
 \end{aligned}
\end{equation}
We begin with the primary error estimate for $\EE_0^n$, which gives both the optimal $\bm{L}^2(\Omega)$ velocity bound and a suboptimal velocity $V$-error bound.

\begin{lemma}\label{lem:discrete-l2-error}
Under the assumptions of \Cref{thm:discrete}, for all sufficiently small $h,\tau>0$,
\begin{equation}\label{eq:discrete-basic-energy-bound}
 \max_{0\le n\le N}\EE_0^n+\nu\tau\sum_{n=1}^N\norm{\bm{e}_h^n}_V^2
 \le C(h^{k+1}+\tau^2)^2.
\end{equation}
Consequently,
\begin{equation}\label{eq:discrete-global-smallness}
 \max_{-1\le n\le N}\norm{\bm{e}_h^n}\le C(h^{k+1}+\tau^2),
 \qquad
 \max_{-1\le n\le N}\norm{\bm{e}_h^n}_V\le C(h^k+\tau^{3/2}).
\end{equation}
\end{lemma}

\begin{proof}
For $1\le n\le N$, testing \eqref{eq:discrete-error-momentum} with $\tau\bm{e}_h^n$ and \eqref{eq:discrete-error-continuity} with $\tau\eta_h^n$, adding the two equations, and using $(\Bh^*\eta_h^n,\bm{e}_h^n)-(\Bh\bm{e}_h^n,\eta_h^n)=0$, skew-symmetry \eqref{eq:discrete-convection-cancellation}, and the BDF2 identity \eqref{eq:bdf2-energy-identity}, we obtain
\begin{equation}\label{eq:step1-energy-identity}
 \begin{aligned}
  &\EE_0^n-\EE_0^{n-1}
   +\tfrac14\bigl(\norm{\delta^2\bm{e}_h^n}^2
     +\eps\norm{\delta^2\eta_h^n}^2\bigr)
   +\nu\tau\norm{\bm{e}_h^n}_V^2\\
  &\quad=\tau(\bm{R}_h^n,\bm{e}_h^n)+\tau(S_h^n,\eta_h^n)
    -\tau\bigl(\Nh(\Et\bm{e}_h^n,\widetilde{\bm{u}}_h^n),\bm{e}_h^n\bigr)\\
  &\quad=:\mathcal{I}_{0,1}^n+\mathcal{I}_{0,2}^n+\mathcal{I}_{0,3}^n.
 \end{aligned}
\end{equation}
By \Cref{lem:discrete-residuals} and the Cauchy--Schwarz and Young inequalities, we have
\[
 \begin{aligned}
  |\mathcal{I}_{0,1}^n|
  &\le \tau\norm{\bm{R}_h^n}_{V_h'}\norm{\bm{e}_h^n}_V
   \le\frac{\nu\tau}{6}\norm{\bm{e}_h^n}_V^2
      +\frac{3\tau}{2\nu}\norm{\bm{R}_h^n}_{V_h'}^2
   \le\frac{\nu\tau}{6}\norm{\bm{e}_h^n}_V^2+C\tau(h^{k+1}+\tau^2)^2,\\
  |\mathcal{I}_{0,2}^n|
  &\le \tau\norm{S_h^n}\norm{\eta_h^n}
   \le 2\tau\EE_0^n+\frac{\tau}{2\eps}\norm{S_h^n}^2
   \le 2\tau\EE_0^n+C\tau^7.
 \end{aligned}
\]
To estimate $\mathcal{I}_{0,3}^n$, we substitute $\widetilde{\bm{u}}_h^n=\bm{u}^n+\bm{\sigma}^n$ into $\Nh(\Et\bm{e}_h^n,\widetilde{\bm{u}}_h^n)$ and split it by bilinearity.
Applying \eqref{eq:discrete-convection-mixed} to the $\bm{u}^n$ term (with $\norm{\bm{u}^n}_\X\le C$ from \eqref{eq:exact-solution-X-regularity}) and \eqref{eq:discrete-convection-weak} to the $\bm{\sigma}^n$ term (with $\norm{\bm{\sigma}^n}_V\le C(h^k+\tau^2)$ from \eqref{eq:discrete-comparison-error}), and using $\norm{\Et\bm{e}_h^n}^2\le 4\EE_0^{n-1}$ together with Young's inequality, we find
\[
 \begin{aligned}
  |\mathcal{I}_{0,3}^n|
  &\le C_{\mathcal{N}}\tau\bigl(\norm{\bm{u}^n}_\X\norm{\Et\bm{e}_h^n}
       +\norm{\bm{\sigma}^n}_V\norm{\Et\bm{e}_h^n}_V\bigr)\norm{\bm{e}_h^n}_V\\
  &\le\frac{\nu\tau}{6}\norm{\bm{e}_h^n}_V^2
      +C\tau\EE_0^{n-1}
      +C_1\tau(h^k+\tau^2)^2\norm{\Et\bm{e}_h^n}_V^2,
 \end{aligned}
\]
for a constant $C_1>0$ independent of $h$ and $\tau$.

Using $\norm{\Et\bm{e}_h^n}_V^2\le 8\norm{\bm{e}_h^{n-1}}_V^2+2\norm{\bm{e}_h^{n-2}}_V^2$, we have for $1\le m\le N$,
\[
 \sum_{n=1}^m\norm{\Et\bm{e}_h^n}_V^2
 \le 10\sum_{n=1}^{m-1}\norm{\bm{e}_h^n}_V^2
     +10\norm{\bm{e}_h^0}_V^2+2\norm{\bm{e}_h^{-1}}_V^2.
\]
Summing \eqref{eq:step1-energy-identity} over $1\le n\le m$, using $\sum_{n=1}^m\EE_0^{n-1}\le\EE_0^0+\sum_{n=1}^m\EE_0^n$, and choosing $h$ and $\tau$ sufficiently small so that $10C_1(h^k+\tau^2)^2\le\nu/6$ to absorb the interior sum into the viscous dissipation on the left-hand side, we obtain
\[
 \begin{aligned}
  \EE_0^m+\frac{\nu\tau}{2}\sum_{n=1}^m\norm{\bm{e}_h^n}_V^2
  &\le (1+C\tau)\EE_0^0+C_1\tau(h^k+\tau^2)^2
       \bigl(10\norm{\bm{e}_h^0}_V^2+2\norm{\bm{e}_h^{-1}}_V^2\bigr)\\
  &\quad+C(h^{k+1}+\tau^2)^2+C\tau\sum_{n=1}^m\EE_0^n.
 \end{aligned}
\]
By \Cref{lem:discrete-initial-energies}, $\G(a,b)\le\tfrac32(\norm{a}^2+\norm{b}^2)$, $\eps=\kappa\tau^2$, and $(h^k+\tau^2)^2\le 2(h^{k+1}+\tau^2)$ for $k\ge2$, the initial terms satisfy
\begin{gather*}
 \EE_0^0\le C\bigl((h^{k+1}+\tau^3)^2+\tau^2(h^k+\tau^2)^2\bigr)\le C(h^{k+1}+\tau^2)^2,\\
 \tau(h^k+\tau^2)^2\bigl(\norm{\bm{e}_h^0}_V^2+\norm{\bm{e}_h^{-1}}_V^2\bigr)
 \le C\tau(h^k+\tau^2)^4\le C(h^{k+1}+\tau^2)^2.
\end{gather*}
Substituting these bounds into the summed inequality above gives
\[
 \EE_0^m+\frac{\nu\tau}{2}\sum_{n=1}^m\norm{\bm{e}_h^n}_V^2
 \le C(h^{k+1}+\tau^2)^2+C\tau\sum_{n=1}^m\EE_0^n,
 \qquad 1\le m\le N.
\]
For $\tau$ sufficiently small, applying the discrete Gronwall inequality (\Cref{lem:discrete-gronwall}) together with $\EE_0^0\le C(h^{k+1}+\tau^2)^2$ proves \eqref{eq:discrete-basic-energy-bound}.
Consequently, $\norm{\bm{e}_h^n}\le 2\sqrt{\EE_0^n}$ ($1\le n\le N$) and \eqref{eq:discrete-initial-l2-bound} give the first bound in \eqref{eq:discrete-global-smallness}.
Furthermore, for $1\le n\le N$, \eqref{eq:discrete-basic-energy-bound} implies both $\norm{\bm{e}_h^n}\le C(h^{k+1}+\tau^2)$ and $\sqrt{\tau}\norm{\bm{e}_h^n}_V\le C(h^{k+1}+\tau^2)$.
Combining the inverse inequality \eqref{eq:initial-inverse} with $\norm{\bm{e}_h^n}_V=\tau^{-1/2}(\sqrt{\tau}\norm{\bm{e}_h^n}_V)$ and using $\min(a,b)(x+y)\le ax+by$ ($a,b,x,y\ge0$), we deduce that
\[
 \begin{aligned}
  \norm{\bm{e}_h^n}_V
  &\le C\min(h^{-1},\tau^{-1/2})(h^{k+1}+\tau^2)\\
  &\le C\bigl(h^{-1}h^{k+1}+\tau^{-1/2}\tau^2\bigr)
   =C(h^k+\tau^{3/2}).
 \end{aligned}
\]
Combining this bound with \eqref{eq:discrete-initial-energy-bounds} for $n=-1,0$ completes the proof of \eqref{eq:discrete-global-smallness}.
\end{proof}

Next, we establish the discrete time-derivative energy estimate for $\EE_1^n$ in \eqref{eq:discrete-error-energies}.

\begin{lemma}\label{lem:discrete-diff-energy}
Under the assumptions of \Cref{thm:discrete}, for all sufficiently small $h,\tau>0$,
\begin{equation}\label{eq:discrete-differentiated-energy-bound}
 \max_{1\le n\le N}\EE_1^n+\nu\tau\sum_{n=1}^N\norm{\dt\bm{e}_h^n}_V^2
 \le C(h^k+\tau^2)^2.
\end{equation}
\end{lemma}

\begin{proof}
For $2\le n\le N$, taking the backward difference $\dt$ of \eqref{eq:discrete-error-equations} and expanding the two convection terms via the discrete product rules
\[
\begin{aligned}
\dt\Nh(\bm{a}^n,\bm{b}^n)&=\Nh(\bm{a}^n,\dt\bm{b}^n)+\Nh(\dt\bm{a}^n,\bm{b}^{n-1}), \\ 
\dt\Nh(\bm{a}^n,\bm{b}^n)&=\Nh(\dt\bm{a}^n,\bm{b}^n)+\Nh(\bm{a}^{n-1},\dt\bm{b}^n),
\end{aligned}
\]
with $\dt\bm{u}_h^j=\dt\widetilde{\bm{u}}_h^j-\dt\bm{e}_h^j$, we find that $(\dt\bm{e}_h^n,\dt\eta_h^n)$ satisfies
\begin{subequations}\label{eq:diff-error-system}
 \begin{align}
  \begin{split}
   &\Dt\dt\bm{e}_h^n+\nu\Ah\dt\bm{e}_h^n+\Bh^*\dt\eta_h^n
    +\Nh(\Et\bm{u}_h^n,\dt\bm{e}_h^n)\\
   &\qquad+\Nh\bigl(\Et\dt\bm{e}_h^n,\widetilde{\bm{u}}_h^n-\bm{e}_h^{n-1}\bigr)
    =\dt\bm{R}_h^n-\bm{K}_h^n,
  \end{split}\label{eq:diff-error-momentum}\\
  &\eps\Dt\dt\eta_h^n-\Bh\dt\bm{e}_h^n=\dt S_h^n,\label{eq:diff-error-continuity}
 \end{align}
\end{subequations}
where $\bm{K}_h^n=\Nh(\Et\dt\widetilde{\bm{u}}_h^n,\bm{e}_h^{n-1})+\Nh(\Et\bm{e}_h^{n-1},\dt\widetilde{\bm{u}}_h^n)$.
To bound $\bm{K}_h^n$, we write $\dt\widetilde{\bm{u}}_h^j=\dt\bm{u}^j+\dt\bm{\sigma}^j$ for $0\le j\le N$, so that $\Et\dt\widetilde{\bm{u}}_h^n=\Et\dt\bm{u}^n+\Et\dt\bm{\sigma}^n$.
By \eqref{eq:exact-solution-X-regularity} and \eqref{eq:diff-mean-value}, $\norm{\dt\bm{u}^j}_\X\le C$ for $0\le j\le N$, while \eqref{eq:discrete-comparison-error} gives $\norm{\dt\bm{\sigma}^j}_V\le C(h^k+\tau^2)$.
Hence, $\norm{\Et\dt\bm{u}^n}_\X\le C$ and $\norm{\Et\dt\bm{\sigma}^n}_V\le C(h^k+\tau^2)$.
Splitting both terms of $\bm{K}_h^n$ by bilinearity, applying \eqref{eq:discrete-convection-mixed} and \eqref{eq:discrete-convection-weak}, and using $\Et\bm{e}_h^{n-1}=2\bm{e}_h^{n-2}-\bm{e}_h^{n-3}$, we obtain
\[
 \begin{aligned}
  \norm[\big]{\Nh(\Et\dt\widetilde{\bm{u}}_h^n,\bm{e}_h^{n-1})}_{V_h'}
  &\le C_{\mathcal{N}}\bigl(\norm{\Et\dt\bm{u}^n}_\X\norm{\bm{e}_h^{n-1}}
       +\norm{\Et\dt\bm{\sigma}^n}_V\norm{\bm{e}_h^{n-1}}_V\bigr)\\
  &\le C\bigl(\norm{\bm{e}_h^{n-1}}+(h^k+\tau^2)\norm{\bm{e}_h^{n-1}}_V\bigr),\\
  \norm[\big]{\Nh(\Et\bm{e}_h^{n-1},\dt\widetilde{\bm{u}}_h^n)}_{V_h'}
  &\le C_{\mathcal{N}}\bigl(\norm{\dt\bm{u}^n}_\X\norm{\Et\bm{e}_h^{n-1}}
       +\norm{\dt\bm{\sigma}^n}_V\norm{\Et\bm{e}_h^{n-1}}_V\bigr)\\
  &\le C\bigl(\norm{\Et\bm{e}_h^{n-1}}+(h^k+\tau^2)\norm{\Et\bm{e}_h^{n-1}}_V\bigr)\\
  &\le C\sum_{j=n-3}^{n-2}\bigl(\norm{\bm{e}_h^j}+(h^k+\tau^2)\norm{\bm{e}_h^j}_V\bigr).
 \end{aligned}
\]
Combining these two bounds and applying \eqref{eq:discrete-global-smallness}, we arrive at
\begin{equation}\label{eq:Kh-bound}
 \begin{aligned}
  \norm{\bm{K}_h^n}_{V_h'}
  &\le C\sum_{j=n-3}^{n-1}\bigl(\norm{\bm{e}_h^j}+(h^k+\tau^2)\norm{\bm{e}_h^j}_V\bigr)\\
  &\le C\bigl(h^{k+1}+\tau^2+(h^k+\tau^2)(h^k+\tau^{3/2})\bigr)
   \le C(h^k+\tau^2).
 \end{aligned}
\end{equation}

Testing \eqref{eq:diff-error-momentum} with $\tau\dt\bm{e}_h^n$ and \eqref{eq:diff-error-continuity} with $\tau\dt\eta_h^n$, adding the resulting equations, and applying skew-symmetry \eqref{eq:discrete-convection-cancellation} and the BDF2 identity \eqref{eq:bdf2-energy-identity} gives, for $2\le n\le N$,
\begin{equation}\label{eq:step2-energy-identity}
 \begin{aligned}
  \EE_1^n-\EE_1^{n-1}
  &+\tfrac14\bigl(\norm{\delta^2\dt\bm{e}_h^n}^2
    +\eps\norm{\delta^2\dt\eta_h^n}^2\bigr)
   +\nu\tau\norm{\dt\bm{e}_h^n}_V^2\\
  &=\tau(\dt\bm{R}_h^n-\bm{K}_h^n,\dt\bm{e}_h^n)
    +\tau(\dt S_h^n,\dt\eta_h^n)\\
  &\quad-\tau\bigl(\Nh(\Et\dt\bm{e}_h^n,\widetilde{\bm{u}}_h^n-\bm{e}_h^{n-1}),\dt\bm{e}_h^n\bigr)
   =:\mathcal{I}_{1,1}^n+\mathcal{I}_{1,2}^n+\mathcal{I}_{1,3}^n.
 \end{aligned}
\end{equation}
By \Cref{lem:discrete-residuals}, \eqref{eq:Kh-bound}, and Young's inequality,
\begin{gather*}
 |\mathcal{I}_{1,1}^n|\le\frac{\nu\tau}{6}\norm{\dt\bm{e}_h^n}_V^2+C\tau(h^k+\tau^2)^2,\\
 |\mathcal{I}_{1,2}^n|\le 2\tau\EE_1^n+\frac{\tau}{2\eps}\norm{\dt S_h^n}^2
 \le 2\tau\EE_1^n+C\tau^5.
\end{gather*}
To estimate $\mathcal{I}_{1,3}^n$, we decompose $\widetilde{\bm{u}}_h^n-\bm{e}_h^{n-1}=\bm{u}^n+(\bm{\sigma}^n-\bm{e}_h^{n-1})$, where $\norm{\bm{u}^n}_\X\le C$ by \eqref{eq:exact-solution-X-regularity} and $\norm{\bm{\sigma}^n-\bm{e}_h^{n-1}}_V\le C(h^k+\tau^{3/2})$ by \eqref{eq:discrete-comparison-error} and \eqref{eq:discrete-global-smallness}.
Splitting $\mathcal{I}_{1,3}^n$ by bilinearity, applying \eqref{eq:discrete-convection-mixed} to the $\bm{u}^n$ term and \eqref{eq:discrete-convection-weak} to the $\bm{\sigma}^n-\bm{e}_h^{n-1}$ term, and using $\norm{\Et\dt\bm{e}_h^n}^2\le 4\EE_1^{n-1}$ together with Young's inequality, we obtain
\[
 \begin{aligned}
  |\mathcal{I}_{1,3}^n|
  &\le C_{\mathcal{N}}\tau\bigl(\norm{\bm{u}^n}_\X\norm{\Et\dt\bm{e}_h^n}
       +\norm{\bm{\sigma}^n-\bm{e}_h^{n-1}}_V\norm{\Et\dt\bm{e}_h^n}_V\bigr)
       \norm{\dt\bm{e}_h^n}_V\\
  &\le C\tau\bigl(\norm{\Et\dt\bm{e}_h^n}
       +(h^k+\tau^{3/2})\norm{\Et\dt\bm{e}_h^n}_V\bigr)\norm{\dt\bm{e}_h^n}_V\\
  &\le\frac{\nu\tau}{6}\norm{\dt\bm{e}_h^n}_V^2
      +C\tau\EE_1^{n-1}
      +C_2\tau(h^k+\tau^{3/2})^2\norm{\Et\dt\bm{e}_h^n}_V^2,
 \end{aligned}
\]
with $C_2>0$ independent of $h$ and $\tau$.

Using $\norm{\Et\dt\bm{e}_h^n}_V^2\le 8\norm{\dt\bm{e}_h^{n-1}}_V^2+2\norm{\dt\bm{e}_h^{n-2}}_V^2$, we have, for $2\le m\le N$,
\[
 \sum_{n=2}^m\norm{\Et\dt\bm{e}_h^n}_V^2
 \le 10\sum_{n=2}^{m-1}\norm{\dt\bm{e}_h^n}_V^2
     +10\norm{\dt\bm{e}_h^1}_V^2+2\norm{\dt\bm{e}_h^0}_V^2.
\]
Summing \eqref{eq:step2-energy-identity} over $2\le n\le m$, using $\sum_{n=2}^m\EE_1^{n-1}\le\sum_{n=1}^m\EE_1^n$, and choosing $h$ and $\tau$ sufficiently small (independently) so that $10C_2(h^k+\tau^{3/2})^2\le\nu/6$ to absorb the interior sum into the viscous dissipation on the left-hand side, we obtain
\[
 \begin{aligned}
  \EE_1^m+\frac{\nu\tau}{2}\sum_{n=2}^m\norm{\dt\bm{e}_h^n}_V^2
  &\le \EE_1^1+C_2\tau(h^k+\tau^{3/2})^2
       \bigl(10\norm{\dt\bm{e}_h^1}_V^2+2\norm{\dt\bm{e}_h^0}_V^2\bigr)\\
  &\quad+C(h^k+\tau^2)^2+C\tau\sum_{n=1}^m\EE_1^n.
 \end{aligned}
\]
We next bound the remaining initial terms and the $n=1$ viscous dissipation.
Using $\G(a,b)\le\tfrac32(\norm{a}^2+\norm{b}^2)$, $\sqrt{\eps}\dt\eta_h^j=\sqrt{\kappa}(\eta_h^j-\eta_h^{j-1})$ ($j=0,1$), and \Cref{lem:discrete-initial-energies}, we have
\[
 \EE_1^1+\nu\tau\norm{\dt\bm{e}_h^1}_V^2\le C(h^k+\tau^2)^2,
\]
which together with $10C_2(h^k+\tau^{3/2})^2\le\nu/6$ also gives $10C_2\tau(h^k+\tau^{3/2})^2\norm{\dt\bm{e}_h^1}_V^2\le\frac{\nu\tau}{6}\norm{\dt\bm{e}_h^1}_V^2\le C(h^k+\tau^2)^2$.
By the inverse inequality \eqref{eq:initial-inverse}, $\tau\dt\bm{e}_h^0=\bm{e}_h^0-\bm{e}_h^{-1}$, and \Cref{lem:discrete-initial-energies}, we obtain
\[
 \tau(h^k+\tau^{3/2})^2\norm{\dt\bm{e}_h^0}_V^2
 \le C\tau\bigl(h^{2k-2}\norm{\dt\bm{e}_h^0}^2+\tau\norm{\bm{e}_h^0-\bm{e}_h^{-1}}_V^2\bigr)
 \le C(h^k+\tau^2)^2.
\]
Adding $\frac{\nu\tau}{2}\norm{\dt\bm{e}_h^1}_V^2$ to both sides of the summed inequality above and substituting these initial bounds (which also cover the case $m=1$), we arrive at
\[
 \EE_1^m+\frac{\nu\tau}{2}\sum_{n=1}^m\norm{\dt\bm{e}_h^n}_V^2
 \le C(h^k+\tau^2)^2+C\tau\sum_{n=1}^m\EE_1^n,
 \qquad 1\le m\le N.
\]
For $\tau$ sufficiently small, applying the discrete Gronwall inequality (\Cref{lem:discrete-gronwall}) proves \eqref{eq:discrete-differentiated-energy-bound}.
\end{proof}

We are now ready to complete the proof of \Cref{thm:discrete}.

\begin{proof}[Proof of \Cref{thm:discrete}]
Combining the error splitting \eqref{eq:discrete-error-splitting} with the $\bm{L}^2(\Omega)$ bound in \eqref{eq:discrete-global-smallness} of \Cref{lem:discrete-l2-error} immediately establishes \eqref{eq:main-L2}.

Next, telescoping $\bm{e}_h^n=\bm{e}_h^0+\tau\sum_{j=1}^n\dt\bm{e}_h^j$ and applying the Cauchy--Schwarz inequality together with \eqref{eq:discrete-initial-energy-bounds} and \eqref{eq:discrete-differentiated-energy-bound} gives, for all $1\le n\le N$,
\begin{equation}\label{eq:discrete-optimal-V-bound}
 \norm{\bm{e}_h^n}_V
 \le\norm{\bm{e}_h^0}_V
    +\sqrt{t_n}\left(\tau\sum_{j=1}^n\norm{\dt\bm{e}_h^j}_V^2\right)^{1/2}
 \le C(h^k+\tau^2).
\end{equation}
Combining \eqref{eq:discrete-optimal-V-bound} with \eqref{eq:discrete-initial-energy-bounds}, \eqref{eq:exact-solution-X-regularity}, and \eqref{eq:discrete-comparison-error} implies
\[
 \max_{1\le n\le N}\norm{\Et\bm{e}_h^n}_V\le C(h^k+\tau^2),
 \qquad
 \max_{1\le n\le N}\bigl(\norm{\widetilde{\bm{u}}_h^n}_V+\norm{\Et\bm{u}_h^n}_V\bigr)\le C,
\]
while \eqref{eq:discrete-initial-history-bounds} and \eqref{eq:discrete-differentiated-energy-bound} give $\norm{\Dt\bm{e}_h^n}\le\tfrac32\norm{\dt\bm{e}_h^n}+\tfrac12\norm{\dt\bm{e}_h^{n-1}}\le C(h^k+\tau^2)$ for all $1\le n\le N$.

Finally, testing the momentum error equation \eqref{eq:discrete-error-momentum} with $\bm{v}_h\in V_h$ and applying the discrete inf--sup condition \eqref{eq:discrete-infsup}, \eqref{eq:discrete-convection-weak}, and \Cref{lem:discrete-residuals}, we obtain, for every $1\le n\le N$,
\begin{equation}\label{eq:discrete-pressure-bound}
 \begin{aligned}
  \beta_0\norm{\eta_h^n}
  &\le\sup_{\bm{0}\ne\bm{v}_h\in V_h}
     \frac{|(\eta_h^n,\Div\bm{v}_h)|}{\norm{\bm{v}_h}_V}\\
  &\le C\bigl(\norm{\Dt\bm{e}_h^n}+\nu\norm{\bm{e}_h^n}_V
              +\norm{\bm{R}_h^n}_{V_h'}\bigr)\\
  &\quad+C\bigl(\norm{\Et\bm{u}_h^n}_V\norm{\bm{e}_h^n}_V
                +\norm{\Et\bm{e}_h^n}_V\norm{\widetilde{\bm{u}}_h^n}_V\bigr)
   \le C(h^k+\tau^2).
 \end{aligned}
\end{equation}
Combining \eqref{eq:discrete-optimal-V-bound} and \eqref{eq:discrete-pressure-bound} with the initial estimate \eqref{eq:discrete-initial-energy-bounds} at $n=0$ and substituting into \eqref{eq:discrete-error-splitting} establishes \eqref{eq:main-endpoint} and completes the proof.
\end{proof}

\section{Numerical experiments}\label{sec:numerics}

In this section, we present numerical experiments to verify the optimal convergence rates established in \Cref{thm:discrete} and to assess the stability and robustness of the proposed method.
We denote the proposed artificial compressibility BDF2 method (\Cref{scheme:ac}) by AC-BDF2.
For comparison, we consider two existing second-order decoupled methods: the incremental BDF2 consistent splitting scheme (CS)~\cite{GuermondShen2003Consistent,GuermondMinevShen2006} and the backward Euler artificial compressibility scheme with a time filter (BEAC-TF)~\cite{LiWuLi2025}. 
For $n\ge2$, the two reference schemes are given as follows, using the definitions of the discrete operators from \eqref{eq:discrete-operators} and \eqref{eq:differences}.

\begin{scheme}[CS]\label{scheme:cs-th}
For $n\ge2$, find $\bm{u}_h^n\in V_h$ such that
\begin{equation}\label{eq:cs-th-velocity}
 \Dt\bm{u}_h^n+\nu\Ah\bm{u}_h^n
 +\Nh(\Et\bm{u}_h^n,\bm{u}_h^n)+\Bh^*\Et p_h^n=\bm{f}_h(t_n).
\end{equation}
Next, find $\phi_h^n,p_h^n\in Q_h$ such that, for all $q_h\in Q_h$,
\begin{subequations}\label{eq:cs-recovery}
 \begin{align}
  (\nabla\phi_h^n,\nabla q_h)&=(\Dt\bm{u}_h^n,\nabla q_h),\label{eq:cs-potential}\\
  (p_h^n,q_h)&=(\phi_h^n+\Et p_h^n-\nu\Div\bm{u}_h^n,q_h).\label{eq:cs-pressure}
 \end{align}
\end{subequations}
\end{scheme}

\begin{scheme}[BEAC-TF]\label{scheme:beac-tf}
For $n\ge2$, compute the provisional pair $(\breve{\bm{u}}_h^n,\breve{p}_h^n)\in V_h\times Q_h$ from
\begin{equation}\label{eq:beac-tf-stage}
 \begin{gathered}
  \frac{\breve{\bm{u}}_h^n-\bm{u}_h^{n-1}}{\tau}
     +\nu\Ah\breve{\bm{u}}_h^n+\Nh(\Et\bm{u}_h^n,\breve{\bm{u}}_h^n)
     +\Bh^*\breve{p}_h^n=\bm{f}_h(t_n),\\
  \breve{p}_h^n=p_h^{n-1}+\frac{\tau}{\eps}\Bh\breve{\bm{u}}_h^n,
 \end{gathered}
\end{equation}
and then apply the time filter
\begin{equation}\label{eq:beac-tf-filter}
 \begin{aligned}
  \bm{u}_h^n &=\breve{\bm{u}}_h^n
      -\tfrac13\bigl(\breve{\bm{u}}_h^n-2\bm{u}_h^{n-1}+\bm{u}_h^{n-2}\bigr),\\
  p_h^n &=\breve{p}_h^n
      -\tfrac13\bigl(\breve{p}_h^n-2p_h^{n-1}+p_h^{n-2}\bigr).
 \end{aligned}
\end{equation}
\end{scheme}

Both comparison schemes initialize $(\bm{u}_h^0,p_h^0)$ by interpolating the exact initial data $(\bm{u}(0),p(0))$ into $V_h\times Q_h$ and compute the first step $n=1$ by the corresponding first-order backward Euler method, which is a standard startup procedure for two-step time-stepping schemes.

Unless otherwise specified, all numerical experiments use $P_2/P_1$ Taylor--Hood finite elements on triangular meshes.
For both artificial compressibility schemes AC-BDF2 and BEAC-TF, we set $\eps=\tau^2$ ($\kappa=1$).
All numerical experiments are implemented using the Firedrake finite element library~\cite{RathgeberEtAl2017}.

\subsection{Convergence tests}\label{sec:convergence-tests}

To verify the temporal and spatial accuracy of the proposed method, we consider a manufactured solution in the square domain $\Omega=(0,\pi)^2$ with no-slip boundary conditions.
Let $\psi_0=2\sin^2 x\sin^2 y$ and $a(t)=e^{-t/2}$.
The exact solution of \eqref{eq:ns} is given by
\begin{equation}\label{eq:wall-vortex}
 \bm{u}=3a(t)(\partial_y\psi_0,-\partial_x\psi_0),\qquad
 p=a(t)\bigl(\tfrac12-\psi_0\bigr),
\end{equation}
with the external force $\bm{f}$ chosen to match the exact solution.
We set the kinematic viscosity to $\nu=0.1$ and the final time to $T=1$.

The computational domain is partitioned into $m\times m$ uniform squares, each divided into two triangles, and the equations are integrated over $N$ uniform time steps of size $\tau=1/N$.
To isolate the effect of the prepared initialization, we test two variants of AC-BDF2: \emph{prepared AC-BDF2} computes the starting levels $n=-1,0$ via \Cref{scheme:discrete-initialization} with $\gamma=1$ and applies \Cref{scheme:ac} from $n=1$, whereas \emph{copied AC-BDF2} interpolates $(\bm{u}(0),p(0))$, takes one backward Euler artificial compressibility step, and then applies \Cref{scheme:ac} for $n\ge2$.
We also compare these two variants with CS (\Cref{scheme:cs-th}) and BEAC-TF (\Cref{scheme:beac-tf}).
For $z\in\{\bm{u},p\}$, we evaluate the discrete $L^2$-in-time, $L^\infty$-in-time, and terminal $L^2$ errors, together with the terminal velocity $H^1$ error, defined by
\[
 \begin{aligned}
  \Err_2(z)&=\Bigl(\tau\sum_{n=1}^N\norm{z_h^n-z(t_n)}^2\Bigr)^{1/2},&\qquad
  \Err_\infty(z)&=\max_{0\le n\le N}\norm{z_h^n-z(t_n)},\\
  \Err_T(z)&=\norm{z_h^N-z(T)},&\qquad
  \Err_{T,H^1}(\bm{u})&=\norm{\bm{u}_h^N-\bm{u}(T)}_{H^1}.
 \end{aligned}
\]

\begin{figure}[!htbp]
  \centering
  \includegraphics[width=\linewidth]{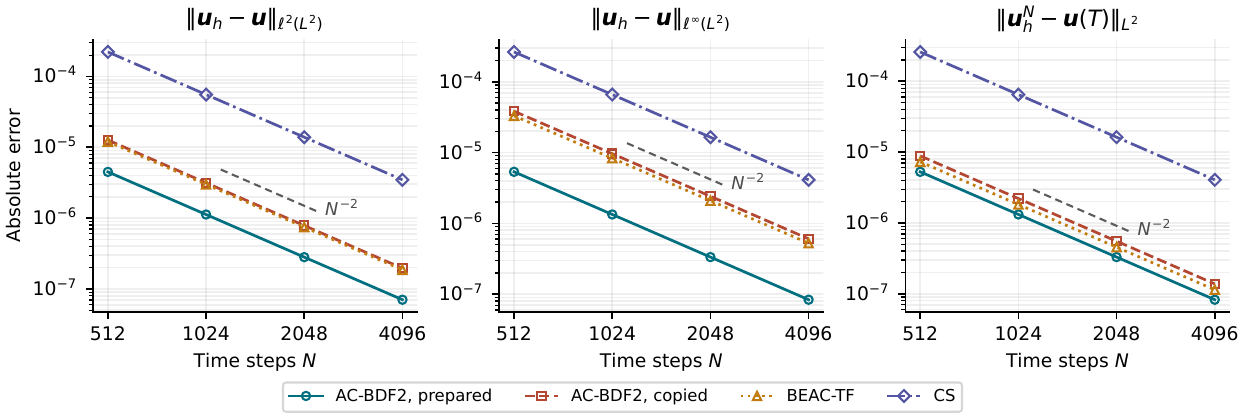}
  \caption{Convergence tests: temporal convergence of the velocity $L^2$ errors on the fixed $m=16$ mesh using $P_6/P_5$ elements for the $L^2$-in-time error (left), $L^\infty$-in-time error (middle), and terminal error at $T=1$ (right).}
  \label{fig:conv-time-velocity}
\end{figure}

We first examine the temporal convergence on a fixed $m=16$ mesh using $P_6/P_5$ Taylor--Hood elements to suppress spatial discretization errors, refining the time step by $N=512$, $1024$, $2048$, and $4096$.
\Cref{fig:conv-time-velocity} displays the resulting velocity $L^2$ errors across all three temporal error measures.
It can be seen that all four methods achieve the expected second-order temporal convergence in $\Err_2(\bm{u})$, $\Err_\infty(\bm{u})$, and $\Err_T(\bm{u})$.
Among them, prepared AC-BDF2 consistently produces the smallest velocity errors across all three measures and all time steps.

\begin{figure}[!htbp]
  \centering
  \includegraphics[width=\linewidth]{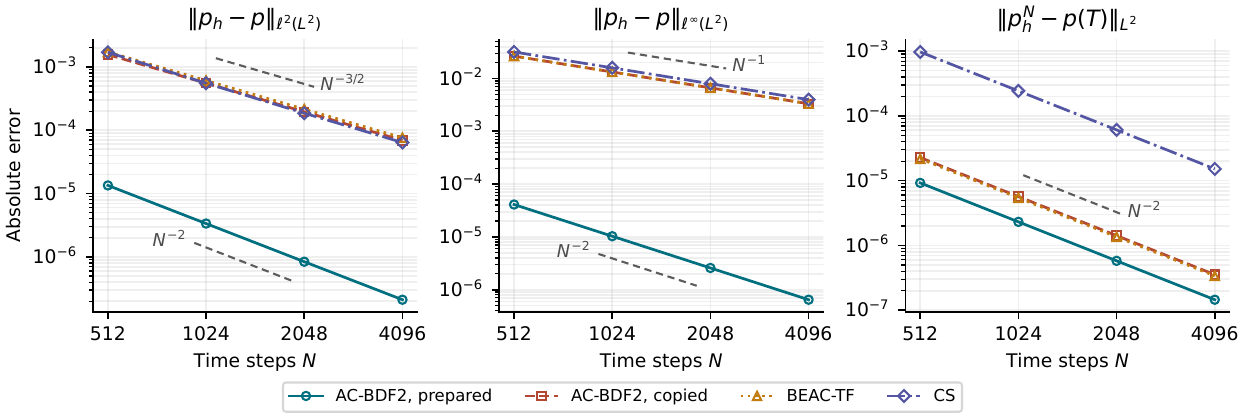}
  \caption{Convergence tests: temporal convergence of the pressure $L^2$ errors on the fixed $m=16$ mesh using $P_6/P_5$ elements for the $L^2$-in-time error (left), $L^\infty$-in-time error (middle), and terminal error at $T=1$ (right).}
  \label{fig:num-time}
\end{figure}

In contrast, the pressure errors in \Cref{fig:num-time} reveal clear differences among the methods depending on the error measure.
Prepared AC-BDF2 is the only scheme that attains optimal second-order temporal convergence in $\Err_2(p)$, $\Err_\infty(p)$, and $\Err_T(p)$, in agreement with \Cref{thm:discrete}.
By comparison, copied AC-BDF2, BEAC-TF, and CS suffer order reduction in the global-in-time norms, achieving only first-order convergence in the peak error $\Err_\infty(p)$ and order $3/2$ in the time-integrated error $\Err_2(p)$, although all four methods recover second-order accuracy at the terminal time $T=1$.
In terms of error magnitude, prepared AC-BDF2 achieves the best overall performance: at $N=4096$, its time-integrated pressure error $\Err_2(p)$ is more than two orders of magnitude smaller than those of the other three methods, its peak error $\Err_\infty(p)$ is over three orders of magnitude smaller, and at the terminal time $T=1$ it still attains the lowest error, less than half those of copied AC-BDF2 and BEAC-TF and two orders of magnitude below that of CS.

\begin{figure}[!htbp]
  \centering
  \includegraphics[width=\linewidth]{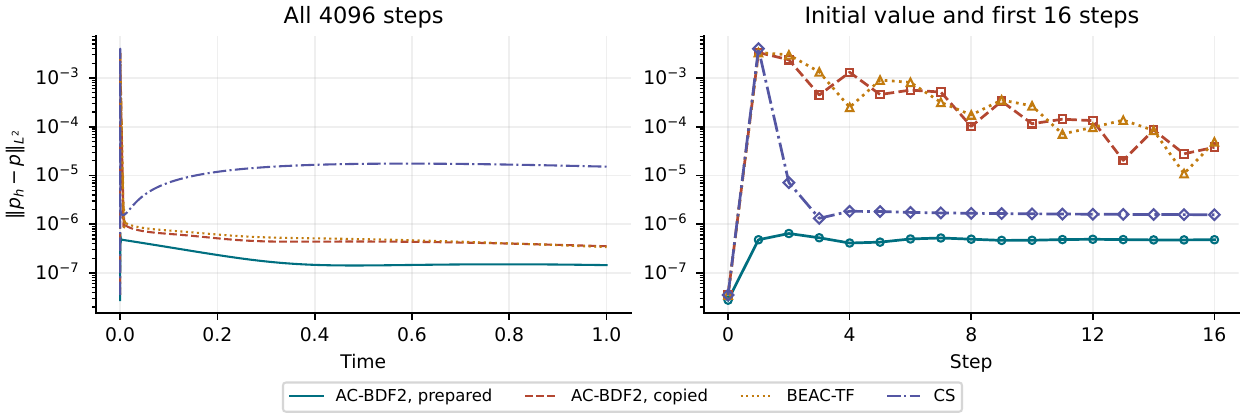}
  \caption{Convergence tests: time evolution of the pressure $L^2$ error at $N=4096$ over the full interval (left) and during the first $16$ steps (right).}
  \label{fig:num-pressure}
\end{figure}

To investigate the cause of this discrepancy across error measures, we show in \Cref{fig:num-pressure} the time evolution of the $L^2$ pressure error at $N=4096$ over the full interval and during the first sixteen steps.
The results clearly show that the order reduction of the other three schemes originates in the initial startup stage.
Because copied AC-BDF2 and BEAC-TF start without matching the initial pressure time derivative $\partial_t p(0)$, they exhibit a large $O(\tau)$ pressure error at the first step, followed by damped oscillations.
CS also produces an $O(\tau)$ pressure error at its backward Euler startup step, but the error drops rapidly within two steps without oscillation.
These initial errors dominate both $\Err_\infty(p)$ and $\Err_2(p)$: an $O(\tau)$ pressure error over one or a few startup steps contributes $O(\tau^{3/2})$ to the discrete $L^2$-in-time norm, explaining the observed first-order and $3/2$-order rates in \Cref{fig:num-time}.
After this initial stage, the pressure errors return to the $O(\tau^2)$ level, which explains why all four schemes achieve second-order convergence at the terminal time $T=1$.
By contrast, the proposed prepared AC-BDF2 scheme removes the initial slope mismatch and avoids this $O(\tau)$ startup error, maintaining a uniformly small pressure error throughout the entire simulation and delivering the best accuracy over the full time history.

\begin{figure}[!htbp]
  \centering
  \includegraphics[width=\linewidth]{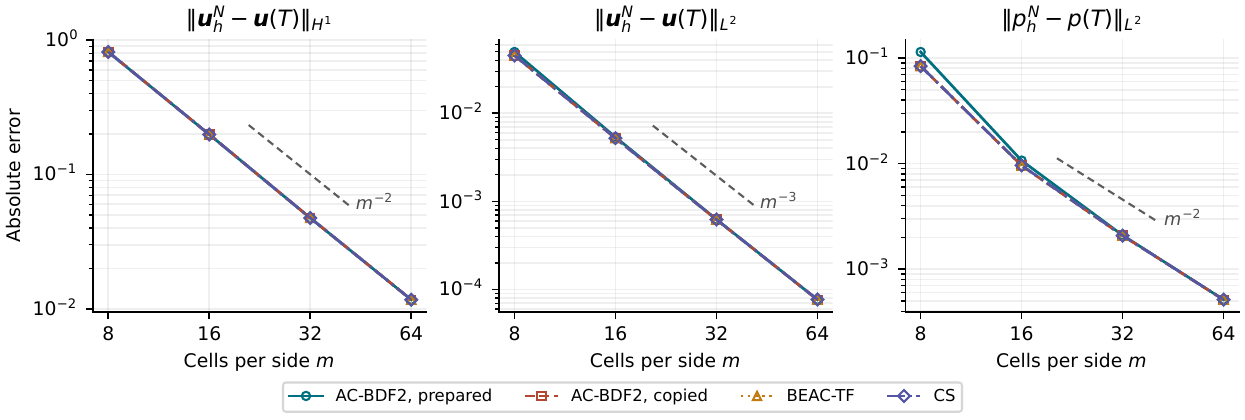}
  \caption{Convergence tests: spatial convergence of the terminal errors at $T=1$ with $\tau=1/4096$ using $P_2/P_1$ elements for velocity in $H^1$ (left), velocity in $L^2$ (middle), and pressure in $L^2$ (right).}
  \label{fig:num-space}
\end{figure}

Finally, we test the spatial convergence by fixing a small time step $\tau=1/4096$ to suppress temporal errors and refining the $P_2/P_1$ Taylor--Hood mesh ($k=2$) over $m=8$, $16$, $32$, and $64$.
\Cref{fig:num-space} displays the terminal errors $\Err_{T,H^1}(\bm{u})$, $\Err_T(\bm{u})$, and $\Err_T(p)$.
All four methods produce nearly identical errors and attain the optimal spatial convergence rates established in \Cref{thm:discrete}: second order in velocity $H^1$ and pressure $L^2$, and third order in velocity $L^2$.

\subsection{Driven annular flow}\label{sec:num-annulus}

In this example, we test the stability of the proposed method by simulating an electromagnetically driven annular flow, a standard configuration for circulating a conducting fluid around a closed channel with applications in microfluidic pumping and mixing~\cite{GleesonEtAl2004} as well as laboratory studies of rotating flows and vortex instabilities~\cite{QinBau2012,SuslovPerezBarreraCuevas2017}.
In this configuration, a conducting fluid fills the annular gap between two stationary concentric cylinders under a uniform magnetic field parallel to the cylinder axis.
Applying a voltage between the two cylinder walls generates a tangential Lorentz force that drives a circulating flow around the annulus.
This problem provides a challenging test of long-time stability for numerical methods, as the scheme must maintain the steady circulating flow and preserve key features such as circular symmetry and kinetic energy~\cite{CharnyiEtAl2017}.

Specifically, we simulate the two-dimensional steady annular flow of~\cite{QinBau2012} in $\Omega=\{\bm{x}\in\R^2 : 1/2<r<1\}$ ($r=|\bm{x}|$) with no-slip boundary conditions on both circular walls.
The flow is driven by an azimuthal body force $\bm{f}=(F/r)\bm{e}_\theta$ induced by a radial current density proportional to $1/r$, and the exact steady velocity $\bm{u}_*=U(r)\bm{e}_\theta$ and mean-zero pressure $p_*$ satisfy
\[
 U(r)=\frac{g(r)}{\max_{1/2\le\varrho\le1}g(\varrho)},\qquad
 p_*'(r)=\frac{U(r)^2}{r},
\]
where $g(r)=\frac{\log 2}{3}(r-r^{-1})-r\log r$.
We set the parameters to $\nu=0.01$ and $F=2\nu/\max g$.
We compare the proposed AC-BDF2 method with CS in \Cref{scheme:cs-th}.
Both methods are discretized on a mesh of $876$ curved triangles, starting from the steady equilibrium, with AC-BDF2 initialized by \Cref{scheme:discrete-initialization}.
We monitor the discrete kinetic energy $K(t_n)=\tfrac12\norm{\bm{u}_h^n}^2$ relative to the exact steady energy $K_*=\tfrac12\norm{\bm{u}_*}^2$ and the wall-averaged pressure difference
\[
 H=\frac{1}{|\Gamma_{\mathrm{out},h}|}\int_{\Gamma_{\mathrm{out},h}} p_h\,d\ell
  -\frac{1}{|\Gamma_{\mathrm{in},h}|}\int_{\Gamma_{\mathrm{in},h}} p_h\,d\ell,
\]
where $\Gamma_{\mathrm{in},h}$ and $\Gamma_{\mathrm{out},h}$ denote the inner and outer boundary curves of the mesh, respectively.

\begin{figure}[!htbp]
  \centering
  \includegraphics[width=\linewidth]{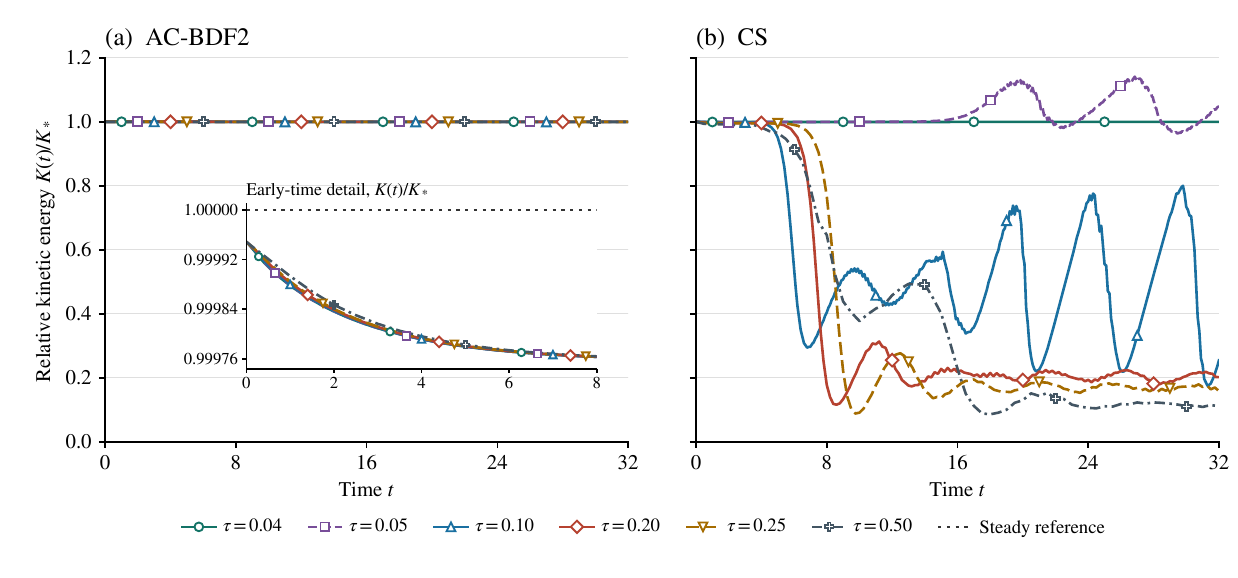}
  \caption{Driven annular flow: relative kinetic energy $K(t)/K_*$ up to $T=32$ for (a) AC-BDF2 and (b) CS at six step sizes.}
  \label{fig:num-annulus-history}
\end{figure}

\begin{figure}[!htbp]
  \centering
  \includegraphics[width=.97\linewidth]{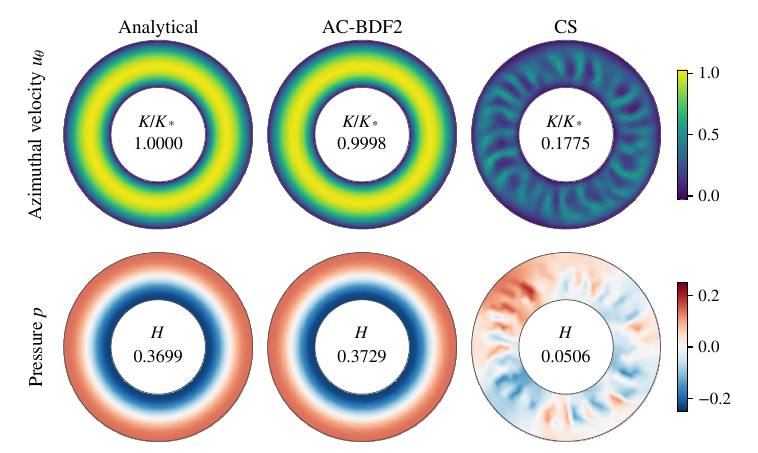}
  \caption{Driven annular flow: azimuthal velocity $u_\theta$ (top) and pressure $p$ (bottom) at $t=8$ with $\tau=0.2$ for the analytical solution (left), AC-BDF2 (middle), and CS (right).}
  \label{fig:num-annulus-fields}
\end{figure}

\Cref{fig:num-annulus-history} shows the time evolution of $K(t)/K_*$ up to $T=32$ for six step sizes $\tau=0.04$, $0.05$, $0.10$, $0.20$, $0.25$, and $0.50$.
For AC-BDF2, the kinetic energy remains within $0.03\%$ of the exact steady energy $K_*$ throughout the simulation for all six step sizes, confirming its unconditional stability at large time steps.
In contrast, CS preserves the steady flow only at the smallest step size $\tau=0.04$.
For $\tau\ge0.05$, the kinetic energy of CS develops growing oscillations or rapidly departs from the steady state.
To further illustrate this difference, \Cref{fig:num-annulus-fields} compares the azimuthal velocity and pressure fields at $t=8$ with $\tau=0.2$.
AC-BDF2 accurately preserves the axisymmetric velocity and radial pressure profiles, retaining $99.98\%$ of the steady kinetic energy and giving a wall pressure difference $H=0.3729$ compared with the exact value $0.3699$.
On the other hand, CS breaks circular symmetry, retains only $17.75\%$ of the kinetic energy, and reduces the wall pressure difference to $H=0.0506$.
These results demonstrate the stability advantage of the AC-BDF2 method at moderate and large time steps.

\subsection{Translating closed tank}\label{sec:short-tank}

In this final example, we examine the effect of the proposed prepared initialization on pressure accuracy and load computations in fluid--structure interaction (FSI)~\cite{BanksEtAl2017}.
In typical FSI problems, the fluid force on an immersed body is computed by integrating the pressure and viscous stresses over the body surface.
In high-Reynolds-number flows, or in hydrostatic equilibrium~\cite{JiangMaoXue2027,LedererMerdon2024}, the load on the body is determined almost entirely by pressure.
Therefore, accurate pressure approximation is crucial for reliable load calculations in FSI simulations.

\begin{figure}[!htbp]
  \centering
  \begin{minipage}[c]{.56\linewidth}\centering
  \resizebox{\linewidth}{!}{%
  \begin{tikzpicture}[x=.80cm,y=.80cm,>=Stealth,font=\small]
    \fill[blue!5!white] (-4,-2) rectangle (4,2);
    \draw[thick] (-4,-2) rectangle (4,2);
    \filldraw[fill=black!15,draw=black,thick] (0,0) circle (.5);
    \fill (-.5,0) circle (.048) (.5,0) circle (.048);
    \node[above left,inner sep=1.4pt] at (-.51,.04) {$L$};
    \node[above right,inner sep=1.4pt] at (.51,.04) {$R$};
    \draw[->,thick] (-1.65,0)--(-.51,0) node[midway,below] {$\bm{n}$};
    \draw[->] (2.5,-1.35)--(3.55,-1.35) node[right] {$x$};
    \draw[->] (2.5,-1.35)--(2.5,-.60) node[above] {$y$};
    \draw[<->] (-4,-2.29)--(4,-2.29) node[midway,fill=white,inner sep=1.5pt] {$8D$};
    \draw[<->] (-4.28,-2)--(-4.28,2) node[midway,fill=white,inner sep=1pt] {$4D$};
  \end{tikzpicture}}
  \end{minipage}\hfill
  \begin{minipage}[c]{.40\linewidth}\centering
    \includegraphics[width=\linewidth]{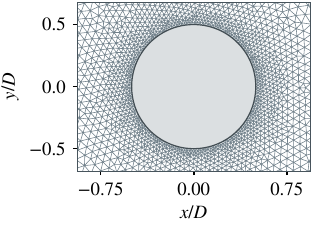}
  \end{minipage}
  \caption{Translating closed tank: problem geometry (left) and computational mesh near the cylinder (right).}
  \label{fig:short-tank-geometry}
\end{figure}

As a representative test, we simulate a fluid inside a translating closed tank and compute the load on an immersed circular cylinder.
Taking the cylinder diameter $D=1$ as the unit length, we consider the fluid domain $\Omega=((-4D,4D)\times(-2D,2D))\setminus\overline{\Omega}_{\mathrm{c}}$, where $\Omega_{\mathrm{c}}$ is the centered disk of radius $D/2$ (\Cref{fig:short-tank-geometry}).
The tank translates horizontally with acceleration $a(t)=8t-1$, so the body force in the tank frame is $\bm{f}=-a(t)\bm{e}_x$.
With zero initial velocity and no-slip boundary conditions on all walls, the fluid remains at rest relative to the tank and admits the exact hydrostatic solution
\begin{equation}\label{eq:short-tank-exact}
 \bm{u}_*=\bm{0},\qquad p_*(x,t)=-a(t)(x-\bar{x}),
\end{equation}
where $\bar{x}=|\Omega|^{-1}\int_\Omega x\,dx\,dy$ enforces zero mean pressure.
We set the kinematic viscosity to $\nu=10^{-3}$.

We compare the proposed AC-BDF2 method initialized by \Cref{scheme:discrete-initialization} with BEAC-TF in \Cref{scheme:beac-tf}.
Both methods are discretized on an unstructured mesh $\Omega_h$ of $8{,}112$ triangles graded toward the cylinder (\Cref{fig:short-tank-geometry}).
Letting $\Omega_{\mathrm{c},h}$ denote the discretized cylinder with boundary $\Gamma_h$, $\bm{n}=(n_x,n_y)^\top$ the outward unit normal of $\Omega_h$, and $\mathcal{D}(\bm{u})=(\nabla\bm{u}+(\nabla\bm{u})^\top)/2$ the symmetric velocity gradient, we monitor the normalized horizontal fluid force on the cylinder
\[
 F_h(t)=\frac{1}{|\Omega_{\mathrm{c},h}|}\int_{\Gamma_h}
       \bigl[p_h n_x-2\nu(\mathcal{D}(\bm{u}_h)\bm{n})_x\bigr]\,d\ell,
\]
together with its pressure contribution $F_{p,h}=|\Omega_{\mathrm{c},h}|^{-1}\int_{\Gamma_h}p_h n_x\,d\ell$.
For the exact solution \eqref{eq:short-tank-exact}, the exact load is $F_*(t)=F_{p,*}(t)=8t-1$, with positive values directed to the right.

\begin{figure}[!htbp]
  \centering\includegraphics[width=\linewidth]{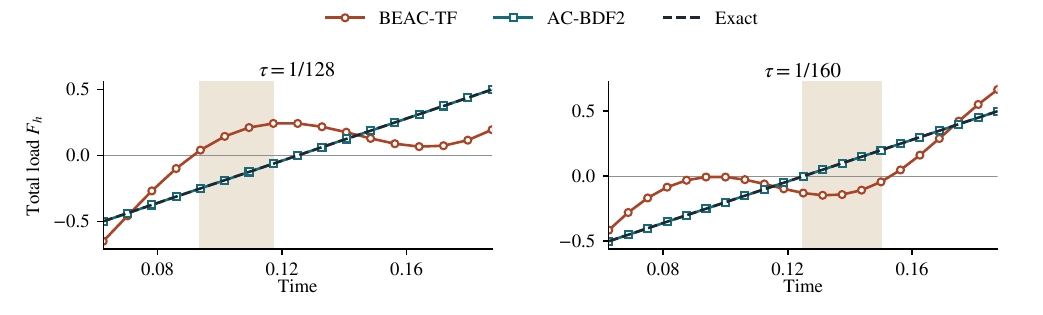}
  \caption{Translating closed tank: cylinder load $F_h$ at $\tau=1/128$ (left) and $\tau=1/160$ (right) compared with the exact load $F_*=8t-1$, with shaded regions indicating the time intervals during which BEAC-TF produces reversed force directions.}
  \label{fig:short-tank-load}
\end{figure}

\begin{figure}[!htbp]
  \centering\includegraphics[width=\linewidth]{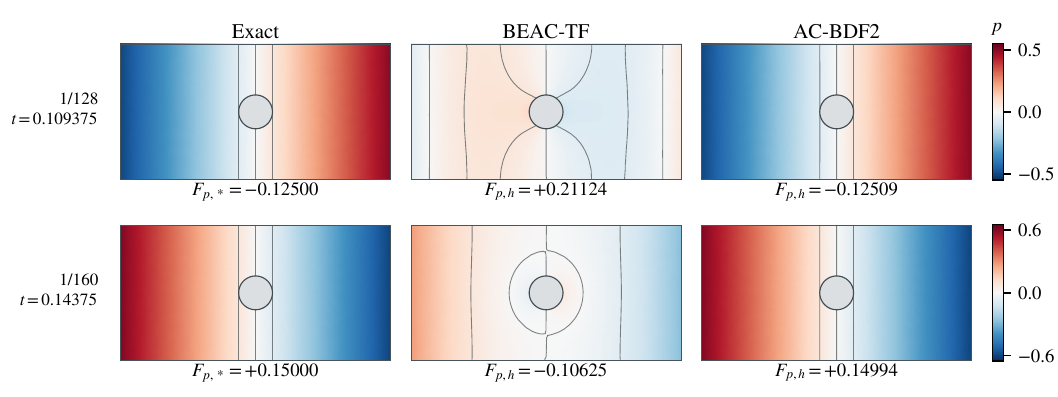}
  \caption{Translating closed tank: pressure fields and pressure loads at $t=14/128$ for $\tau=1/128$ (top) and $t=23/160$ for $\tau=1/160$ (bottom) obtained by the exact solution (left), BEAC-TF (middle), and AC-BDF2 (right), with contours at $p=0,\,\pm|a(t)|/2$.}
  \label{fig:short-tank-pressure}
\end{figure}

\Cref{fig:short-tank-load} compares the computed horizontal cylinder load $F_h$ with the exact load for two step sizes $\tau=1/128$ and $\tau=1/160$.
For AC-BDF2, startup oscillations are suppressed, and the computed load closely agrees with the exact linear profile at both step sizes.
In contrast, BEAC-TF exhibits large oscillations in $F_h$ due to spurious initial pressure waves and predicts the wrong force direction over multiple steps.
To further illustrate this difference, \Cref{fig:short-tank-pressure} compares the pressure fields at $t=14/128$ ($\tau=1/128$) and $t=23/160$ ($\tau=1/160$).
AC-BDF2 accurately recovers both the pressure profile and the pressure force, giving $F_{p,h}=-0.12509$ and $+0.14994$ compared with the exact values $F_{p,*}=-0.12500$ and $+0.15000$.
On the other hand, BEAC-TF distorts the pressure contours around the cylinder and places higher pressure on the opposite face, reversing the sign of the pressure force to $F_{p,h}=+0.21124$ and $-0.10625$, respectively.
In coupled FSI simulations, such spurious pressure loads can lead to unphysical body motion or numerical instability~\cite{BanksEtAl2017,OlshanskiiVonWahl2025}.
These results demonstrate the effectiveness of the proposed prepared initialization in eliminating spurious startup pressure waves for accurate force prediction.

\section{Conclusion}\label{sec:conclusion}

In this paper, we have developed and analyzed a BDF2 artificial compressibility method with inf--sup stable finite elements for the incompressible Navier--Stokes equations.
To the best of our knowledge, this is the first second-order, linear, velocity--pressure decoupled scheme using standard $C^0$ finite elements that is unconditionally stable and admits optimal fully discrete error estimates for both velocity and pressure.
Through a formal two-scale asymptotic analysis, we first showed that suboptimal pressure accuracy in artificial compressibility methods results from a mismatch in the initial pressure derivative, which triggers a fast acoustic layer on the time scale $O(\sqrt{\eps})$.
By prescribing prepared initial data for the continuous artificial compressibility system to remove this mismatch, we proved that its solution approximates the Navier--Stokes solution to order $O(\eps)$ uniformly in time for both velocity and pressure, improving upon the classical $O(\sqrt{\eps})$ pressure bound.
Building on this insight, we equipped the BDF2 finite element scheme with a computable discrete initialization procedure that solves only three linear saddle-point systems and requires no prior knowledge of the initial pressure or the initial time derivatives of velocity and pressure.
The resulting scheme is unconditionally energy stable, is compatible with inf--sup stable pairs such as Taylor--Hood elements, and requires only one linear velocity solve and one pressure update per time step after startup.
Moreover, we proved that the fully discrete scheme achieves second-order temporal accuracy and optimal spatial convergence rates for both velocity and pressure, uniformly over all time levels and without any CFL-type time-step restriction.
The key ingredient of our analysis is a discrete comparison velocity obtained by adding two corrections to the Stokes projection, one suppressing the continuity residual and the other absorbing the BDF2 truncation error in the velocity derivative.
Combined with the startup error bounds for the prepared initialization, this comparison velocity leads to a second-order bound for the discrete time derivative of the velocity error and allows us to recover the optimal pressure estimate through the discrete inf--sup condition.
Numerical experiments confirmed the theoretical convergence rates, demonstrated long-time stability at large time steps, and showed the effectiveness of the prepared initialization in suppressing startup pressure oscillations and ensuring accurate load predictions.

In future work, we plan to extend this approach to higher-order linear decoupled schemes while preserving unconditional stability and optimal error estimates for both velocity and pressure.

\bibliographystyle{amsplain}
\bibliography{references}

\end{document}